\documentclass[12pt,a4paper]{article}
\ifdefined\pdfminorversion\pdfminorversion=7\fi
\usepackage[T1]{fontenc}
\usepackage[utf8]{inputenc}
\usepackage{lmodern,amsmath,amssymb,amsthm,mathtools,graphicx,booktabs}
\usepackage[expansion=false]{microtype}
\usepackage[margin=24mm]{geometry}
\usepackage[hidelinks]{hyperref}
\hypersetup{pdftitle={Closed bifurcation curves and symmetry breaking in an attractive\textendash{}repulsive liquid drop model},
  pdfauthor={Manuel del Pino, Monica Musso, Andr\'es Z\'u\~niga}}
\newtheorem{theorem}{Theorem}[section]
\newtheorem{proposition}[theorem]{Proposition}
\newtheorem{lemma}[theorem]{Lemma}

\theoremstyle{remark}
\title{Closed bifurcation curves and symmetry breaking\\
in an attractive--repulsive liquid drop model}
\author{Manuel del Pino\begin{math} ^{1} \end{math}, Monica Musso\begin{math} ^{1} \end{math} and Andres Zuniga\begin{math} ^{2} \end{math}\\[7pt]
\normalsize \begin{math} ^{1} \end{math}Department of Mathematical Sciences, University of Bath,\\
\normalsize Bath BA2 7AY, United Kingdom\\[3pt]
\normalsize \begin{math} ^{2} \end{math}Instituto de Ciencias de la Ingenier\'ia, Universidad de O'Higgins (UOH),\\
\normalsize Av. Alameda 611, Rancagua, Chile\\[5pt]
\normalsize Corresponding author: \texttt{andres.zuniga@uoh.cl}}
\date{}
\begin{document}
\maketitle
\begin{abstract}\normalsize
We consider the liquid drop model in \begin{math} \mathbb R^{3} \end{math} with a quadratic attractive interaction of strength \begin{math} \lambda \end{math}.
When \begin{math} \lambda=0 \end{math} the first bifurcation from the ball takes place at mass \begin{math} m=10 \end{math}.
For \begin{math} 0<\lambda<1/100 \end{math} the corresponding eigenvalue vanishes at two masses \begin{math} m_{2,-}<m_{2,+} \end{math} which approach \begin{math} 20 \end{math} as \begin{math} \lambda\uparrow1/100 \end{math}.
We prove that for \begin{math} \lambda \end{math} close to \begin{math} 1/100 \end{math} from below the two bifurcations belong to a single closed curve of axially symmetric solutions.
There are two arcs joining the balls, one of elongated and the other of flattened drops.
Each has exactly one turning point in the mass.
We also find an arc of solutions without axial symmetry joining a flattened drop to an elongated one.
The mass is strictly increasing on this arc.
For each mass strictly between the masses of its ends there are, up to rigid motions, exactly three nonspherical critical drops close to the ball, two local minima and a saddle of index one.
\end{abstract}


\section{Introduction and main results}\label{sec:introduction}
In the classical liquid drop model of Gamow~\cite{Gamow1929,Gamow1930,BohrWheeler}, the energy of a nucleus is the sum of its surface energy and the Coulomb energy of its uniformly distributed charge.
At fixed volume the ball minimizes the former and maximizes the latter.
The ball is an equilibrium for every mass, but as the mass increases the repulsion eventually destabilizes it.

We add a quadratic attractive interaction to this model and study the nonspherical equilibria that bifurcate from the ball as the mass varies.
After rescaling the drop to a bounded domain \begin{math} \Omega \subset \mathbb{R}^{3} \end{math} of volume \begin{math} \left\lvert \Omega \right\rvert = 4 \pi/3 \end{math}, we consider the energy
\begin{equation}
\label{eq:energy}
\begin{split}
    \mathcal{E}_{m, \lambda}(\Omega) 
        := {} & \operatorname{Per} (\Omega) + \frac{3 m}{8 \pi} \int_{\Omega} \! \int_{\Omega} \frac{1}{\left\lvert x - y \right\rvert} \,
        dx \, dy \\
    & + \frac{3 \lambda m^{2}}{16 \pi} \int_{\Omega} \! \int_{\Omega} \left\lvert x - y \right\rvert^{2} dx
        \, dy.
\end{split}
\end{equation}
Here \begin{math} m > 0 \end{math} is the mass of the drop and \begin{math} \lambda \geq 0 \end{math} measures the strength of the attraction.
More precisely, if
\begin{equation*}
    R_{m} = \left\lparen \frac{3 m}{4 \pi} \right\rparen^{1/3}, \qquad E = R_{m} \Omega,
\end{equation*}
then \begin{math} \left\lvert E \right\rvert = m \end{math} and \eqref{eq:energy} is the energy of the set \begin{math} E \end{math} divided by \begin{math} R_{m}^{2} \end{math}, with the surface tension taken equal to one.
We give the change of units in Section~\ref{sec:preliminaries}.

When \begin{math} \lambda = 0 \end{math}, we recover the classical liquid drop model, in which the ball minimizes the energy for small \begin{math} m \end{math}~\cite{KM}.
For local minimality results we refer to~\cite{BC}.
At the first loss of stability, Frank~\cite{Frank} found a branch of axially symmetric equilibria which, in our variables, takes the form
\begin{equation*}
    m=10-\frac{30}{7}t+O(t^{2}),\qquad
    r(\omega)=1+t\,\frac{(3\omega_{3}^{2}-1)}{2}+O(t^{2}),
\end{equation*}
where \begin{math} r \end{math} denotes the radius in the direction \begin{math} \omega \in \mathbb{S}^{2} \end{math}.
De Regibus, Grossi and Musso~\cite{DGM} constructed branches corresponding to higher spherical harmonics, imposing different symmetries on the domains.

To see the effect of the attraction when \begin{math} \lambda>0 \end{math}, we place the center of mass at the origin.
Then
\begin{equation*}
     \int_{\Omega}\int_{\Omega}\left\lvert x-y\right\rvert^{2}\,dx\,dy
       =2\left\lvert\Omega\right\rvert\int_{\Omega}\left\lvert x\right\rvert^{2}\,dx
\end{equation*}
and the last term of \eqref{eq:energy} becomes
\begin{equation*}
    \frac{\lambda m^{2}}{2} \int_{\Omega} \left\lvert x \right\rvert^{2} \, dx.
\end{equation*}
This second moment is minimized by the ball. Moreover, for any fixed shape the attractive term grows as \begin{math} m^{2} \end{math}, whereas the repulsive term grows only as \begin{math} m \end{math}.
Thus the ball may regain stability as the mass increases further.
Bonacini and Topaloglu~\cite{BT} studied this question for more general powers.
For related problems without perimeter we refer to Choksi, Fetecau and Topaloglu~\cite{CFT}, and for an external potential to Alama, Bronsard, Choksi and Topaloglu~\cite{ABCT,ABCTBreakup}.

We write \begin{math} B_{1} \end{math} for the unit ball centered at the origin.
To describe the leading deformation along a bifurcating branch, consider an infinitesimal radial variation of \begin{math} B_{1} \end{math} given by a smooth function \begin{math} h:\mathbb{S}^{2}\to\mathbb{R} \end{math} on the unit sphere.
For a small parameter \begin{math} \varepsilon \end{math}, the perturbed radius in the direction \begin{math} \omega \end{math} is \begin{math} 1+\varepsilon h(\omega)\end{math}, so \begin{math} h(\omega)\end{math} is the rate of change of the radius at \begin{math} \varepsilon=0 \end{math}.
Preserving the volume and the center of mass to first order requires
\begin{equation*}
    \int_{\mathbb S^{2}} h\,d\omega=0,\qquad
    \int_{\mathbb S^{2}} \omega h\,d\omega=0 .
\end{equation*}
This excludes harmonics of degrees zero and one.
We say that a bifurcation is of degree \begin{math} k \end{math} if the first nonzero term in the expansion of \begin{math}(r-1) \end{math} is a spherical harmonic of degree \begin{math} k \end{math}.
We consider here \begin{math} k=2 \end{math}.
Up to a constant factor, the only such harmonic invariant under rotations about the third axis is the second Legendre polynomial evaluated at the third coordinate,
\begin{equation}
\label{eq:legendre-p2}
    P_{2}(\omega_{3}) = \frac{3 \omega_{3}^{2} - 1}{2},\quad\text{ for }\;\omega \in
        \mathbb{S}^{2}.
\end{equation}
Since \begin{math} P_{2}(1)=1 \end{math} and \begin{math} P_{2}(0)=-1/2 \end{math}, the displacement \begin{math} tP_{2} \end{math} elongates the ball for \begin{math} t > 0 \end{math} and flattens it for \begin{math} t < 0 \end{math}.
In the physics literature, these shapes are called prolate and oblate, respectively (see Frank~\cite{Frank}).

On the space of harmonics of degree two the second variation at \begin{math} B_{1} \end{math} is a multiple of the identity, with eigenvalue
\begin{equation}
\label{eq:eps2}
    q_{2}(m, \lambda)= 4 - \frac{2}{5} m + \lambda m^{2}.
\end{equation}
The critical mass \begin{math} m = 10 \end{math} is recovered when \begin{math}\lambda=0 \end{math}.
For \begin{math} 0 < \lambda < 1/100 \end{math} the equation \begin{math} q_{2}=0 \end{math} has the two roots
\begin{equation}
\label{eq:introcontacts}
    m_{2, \pm} = \frac{1 \pm \sqrt{1 - 100 \lambda}}{5 \lambda}.
\end{equation}
The smaller one tends to 10 as \begin{math} \lambda \to 0 \end{math}, while the larger one tends to infinity.
As \begin{math} \lambda \end{math} increases the two roots approach each other and become a double root at
\begin{equation*}
    (m_{*}, \lambda_{*}) = (20, 1/100), \quad 
    q_{2}(m_{*},\lambda_{*}) = \partial_{m} q_{2}(m_{*}, \lambda_{*}) = 0.
\end{equation*}

The zeros \begin{math} m_{2,-} \end{math} and \begin{math} m_{2,+} \end{math} mark the loss and recovery of the ball's stability under degree-two variations, respectively.
They give no indication, however, as to whether the branches of nonspherical drops issuing from \begin{math} m_{2,-} \end{math} and \begin{math} m_{2,+} \end{math} meet.

For the planar Euler equations, Hmidi and Renault~\cite{HR} considered two branches of rotating vortex patches with the same symmetry bifurcating from an annulus.
They proved that the branches form a small loop when the two critical angular velocities are sufficiently close.

In the liquid drop model we prove that the two axial branches form a single closed curve for \begin{math} \lambda \end{math} sufficiently close to \begin{math} \lambda_{*} \end{math} from below.
In the same neighborhood of the ball and of \begin{math} m=20 \end{math} we also determine all equilibria without axial symmetry.

We consider \begin{math} C^{2, \gamma}\end{math}-radial graphs, \begin{math} 0 < \gamma < 1 \end{math}, over the boundary of \begin{math} B_{1} \end{math}, with prescribed volume and center of mass at the origin. Local minimality is understood in the \begin{math} C^{2,\gamma} \end{math} topology.
We call a domain~\emph{axial} if it is invariant under rotations about the third axis.
When working modulo rotations we choose this axis whenever possible.
A domain is \emph{nonaxisymmetric} if it has no axis of rotational symmetry.
For fixed \begin{math} \lambda \end{math} we call \begin{math} (m,\Omega) \end{math} a \emph{critical pair} if \begin{math} \Omega \end{math} is a critical set for the energy~\eqref{eq:energy} at mass \begin{math} m \end{math}.

At a critical pair \begin{math} (m,\Omega) \end{math}, we denote by \begin{math} I_{\mathrm{ax}} \end{math} and \begin{math} I_{\mathrm{full}} \end{math} the Morse indices of the constrained energy \begin{math} \mathcal{E}_{m,\lambda} \end{math} in~\eqref{eq:energy} at \begin{math} \Omega \end{math}, with respect to axial and arbitrary admissible variations, respectively.
In both cases the index is the largest dimension of a subspace of admissible variations on which the second variation is negative definite.
A fold is a nondegenerate critical point of the mass along a regular curve of solutions.

\begin{theorem}[The axial curve]\label{thm:oval}
There are fixed neighborhoods of \begin{math} B_{1} \end{math} and of \begin{math} m = 20 \end{math}, and \begin{math} \delta > 0 \end{math}, with the following properties.
\begin{enumerate}
\item For every \begin{math} \lambda \in (\lambda_{*} - \delta, \lambda_{*}) \end{math}, the axial critical pairs in these neighborhoods form the union of a smooth embedded closed curve and the spherical branch of pairs \begin{math} (m,B_{1}) \end{math} with \begin{math} m \end{math} in the stated mass neighborhood.
They intersect precisely at
\begin{equation*}
     (m_{2,-},B_{1})\quad\hbox{and}\quad(m_{2,+},B_{1}) .
\end{equation*}
These two points divide the curve into an elongated arc and a flattened arc.
\item On the elongated arc, \begin{math} m \end{math} has a single critical point, a nondegenerate minimum below \begin{math} m_{2,-} \end{math}.
On the flattened arc it has a single critical point, a nondegenerate maximum above \begin{math} m_{2,+} \end{math}.
On the elongated arc, traversed from \begin{math} m_{2, -} \end{math} to \begin{math} m_{2, +} \end{math}, we have \begin{math} I_{\mathrm{ax}}=1 \end{math} before the fold and \begin{math} I_{\mathrm{ax}}=0 \end{math} after it.
On the flattened arc, with the same orientation, the axial Morse index \begin{math} I_{\mathrm{ax}} \end{math} is \begin{math} 0 \end{math} before the fold and \begin{math} 1 \end{math} after it.
Every point of index zero on either open arc, other than the fold, is a strict local minimum among axial domains.
At a fold the axial Hessian has a one-dimensional kernel.
\item Put \begin{math} \eta := \lambda_{*} - \lambda \end{math}.
If \begin{math} t \end{math} is the coefficient of \begin{math} P_{2} \end{math} in the radial displacement, then 
\begin{equation*}
    c \sqrt{\eta} \leq \bigl\lparen \lparen m - 20 \rparen^{2} + t^{2} \bigr\rparen^{1/2} \leq C \sqrt{\eta},
    \quad \partial \Omega = \lbrace (1 + tP_{2} \lparen \omega_{3} \rparen
        + O_{C^{2, \gamma}} \lparen t^{2} \rparen) \omega: \; \omega\in\mathbb S^2\rbrace,
\end{equation*}
uniformly on the entire curve. The constants \begin{math} c, C > 0 \end{math} are independent of \begin{math} \lambda \end{math}.
In particular, the whole curve shrinks to the pair \begin{math} (20,B_{1}) \end{math} as \begin{math} \lambda \uparrow \lambda_{*} \end{math}.
\item For \begin{math} \lambda \in \lbrack \lambda_{*}, \lambda_{*} + \delta \rparen \end{math}, only balls remain in this neighborhood, even without axial symmetry.
For every \begin{math} \lambda > \lambda_{*} \end{math}, the second variation of \begin{math} \mathcal{E}_{m,\lambda} \end{math} at \begin{math} B_{1} \end{math} is positive on centered volume-preserving variations, for every \begin{math} m > 0 \end{math}.
\end{enumerate}
\end{theorem}

\begin{figure}[!htbp]
\centering
\includegraphics[width=\textwidth]{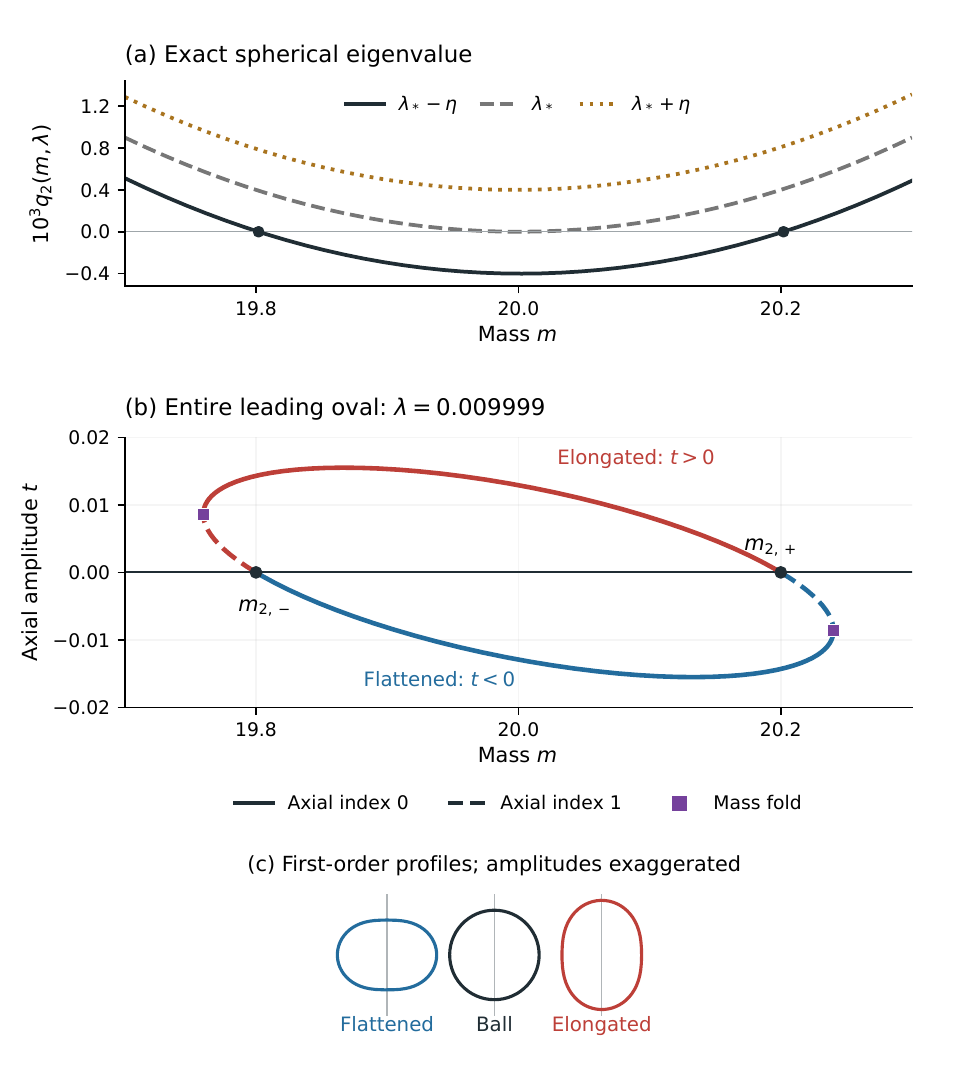}
\caption{Leading approximation of the axial curve for \begin{math} \eta = 10^{-6} \end{math}.
(a) \begin{math} 10^{3} q_{2} \end{math} for \begin{math} \lambda_{*} - \eta \end{math}, \begin{math} \lambda_{*} \end{math} and \begin{math} \lambda_{*} + \eta \end{math}.
(b) Ellipse \begin{math} h - R = 0 \end{math} from \eqref{eq:introleadingh} for \begin{math} \lambda = 0.009999 \end{math}.
The circles give \begin{math} m = 19.8, 20.2 \end{math}, to be compared with the exact masses \begin{math} 19.8019802 \ldots, 20.2020202 \ldots \end{math} in (a).
At the squares \begin{math} \partial_{t} (h - R) = 0 \end{math}.
The solid and dashed lines indicate the portions of the branch with axial index zero and one, respectively.
(c) Elongated (red) and flattened (blue) profiles to first order, with the displacement enlarged.}
\label{fig:localmechanism}
\end{figure}

Figure~\ref{fig:localmechanism} on page~\pageref{fig:localmechanism} illustrates the two arcs of the axial curve.
Following the arc of elongated drops from \begin{math} m_{2,-} \end{math} we first go to the left, turn and reach \begin{math} m_{2,+} \end{math} from the left.
On the flattened arc we pass beyond \begin{math} m_{2,+} \end{math} before coming back to it.

On the axial curve one must pass through a ball to go from an elongated drop to a flattened one.
We show that the two arcs are also joined by a family of nonspherical equilibria whose interior members have no axis of symmetry.
In describing this family, we count rotated copies of a drop as the same shape.

\pagebreak[3]
\begin{theorem}[The nonaxial arc]\label{cor:nonaxialconnection}
Fix \begin{math} \lambda \in (\lambda_{*} - \delta, \lambda_{*}) \end{math}, with \begin{math} \delta>0 \end{math} possibly smaller than in Theorem~\ref{thm:oval}. Then the following assertions hold.
\begin{enumerate}
\item There are exactly two nonspherical critical sets on the axial curve, a flattened set \begin{math} A_{-} (\lambda) \end{math} and an elongated set \begin{math} A_{+} (\lambda) \end{math}, at which the constrained Hessian has two further zero directions besides rotations.
The axial Hessian is positive at both points.
\item Modulo rotations, a single compact arc joins \begin{math} A_{-} \end{math} to \begin{math} A_{+} \end{math}.
Its interior is smooth, exhausts the nearby nonaxisymmetric critical pairs and consists of domains with full constrained Morse index \begin{math} I_{\mathrm{full}}=1 \end{math}.
For any such domain \begin{math} U \end{math}, the centered Hessian kernel consists exactly of the three independent rotational normal velocities
\begin{equation*}
    x \longmapsto (a \times x) \cdot \nu_{U} (x),\quad\text{ for }\; a \in
        \mathbb{R}^{3},
\end{equation*}
where \begin{math} \nu_{U} \end{math} is the outward unit normal on \begin{math} \partial U \end{math}.
\item Mass increases strictly along this arc from \begin{math} A_{-} \end{math} to \begin{math} A_{+} \end{math}.
Denote the corresponding masses by \begin{math} m_{\mathrm{flattened}} < m_{\mathrm{elong}} \end{math}.
At each mass strictly between them, the nearby critical domains modulo rotations are exactly the ball, one elongated domain, one flattened domain and one nonaxisymmetric domain.
The corresponding values of \begin{math} I_{\mathrm{full}} \end{math} are \begin{math} 5, 0, 0, 1 \end{math}, respectively.
Both nonspherical axial domains are strict local minima under general volume-preserving perturbations, modulo rigid motions.
\item Fix either endpoint \begin{math} A \in \{A_{-},A_{+}\} \end{math} and let \begin{math} m \end{math} be its mass.
At \begin{math} A \end{math} we have \begin{math} I_{\mathrm{full}}=0 \end{math}.
However, there is a smooth path \begin{math} z\mapsto\Omega_{z} \end{math} of admissible domains at fixed mass \begin{math} m \end{math}
passing through \begin{math} A \end{math} at \begin{math} z=0 \end{math} such that
\begin{equation*}
    \mathcal{E}_{m,\lambda}(\Omega_{z}) - \mathcal{E}_{m,\lambda}(A)
    = -c z^{4}+O(z^{6}), \quad\text{ as }z\to 0,
\end{equation*}
for some \begin{math} c>0 \end{math}. 
Thus \begin{math} A_{-} \end{math} and \begin{math} A_{+} \end{math} are strict local minima among axial domains with fixed axis, but neither is a local minimum under general volume-preserving perturbations.
\end{enumerate}
\end{theorem}
The two mass gaps satisfy
\begin{equation*}
    m_{2,+}-m_{2,-} \asymp \eta^{1/2}\;\;\text{ and }\;\;
    m_{\mathrm{elong}}-m_{\mathrm{flattened}} \asymp \eta^{3/2},\quad\text{ as }\;\eta\downarrow 0, 
\end{equation*}
where \begin{math} \eta = \lambda_{*}-\lambda \end{math}. The leading coefficient of the second gap is given in~\eqref{eq:massgap}.
Since their masses are \begin{math} 20+O(\eta)\end{math}, the two ends of the new arc in Figure~\ref{fig:nonaxialconnection} on page~\pageref{fig:nonaxialconnection} are well inside the first interval.
Neither end is a ball.

The solutions just described are close to a single ball.
The solutions constructed by del~Pino, Frank and Musso~\cite{DFM} for small masses in the classical problem have two nearly spherical parts joined by a thin neck.
We discuss this different regime in Section~\ref{sec:diagram}.

\section{Sketch of the proof}\label{sec:scheme}
The description of the entire curve by a local bifurcation argument relies on explicit calculations of the reduced energy carried out below.
Sections~\ref{sec:unfolding} and~\ref{sec:fulloval} use these calculations to construct and classify the axial and nonaxial branches, with the fifth- and sixth-order coefficients derived in Appendix~\ref{app:sixth}.
Throughout the reduction, we work near \begin{math} (m_{*}, \lambda_{*}) \end{math} and retain \begin{math} m \end{math} as an unknown.

\subsection{Reduction to degree two}
For \begin{math} 0<\gamma<1 \end{math}, we parameterize nearby drops \begin{math} \Omega_{u} \end{math} by a radial perturbation \begin{math} u \in C^{2,\gamma}(\mathbb{S}^{2};\mathbb{R}) \end{math} with constant and linear corrections. Let
\begin{equation*}
    \partial \Omega_{u} = \left\lbrace \big(1 + u(\omega) + c(u)+ \mathbf b(u)\cdot \omega\big)\omega :\;\omega \in \mathbb{S}^{2} \right\rbrace, \qquad
        \int_{\mathbb{S}^{2}} u = \int_{\mathbb{S}^{2}} \omega\,u= 0.
\end{equation*}
The scalar \begin{math} c(u) \end{math} and vector \begin{math} \mathbf b(u) \end{math} are determined by \begin{math} \left\lvert\Omega_{u}\right\rvert=4\pi/3 \end{math} and \begin{math} \int_{\Omega_{u}}x\,dx=0 \end{math}.
Lemma~\ref{lem:chart} below shows that both corrections are \begin{math} O (\left\lVert u \right\rVert_{C^{2,\gamma}(\mathbb{S}^2)}^{2}) \end{math}.
We vary \begin{math} u \end{math} while letting \begin{math} c(u) \end{math} and \begin{math} \mathbf b(u) \end{math} adjust to preserve the volume and keep the barycenter at the origin.
For a variation \begin{math} u+th \end{math}, where \begin{math} h \end{math} satisfies the same orthogonality conditions as \begin{math} u \end{math}, the first variation of the energy \begin{math} \mathcal{E}_{m,\lambda} \end{math} is given by
\begin{equation*}
    \left.\frac{d}{dt}\mathcal{E}_{m,\lambda}(\Omega_{u+th})\right|_{t=0}
        = \int_{\mathbb{S}^{2}} G(m,\lambda,u)\,h\,d\omega.
\end{equation*}
The map \begin{math} G \end{math} takes values orthogonal to constants and to the coordinate functions and depends smoothly on \begin{math} u \end{math} as a map from \begin{math} C^{2, \gamma} \end{math} to \begin{math} C^{0, \gamma} \end{math} (see~Lemma~\ref{lem:smooth}).
The drop is stationary under the volume constraint precisely when this derivative vanishes for every admissible \begin{math} h \end{math}, or equivalently when \begin{math} G(m,\lambda,u)=0 \end{math}.

At the ball \begin{math} u=0 \end{math} and parameter values \begin{math} (m, \lambda) = (20, 1/100) \end{math}, 
the linearization \begin{math} D_{u}G (20, 1/100, 0) \end{math} has as its kernel the harmonics of degree two; that is, the functions
\begin{equation}
\label{eq:kernel-harmonic}
    u_{Q}(\omega) := \omega \cdot Q \omega,\qquad Q \in \operatorname{Sym}_{0}(3,\mathbb{R}),
\end{equation}
where \begin{math} \operatorname{Sym}_{0}(3,\mathbb{R}) \end{math} is the space of real symmetric traceless \begin{math} 3\times 3 \end{math} matrices.
On the \begin{math} L^{2}(\mathbb{S}^{2}) \end{math}-orthogonal complement of the kernel among admissible perturbations, the second variation is positive, since
\begin{equation*}
   q_{3}=\frac{18}{7},\qquad q_{4}=\frac{26}{3},\quad\text{ and }\quad
   q_{k}\geq(k-1)(k+2)-16\;\;\text{ for }\, k\geq5,
\end{equation*}
by \eqref{eq:spectrum}.
We write \begin{math} u=u_{Q}+w \end{math}, with \begin{math} w \end{math} in this complement.
For each small \begin{math} Q \end{math} and nearby \begin{math} (m,\lambda) \end{math}, the equation in the complement has a unique small solution \begin{math} w \end{math}.
We denote this solution by \begin{math} W(Q,m,\lambda) \end{math}. It satisfies \begin{math} W(Q,m,\lambda)=O(\left\lvert Q \right\rvert^{2}) \end{math}.
It remains to find the critical points in \begin{math} Q \end{math} of
\begin{equation}
\label{eq:reduced-energy}
    \Phi(Q, m, \lambda) := \mathcal{E}_{m, \lambda}(\Omega_{u_{Q} + w})
        - \mathcal{E}_{m, \lambda}(B_{1}),\qquad w=W(Q,m,\lambda).
\end{equation}
The Morse indices of the original and reduced problems agree, see Lemma~\ref{lem:hessianforms} and Appendix~\ref{app:forms}.

\subsection{The closed axial curve}
Set \begin{math}Q(t)=t\operatorname{diag}(-1/2,-1/2,1) \end{math}, so that \begin{math} u_{Q(t)}=tP_{2} \end{math} in~\eqref{eq:kernel-harmonic}, where \begin{math} P_{2} \end{math} is the degree-two axial harmonic in~\eqref{eq:legendre-p2}.
For the reduced energy in~\eqref{eq:reduced-energy}, we write \begin{math} \Phi(t,m,\lambda):=\Phi(Q(t),m,\lambda) \end{math}.
The reduced stationarity equation in the axial class is \begin{math} \partial_{t}\Phi(t,m,\lambda)=0 \end{math}.
Since \begin{math} t=0 \end{math} represents the ball that is critical for every mass, this derivative has a factor \begin{math} t \end{math}, as shown in~\eqref{eq:quotient}.
Specifically,
\begin{equation*}
    \frac{5}{4 \pi} \partial_{t} \Phi(t,m,\lambda) = t\, h(m, \lambda,t), \qquad h(m,\lambda,0) = q_{2}(m, \lambda).
\end{equation*}
Thus a necessary condition for bifurcation at fixed \begin{math} \lambda \end{math} is \begin{math} q_2(m,\lambda)=0 \end{math}.
Both simple roots give bifurcation for \begin{math} \lambda \end{math} just below \begin{math} \lambda_* \end{math}. At \begin{math} \lambda=\lambda_* \end{math} the double root does not give bifurcation as \begin{math} m \end{math} varies.

The calculation of the cubic coefficient, see~\eqref{eq:C3}, shows that the cubic term in the reduced energy vanishes at the double root \begin{math} (20,\lambda_{*}) \end{math} of \begin{math} q_{2} \end{math}.
The fourth-order calculation in Lemma~\ref{thm:vertex} then gives
\begin{equation}
\label{eq:C4star}
    \Phi(t, 20, \lambda_{*})= C_{4}^{*} t^{4} + O(t^{5}), \qquad
        C_{4}^{*} = \frac{7632 \pi}{15925} > 0.
\end{equation}
The volume-preserving ellipsoids and the domains used to compute \begin{math} \Phi(t,20,\lambda_{*}) \end{math} both have radial displacement \begin{math} tP_{2}+O(t^{2}) \end{math} from the unit sphere.
Solving the equation in the orthogonal complement changes the degree-four component of the radial displacement at order \begin{math} t^{2} \end{math}, which lowers the coefficient of \begin{math} t^{4} \end{math} in the energy from the ellipsoidal value \begin{math} 36\pi/35 \end{math} to \begin{math} C_{4}^{*} \end{math}, as computed in \eqref{eq:quarticcalc}.

This quartic coefficient determines the \begin{math} t^{2} \end{math} term in \begin{math} h \end{math}.
With \begin{math} \eta = \lambda_{*} - \lambda \end{math}, the expansion is
\begin{equation}
\label{eq:introleadingh}
    h = - 400 \eta + \frac{1}{100} (m - 20)^{2}+ \frac{6}{35}(m - 20)\, t
        + \frac{7632}{3185} t^{2} + R.
\end{equation}
The remainder satisfies \begin{math} R=O(\lvert\eta\rvert r+r^{3}) \end{math} uniformly near \begin{math} (20,\lambda_{*},0) \end{math} with \begin{math} r=\lvert m-20\rvert+\lvert t\rvert \end{math}, as shown in \eqref{eq:differentiatedremainder}.
The factor \begin{math} r \end{math} in the parameter-dependent error comes from the exact identity \begin{math} h(20,\lambda,0)=q_{2}(20,\lambda)=-400\eta \end{math}.
At \begin{math} \lambda=\lambda_{*} \end{math}, only the cubic-order bound \begin{math} R=O(r^{3}) \end{math} remains.
Completing the square in the terms of \eqref{eq:introleadingh} that are quadratic in \begin{math} (m-20,t) \end{math} gives
\begin{equation*}
   \frac{1}{100}\left\lparen m-20+\frac{60}{7}t\right\rparen^{2}
       +\left\lparen\frac{7632}{3185}-\frac{36}{49}\right\rparen t^{2}.
\end{equation*}
Both coefficients are positive.
The estimate \begin{math} D^{2}_{m,t}R=O(\lvert\eta\rvert+r) \end{math} from \eqref{eq:differentiatedremainder} then gives positive eigenvalues of \begin{math} D^{2}_{m,t}h \end{math} in a fixed small disk about \begin{math} (20,0) \end{math} for all nearby \begin{math} \lambda \end{math}.
For small \begin{math} \eta>0 \end{math}, \begin{math} h \end{math} is negative at the center and positive on the boundary.
For each direction \begin{math} \theta \end{math}, the radial segment \begin{math} (m,t)=(20,0)+\rho(\cos\theta,\sin\theta) \end{math} from the center to the boundary of the disk meets \begin{math} h=0 \end{math} exactly once.
These zeros form a closed curve, with the two zeros on \begin{math} t=0 \end{math} corresponding to \begin{math} \theta=0 \end{math} and \begin{math} \theta=\pi \end{math}.

On either arc the sign of \begin{math} t\,\partial_{t}h(m,\lambda,t) \end{math} determines the axial index.
Both coordinates \begin{math}(m-20)\end{math} and \begin{math} t \end{math} are \begin{math} O(\sqrt\eta)\end{math}.
Dividing them by \begin{math} \sqrt{\eta} \end{math} we obtain a curve which converges in \begin{math} C^{2} \end{math} to the ellipse given by dropping \begin{math} R \end{math} in \eqref{eq:introleadingh} and making the same change of scale.

\subsection{The connection without axial symmetry}
If we rotate the drop by \begin{math} R\in\mathrm{SO}(3) \end{math}, the matrix \begin{math} Q \end{math} in~\eqref{eq:kernel-harmonic} is replaced by \begin{math} RQR^{T} \end{math}.
The three eigenvalues of \begin{math} Q \end{math} have zero sum.
Let \begin{math} \varepsilon>0 \end{math} be so that \begin{math} W(Q,m,\lambda) \end{math} is defined whenever the Frobenius norm satisfies
\begin{math} \lvert Q\rvert<\varepsilon \end{math} and \begin{math} (m,\lambda) \end{math} is near \begin{math} (20,\lambda_{*}) \end{math}.
For each pair of invariants
\begin{equation*}
    S = \operatorname{tr} Q^{2}, \qquad T = \operatorname{tr} Q^{3}
\end{equation*}
realized by a traceless symmetric matrix \begin{math} Q \end{math} with
\begin{math} \lvert Q\rvert=\sqrt{S}<\varepsilon \end{math}, we define
\begin{equation*}
    \varphi(m, \lambda, S, T) := \Phi(Q, m, \lambda),
\end{equation*}
where \begin{math} \Phi \end{math} is the reduced energy in~\eqref{eq:reduced-energy}.
This definition is independent of the choice of \begin{math} Q \end{math} by rotational invariance, since the eigenvalues of \begin{math} Q \end{math} are the roots of
\begin{equation*}
    r^{3}-\frac{S}{2}r-\frac{T}{3}=0 .
\end{equation*}
All three are real precisely when
\begin{equation*}
    S \geq 0, \qquad 6 T^{2} \leq S^{3}.
\end{equation*}
On the boundary \begin{math} 6T^{2}=S^{3} \end{math}, with \begin{math} S>0 \end{math}, two roots are equal and the solution is axial after a rotation.
In the interior region \begin{math} S \end{math} and \begin{math} T \end{math} are independent and the equations to be solved are \begin{math} \partial_{S} \varphi = \partial_{T} \varphi = 0 \end{math}.
In Section~\ref{sec:fulloval} we use Schwarz's theorem to obtain a smooth extension of \begin{math} \varphi \end{math} to a neighborhood of \begin{math} (S,T)=(0,0) \end{math}.

\begin{figure}[!htbp]
\centering\includegraphics[width=0.98\textwidth]{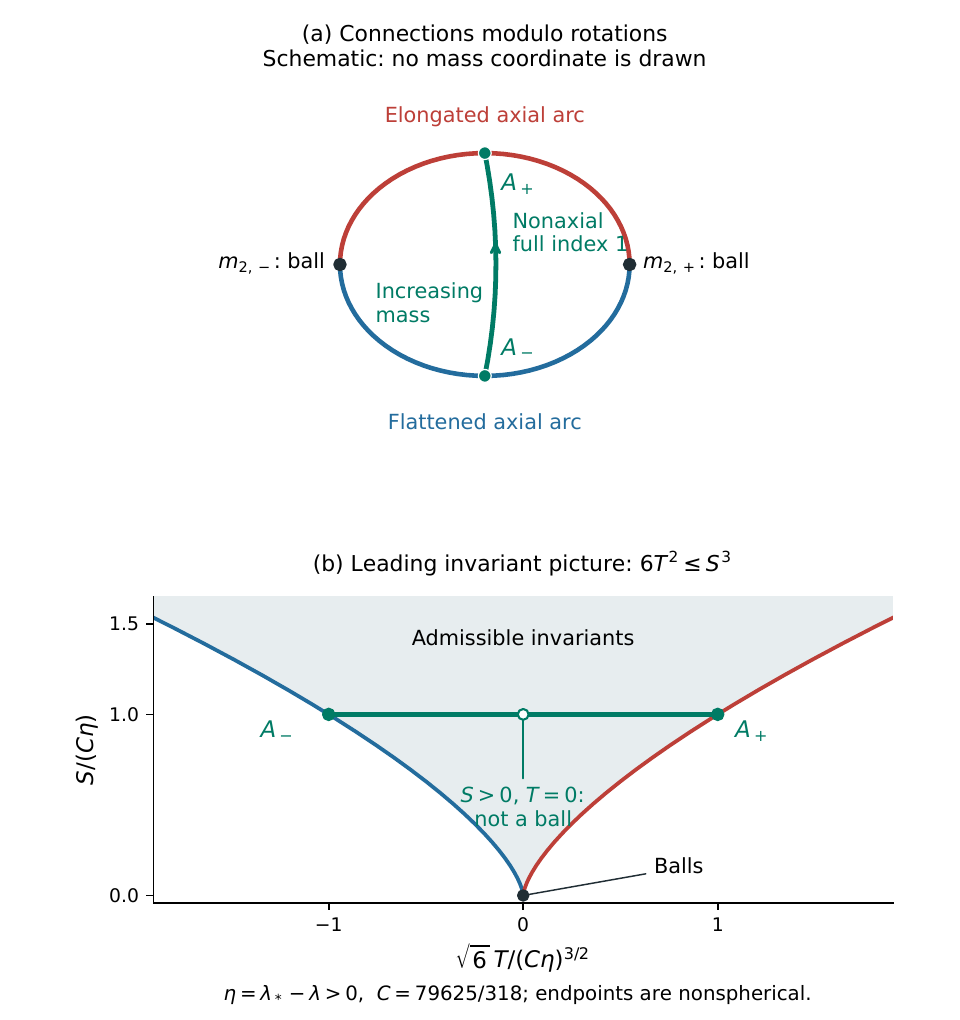}
\caption{(a) The green arc joins the flattened drop \begin{math} A_{-} \end{math} to the elongated drop \begin{math} A_{+} \end{math}.
The two black dots correspond to balls.
There is no mass axis in (a).
(b) In the variables \begin{math} S,T \end{math} the same arc is given to first order by
\begin{math} S=C\eta \end{math}, \begin{math} -(C\eta)^{3/2}/\sqrt{6}\leq T\leq(C\eta)^{3/2}/\sqrt{6} \end{math}, where \begin{math} C = 79625/318 \end{math} and \begin{math} \eta=\lambda_{*}-\lambda \end{math}.
At \begin{math} T=0 \end{math} the drop is nonspherical since \begin{math} S>0 \end{math}.
The mass increases from \begin{math} A_{-} \end{math} to \begin{math} A_{+} \end{math}.}
\label{fig:nonaxialconnection}
\end{figure}

Instead of fixing the mass we now fix \begin{math} T \end{math} and solve for \begin{math} (m, S) \end{math}.
At \begin{math} (m,\lambda,S,T)=(20,\lambda_{*},0,0) \end{math} we have
\begin{equation*}
   \partial_{Sm} \varphi=0,\qquad \partial_{SS} \varphi=\frac{8}{9}C_{4}^{*},\qquad \partial_{Tm} \varphi=\frac{32\pi}{525},
\end{equation*}
where \begin{math} C_{4}^{*} \end{math} is given by~\eqref{eq:C4star}.
In particular, the determinant with respect to \begin{math} (m,S) \end{math} is \begin{math} -\partial_{SS} \varphi\partial_{Tm} \varphi\neq0 \end{math}.
Hence, there exist two smooth functions \begin{math} m = m (\lambda, T) \end{math} and \begin{math} S = S (\lambda, T) \end{math} with values \begin{math} (20, 0) \end{math} at \begin{math} (\lambda_{*},0) \end{math}.
For \begin{math} \eta > 0 \end{math} we shall see that
\begin{equation*}
    S = \frac{79625}{318} \eta + O(\eta^{3/2}), \qquad m = 20 + O(\eta)
\end{equation*}
whenever \begin{math} 6 T^{2} \leq S^{3} \end{math}.
This last inequality restricts \begin{math} T \end{math} to a single interval \begin{math} \left\lbrack T_{-}, T_{+} \right\rbrack \end{math}.
At either end two eigenvalues coincide, so the arc begins and ends on the curve of Theorem~\ref{thm:oval}.
At \begin{math} T = 0 \end{math} we still have \begin{math} S > 0 \end{math} and the eigenvalues of \begin{math} Q \end{math} are precisely \begin{math}\big(-\sqrt{S/2}, 0, \sqrt{S/2}\big)\end{math}.
This explains why the middle green arc in Figure~\ref{fig:nonaxialconnection} misses the ball.

\subsection{The index and the variation of the mass}
Determining the index along the arc requires expanding the energy to sixth order.
At an interior point of the arc, fix \begin{math} m \end{math} and \begin{math} \lambda \end{math} at their values at that point.
After solving the complementary equation and identifying rotations, a perturbation at an interior point of the arc is described by independent increments \begin{math} \delta S \end{math} and \begin{math} \delta T \end{math} of the shape invariants \begin{math} S=\operatorname{tr}Q^{2} \end{math} and \begin{math} T=\operatorname{tr}Q^{3} \end{math}.
The second derivative of the reduced energy \begin{math} \varphi(m,\lambda,S+\varepsilon\,\delta S,T+\varepsilon\,\delta T) \end{math} at \begin{math} \varepsilon=0 \end{math} is
\begin{equation*}
    \partial_{SS} \varphi\,(\delta S)^{2}
    + 2\partial_{ST} \varphi\,\delta S\,\delta T
    + \partial_{TT} \varphi\,(\delta T)^{2}.
\end{equation*}
The fourth order term gives \begin{math} \partial_{SS} \varphi>0 \end{math}, so completing the square in \begin{math} \delta S \end{math} gives
\begin{equation*}
    \partial_{SS} \varphi\left\lparen \delta S + \frac{\partial_{ST} \varphi}{\partial_{SS} \varphi}\,\delta T \right\rparen^{2}
    + \sigma\,(\delta T)^{2},
    \qquad \sigma = \partial_{TT} \varphi-\frac{(\partial_{ST} \varphi)^{2}}{\partial_{SS} \varphi}.
\end{equation*}
Since \begin{math} S \end{math} is quadratic and \begin{math} T \end{math} cubic in \begin{math} Q \end{math}, we need the terms \begin{math} ST \end{math} and \begin{math} T^{2} \end{math} of degrees five and six.
The calculation in Appendix~\ref{app:sixth} gives \begin{math} \sigma<0 \end{math} near the double root.

This also gives the sign of the derivative \begin{math} dm/dT \end{math}.
Differentiating \begin{math} \partial_{S} \varphi = \partial_{T} \varphi = 0 \end{math} along the arc and eliminating \begin{math} dS/dT \end{math} we obtain
\begin{equation*}
    (\partial_{SS} \varphi\,\partial_{Tm} \varphi-\partial_{ST} \varphi\,\partial_{Sm} \varphi) \frac{dm}{dT}
        =-\sigma\partial_{SS} \varphi>0 .
\end{equation*}
By \eqref{eq:normalform}, the coefficients of \begin{math} S \end{math} and \begin{math} T \end{math} in \begin{math} \varphi \end{math} are \begin{math} (4\pi/15)q_{2} \end{math} and \begin{math} (4/3)C_{3} \end{math}, respectively.
At the double root \begin{math} (m,\lambda)=(20,\lambda_{*}) \end{math}, the first coefficient has zero mass derivative because \begin{math} \partial_{m}q_{2}=0 \end{math}.
Differentiating \eqref{eq:C3} at fixed \begin{math} \lambda \end{math} and using \begin{math} \partial_{mm}q_{2}=2\lambda_{*}=1/50 \end{math} at the double root gives
\begin{equation*}
    \partial_{Sm} \varphi=0,\qquad
    \partial_{Tm} \varphi=\frac{4}{3}\partial_{m}C_{3}
       =\frac{16\pi}{105}\,m\,\partial_{mm}q_{2}
       =\frac{32\pi}{525},
\end{equation*}
with the derivatives of \begin{math} \varphi \end{math} evaluated at \begin{math} (20,\lambda_{*},0,0) \end{math}.
Thus the coefficient of \begin{math} dm/dT \end{math} is positive on the whole arc for \begin{math} \lambda \end{math} close to \begin{math} \lambda_{*} \end{math}.

To test local minimality at either endpoint, we consider perturbations that break axial symmetry.
In an eigenbasis, the endpoint matrix has eigenvalues \begin{math} -t_{0}/2,-t_{0}/2,t_{0} \end{math} with \begin{math} t_{0}\neq 0 \end{math}.
We therefore consider the trace-free family
\begin{equation*}
    Q=\operatorname{diag}(-t/2+z,-t/2-z,t) .
\end{equation*}
The first two eigenvalues differ by \begin{math} 2z \end{math}, and the third remains distinct for \begin{math} (t,z) \end{math} near \begin{math} (t_{0},0) \end{math}.
Keeping the mass fixed we solve \begin{math} \partial_{t}\Phi=0 \end{math} for \begin{math} t \end{math} as a function of \begin{math} z \end{math}.
The energy decreases by \begin{math} c z^{4}+O(z^{6})\end{math}, with \begin{math} c>0 \end{math}, even though the index is zero.
See \eqref{eq:endpointquartic}.

\section{The constrained equation and its reduction}\label{sec:preliminaries}

\subsection{Scaling and stationary equation}
We distinguish the physical attraction strength \begin{math} \kappa \geq 0 \end{math} from the rescaled parameter \begin{math} \lambda \end{math} in \eqref{eq:energy}.
For a drop \begin{math} E \subset \mathbb{R}^{3} \end{math} of finite perimeter and surface-tension coefficient \begin{math} \varepsilon > 0 \end{math}, the physical energy is given by
\begin{equation*}
    \mathcal{F}_{\varepsilon, \kappa} (E) \coloneqq \varepsilon \operatorname{Per} (E) + \frac{1}{2} \int_{E} \! \int_{E} \frac{1}{\left\lvert x - y \right\rvert} \, dx \, dy +
        \frac{\pi \kappa}{3} \int_{E} \! \int_{E} \left\lvert x - y \right\rvert^{2} dx \, dy.
\end{equation*}
The dilation \begin{math}\widehat E = \varepsilon^{-1/3} E \end{math} leads to
\begin{equation*}
    m = \lvert \widehat E\rvert = \lvert E\rvert/\varepsilon, \qquad \lambda =
        \varepsilon \kappa, \qquad  \mathcal{F}_{1, \lambda}(\widehat E) =
        \varepsilon^{-5/3} \mathcal{F}_{\varepsilon, \kappa}(E).
\end{equation*}
Writing \begin{math} \widehat E = R_{m} \Omega \end{math}, where \begin{math} R_{m} = (3 m/(4 \pi))^{1/3} \end{math} and \begin{math} \left\lvert \Omega \right\rvert = 4 \pi/3 \end{math}, gives
\begin{equation}
\label{eq:scaling}
    \mathcal{F}_{\varepsilon, \kappa} (E) = \varepsilon^{5/3} \left\lparen \frac{3
        m}{4 \pi} \right\rparen^{2/3} \mathcal{E}_{m, \lambda} (\Omega), \qquad m =
        \lvert E\rvert/\varepsilon, \quad \lambda = \varepsilon \kappa.
\end{equation}
For the remainder we use \begin{math} \varepsilon = 1 \end{math}, so that \begin{math} m = \left\lvert E \right\rvert \end{math} and \begin{math} \lambda = \kappa \end{math}.
This convention, for \begin{math} \lambda = 0 \end{math}, gives the first classical bifurcation mass \begin{math} m = 10 \end{math}.
In the notation of Xu and Du~\cite{XuDu}, with Coulomb kernel \begin{math} 1/(4 \pi \left\lvert x - y \right\rvert) \end{math} and fissility \begin{math} \chi = V/(40 \pi) \end{math}, one has \begin{math} m = V/(4 \pi) = 10 \chi \end{math}.

A smooth domain \begin{math} \Omega \end{math} is critical if and only if, for some constant \begin{math} \Lambda \end{math} and all \begin{math} x\in\partial\Omega \end{math},
\begin{equation}
\label{eq:EL}
    H_{\partial \Omega}(x)+ \frac{3 m}{4 \pi} \int_{\Omega} \frac{1}{\left\lvert x - y
        \right\rvert} \, dy + \frac{3 \lambda m^{2}}{8 \pi} \int_{\Omega} \left\lvert x - y \right\rvert^{2} dy =
        \Lambda.
\end{equation}
Here \begin{math} H \end{math} denotes the mean-curvature operator and equals \begin{math} 2 \end{math} on the unit sphere.

\subsection{A centered volume chart}\label{sec:chart}
We fix a H\"older exponent \begin{math} 0 < \gamma < 1 \end{math} and write
\begin{align*}
    \mathcal{X} & := \left\lbrace u \in C^{2, \gamma}(\mathbb{S}^{2}):\;
        \int_{\mathbb{S}^{2}} u = 0, \ \int_{\mathbb{S}^{2}} \omega u = 0 \right\rbrace, \\
    \mathcal{Y} & := \left\lbrace f \in C^{0, \gamma}(\mathbb{S}^{2}):\;
        \int_{\mathbb{S}^{2}} f = 0, \ \int_{\mathbb{S}^{2}} \omega f = 0 \right\rbrace.
\end{align*}
The integral conditions impose \begin{math} L^{2}(\mathbb{S}^{2}) \end{math}-orthogonality to the spherical harmonics of degrees zero and one, which are spanned by the constant function and the three coordinate functions, respectively.
All integrals on \begin{math} \mathbb{S}^{2} \end{math} use its usual surface measure.
We normalize the Legendre polynomials by \begin{math} P_{k} (1) = 1 \end{math}.

\begin{lemma}\label{lem:chart}
For \begin{math} u \in \mathcal{X} \end{math} sufficiently small there are unique smooth scalar and vector functions \begin{math} c(u) \end{math} and \begin{math} \mathbf b(u) \end{math}, vanishing with their first derivatives at zero, such that
\begin{equation}
\label{eq:chart}
    r_{u}(\omega) = 1 + u(\omega)+ c(u) + \mathbf b(u)
        \cdot \omega, \qquad \Omega_{u} = \left\lbrace \rho \omega : 0 \leq \rho < r_{u}(\omega),\; \omega\in\mathbb S^2\right\rbrace
\end{equation}
has volume \begin{math} 4 \pi/3 \end{math} and barycenter zero.
The chart is rotation equivariant.
If \begin{math} u = tP_{2} \end{math}, then
\begin{equation}
\label{eq:chartsecond}
    c(tP_{2}) = - \frac{t^{2}}{5} + O(t^{3}), \qquad
    \mathbf b(tP_{2}) = O(t^{3}).
\end{equation}
\end{lemma}
\begin{proof}[Proof of Lemma~\ref{lem:chart}]
The prescribed volume and zero barycenter give the equations
\begin{equation*}
    \frac{1}{3} \int_{\mathbb{S}^{2}} r_{u}^{3} = \frac{4 \pi}{3}, \qquad \frac{1}{4}
        \int_{\mathbb{S}^{2}} \omega r_{u}^{4} = 0.
\end{equation*}
At \begin{math} u=0 \end{math}, \begin{math} c=0 \end{math}, \begin{math} \mathbf b=0 \end{math} the derivative with respect to \begin{math} (c, \mathbf b) \end{math} is \begin{math} (c, \mathbf b) \mapsto (4 \pi c, (4 \pi/3) \mathbf b) \end{math}, while the derivative with respect to \begin{math} u \end{math} is zero by the two orthogonality conditions.
The implicit function theorem gives \begin{math} c,\mathbf b \end{math} with \begin{math} Dc (0) = D\mathbf b (0) = 0 \end{math}.
Uniqueness gives equivariance under every orthogonal transformation.
In particular for \begin{math} u = tP_{2} \end{math}, reflection \begin{math} \omega\mapsto-\omega \end{math} gives \begin{math} \mathbf b(tP_{2})=0 \end{math}.
Expanding the volume equation yields \begin{math} c(tP_{2}) = -t^{2}/(4\pi)\int_{\mathbb{S}^{2}} P_{2}(\omega_{3})^{2}\,d\omega + O(t^{3}) \end{math}, and \eqref{eq:chartsecond} follows from \begin{math} \int_{\mathbb{S}^{2}} P_{2}(\omega_{3})^{2}\,d\omega = 4\pi/5 \end{math}.
\end{proof}

In the chart \eqref{eq:chart}, the energy \eqref{eq:energy} becomes 
\begin{equation*} 
    E_{m,\lambda}(u) := \mathcal{E}_{m,\lambda}(\Omega_{u}).
\end{equation*}
We write \begin{math} E_{p} \end{math} for \begin{math} p=(m,\lambda) \end{math} and omit the subscript when the parameters are fixed.
We denote its first and second variations with respect to \begin{math} u \end{math} by \begin{math} \delta E_{p}(u) \end{math} and \begin{math} \delta^{2}E_{p}(u) \end{math}, respectively.
We now compute its \begin{math} L^{2} \end{math}-gradient. For a positive radial function \begin{math} r \end{math}, define the domain and its boundary by
\begin{equation*}
    \Omega[r] = \{\rho\omega : \omega\in\mathbb{S}^{2},\ 0\leq \rho<r(\omega)\},
    \qquad
    \partial\Omega[r] = \{r(\omega)\omega : \omega\in\mathbb{S}^{2}\}.
\end{equation*}
In particular, \begin{math} \Omega_u=\Omega[r_u] \end{math} in \eqref{eq:chart}.
The Euler--Lagrange operator \begin{math} \mathcal{L}_{m,\lambda} \end{math} assigns to \begin{math} r \end{math} the function on \begin{math} \mathbb{S}^{2} \end{math} whose value at \begin{math} \omega \end{math} is the left-hand side of \eqref{eq:EL} with \begin{math} \Omega=\Omega[r] \end{math} and \begin{math} x=r(\omega)\omega\in\partial\Omega[r] \end{math}.
Set \begin{math} f_{u} = r_{u}^{2}\mathcal{L}_{m,\lambda}(r_{u}) \end{math} and \begin{math} \mathbf z(\omega) = (1, \omega_{1}, \omega_{2}, \omega_{3})^{T} \end{math}.
The volume and first moment of the domain \begin{math} \Omega[r] \end{math} are given by
\begin{equation*}
    \Psi(r) := \left\lparen
        \frac{1}{3}\int_{\mathbb{S}^{2}} r(\omega)^{3}\,d\omega,\,
        \frac{1}{4}\int_{\mathbb{S}^{2}} \omega r(\omega)^{4}\,d\omega
    \right\rparen.
\end{equation*}
The derivative of this mapping at \begin{math} r_{u} \end{math}, in a radial direction \begin{math} v \end{math}, is
\begin{equation*}
    D\Psi(r_{u})[v] = \int_{\mathbb{S}^{2}} \mathbf{d}_{u}(\omega)\,v(\omega)\,d\omega,
    \qquad
    \mathbf{d}_{u}(\omega) = (r_{u}^{2}, r_{u}^{3}\omega_{1}, r_{u}^{3}\omega_{2}, r_{u}^{3}\omega_{3})^{T},
\end{equation*}
where the powers of \begin{math} r_{u} \end{math} are evaluated at \begin{math} \omega \end{math}.
The matrix of this derivative in the correction directions \begin{math} 1,\omega_{1},\omega_{2},\omega_{3} \end{math} is
\begin{equation*}
    B_{u} = \int_{\mathbb{S}^{2}} \mathbf{d}_{u}\,\mathbf z^{T}.
\end{equation*}
Since \begin{math} \Psi(r_{u}) \end{math} is constant on the chart, differentiation with respect to \begin{math} u \end{math} in the direction \begin{math} h \end{math} gives
\begin{equation*}
    (Dc(u)[h], D\mathbf b(u)[h])^{T} = - B_{u}^{-1} \int_{\mathbb{S}^{2}} \mathbf{d}_{u} h.
\end{equation*}
The matrix \begin{math} B_{u} \end{math} is invertible for small \begin{math} u \end{math} by Lemma~\ref{lem:chart}.
For \begin{math} h\in\mathcal{X} \end{math}, the path \begin{math} u+s h \end{math} induces the radial variation
\begin{equation}
\label{eq:radial-variation}
    \left.\frac{d}{ds}r_{u+s h}(\omega)\right|_{s=0}
        = h(\omega)+Dc(u)[h]+D\mathbf b(u)[h]\cdot\omega.
\end{equation}
The last two terms arise from the corrections that preserve the volume and barycenter along the path.
By the chain rule, the first variation of the energy along this path is
\begin{equation*}
    \delta E_{m,\lambda}(u)[h]
        = \int_{\mathbb{S}^{2}} f_{u}(\omega)
            \bigl(h(\omega)+Dc(u)[h]+D\mathbf b(u)[h]\cdot\omega\bigr)\,d\omega.
\end{equation*}
The formula for the derivatives of the corrections bounds both terms by a constant times \begin{math} \lVert h\rVert_{L^{2}} \end{math}, so the first variation extends continuously to the \begin{math} L^{2} \end{math}-closure of \begin{math} \mathcal{X} \end{math}, the orthogonal complement of the constants and coordinate functions.
The Riesz representation theorem gives a unique \begin{math} G(m,\lambda,u) \end{math} in this closed subspace such that
\begin{equation}
\label{eq:G}
    \delta E_{m, \lambda}(u)\left\lbrack h \right\rbrack =
        \int_{\mathbb{S}^{2}} G(m, \lambda, u)\, h,\quad\text{ for }\; h \in \mathcal{X}.
\end{equation}
Writing \begin{math} \Pi_{\geq 2} \end{math} for the orthogonal projection onto this subspace, substitution of the correction terms gives
\begin{equation}
\label{eq:explicitgradient}
    G (u) = \Pi_{\geq 2} \left\lbrack f_{u} - \mathbf{d}_{u}^{T} B_{u}^{-T}
        \int_{\mathbb{S}^{2}} \mathbf z f_{u} \right\rbrack.
\end{equation}
Since \begin{math} f_{u} \end{math} and the components of \begin{math} \mathbf{d}_{u} \end{math} are \begin{math} C^{0,\gamma} \end{math} and the projection subtracts only smooth modes, it follows that \begin{math} G(m,\lambda,u)\in\mathcal{Y} \end{math}.
Notice that
\begin{equation*}
    \int_{\mathbb S^{2}}\mathbf z\,r_{u}^{2}=B_{u}^{T}
    \begin{pmatrix}1\\0\\0\\0\end{pmatrix}.
\end{equation*}
Hence, the projection formula is invariant under addition of a constant to \begin{math} \mathcal{L}_{m,\lambda}(r_{u}) \end{math}.
For the linearization at the ball, we therefore use the difference \begin{math} \mathcal{L}_{m,\lambda}(r_{u})-\mathcal{L}_{m,\lambda}(1) \end{math}.

\begin{lemma}[Smoothness and criticality]\label{lem:smooth}
There exists a neighborhood \begin{math}\;\mathcal{U} \end{math} of \begin{math} (0,\infty)\times\mathbb{R}\times\{0\} \end{math} in \begin{math} (0,\infty)\times\mathbb{R}\times\mathcal{X} \end{math} such that \begin{math} G\in C^{\infty}(\mathcal{U};\mathcal{Y}) \end{math}.
The map \begin{math} G \end{math} is rotationally equivariant and satisfies \begin{math} G(m,\lambda,0)=0 \end{math}.
For fixed \begin{math} m \end{math} and \begin{math} \lambda \end{math}, the zeros of \begin{math} G(m,\lambda,\cdot) \end{math} correspond under the chart to the centered domains \begin{math} \Omega_{u} \end{math} that are critical points of \begin{math} \mathcal{E}_{m,\lambda} \end{math} under the volume constraint \begin{math} |\Omega_{u}|=4\pi/3 \end{math}.
\end{lemma}
\begin{proof}[Proof of Lemma~\ref{lem:smooth}]
For fixed \begin{math} m \end{math} and \begin{math} \lambda \end{math}, write \begin{math} \mathcal{E}(r):=\mathcal{E}_{m,\lambda}(\Omega[r]) \end{math} for the energy in \eqref{eq:energy} expressed as a function of the radial profile.
Its first variation in the direction \begin{math} h \end{math} is
\begin{equation*}
    \delta \mathcal{E}(r)[h]= \int_{\mathbb{S}^{2}} r^{2} \bigg(H +
        \frac{3 m}{4 \pi} \int_{\Omega[r]} \frac{1}{\left\lvert r(\omega)\omega - y
        \right\rvert} \, dy + \frac{3 \lambda m^{2}}{8 \pi} \int_{\Omega[r]} \left\lvert r(\omega)\omega - y \right\rvert^{2}dy \bigg) h.
\end{equation*}
This follows because the normal speed is \begin{math} h \omega \cdot \nu \end{math} and the surface Jacobian times \begin{math} \omega \cdot \nu \end{math} is \begin{math} r^{2} \end{math}.
Substituting \eqref{eq:chart}, its derivative and the finitely many constraint functionals defines \eqref{eq:G} in \begin{math} C^{0, \gamma} \end{math}.

The map assigning to a radial profile its mean curvature pulled back to the unit sphere is smooth from the cone \begin{math} \{r\in C^{2,\gamma}(\mathbb{S}^{2}) : r>0 \text{ in } \mathbb{S}^{2}\} \end{math} to \begin{math} C^{0,\gamma}(\mathbb{S}^{2}) \end{math}.
For the Newtonian potential evaluated on the boundary we use \cite[Proposition 2.2]{DGM}, based on \cite[Propositions~7 and 8]{Frank}.
For later use, we specify the change of variables \begin{math} \Theta_{u} : B_{1} \to \Omega_{u} \end{math}.
Let \begin{math} \chi \end{math} be a smooth function satisfying \begin{math} \chi\equiv 0 \end{math} on \begin{math} \rho\leq 1/2 \end{math} and \begin{math} \chi\equiv 1 \end{math} near \begin{math} \rho=1 \end{math}, and define the deformation
\begin{equation}\label{eq:radial-deformation}
    \Theta_{u}(\rho\omega)
    :=\bigl\lparen \rho+\chi(\rho)
         \lparen r_{u}(\omega)-1\rparen\bigr\rparen\omega .
\end{equation}
For small \begin{math} u \end{math} it defines a diffeomorphism taking \begin{math} \omega \end{math} into \begin{math} r_{u}(\omega)\omega \end{math} on the sphere; it equals the identity in a neighborhood of the origin. The map \begin{math} u\mapsto\Theta_{u} \end{math} is smooth from a neighborhood of zero in \begin{math} \mathcal{X}\subset C^{2,\gamma}(\mathbb{S}^{2}) \end{math} into \begin{math} C^{2,\gamma}(\overline{B}_{1};\mathbb{R}^{3}) \end{math}.

For the attractive potential it suffices to use the identity
\begin{equation}
\label{eq:U2}
    \int_{\Omega} \left\lvert x - y \right\rvert^{2}dy = \left\lvert \Omega \right\rvert \left\lvert x \right\rvert^{2} - 2 x
        \cdot \int_{\Omega} y \, dy + \int_{\Omega} \left\lvert y \right\rvert^{2}dy
\end{equation}
since the three moments on the right are integrals of polynomials in the radial function.
Together with \eqref{eq:explicitgradient}, this proves smoothness.
All the operations commute with orthogonal transformations, including reflections.

If \begin{math} G \end{math} vanishes, the first variation vanishes subject to both constraints. Thus there are a constant \begin{math} \Lambda \end{math} and a vector \begin{math} a \end{math} such that, for every \begin{math} x\in\partial\Omega_{u} \end{math},
\begin{equation*}
    H_{\partial\Omega_{u}}(x) + \frac{3 m}{4 \pi} \int_{\Omega_{u}} \frac{1}{\left\lvert x - y \right\rvert} \, dy +
        \frac{3 \lambda m^{2}}{8 \pi} \int_{\Omega_{u}} \left\lvert x - y \right\rvert^{2}dy = \Lambda + a
        \cdot x.
\end{equation*}
Translate the domain with constant velocity \begin{math} v \end{math}.
Neither the energy nor the volume changes, while the derivative of the first moment is \begin{math} \left\lvert\Omega\right\rvert v \end{math}.
It follows \begin{math} 0 = a \cdot (v \left\lvert \Omega \right\rvert) \end{math} for every \begin{math} v\in\mathbb{R}^{3} \end{math}, thus \begin{math} a=0 \end{math}.
Conversely, \eqref{eq:EL} implies stationarity on the chart. In particular, the unit ball \begin{math} B_{1} \end{math} satisfies \eqref{eq:EL} and corresponds to \begin{math} u=0 \end{math}.
\end{proof}

We now record the estimates we shall use.
For \begin{math} p = (m, \lambda) \end{math} close to \begin{math} (20,\lambda_{*}) \end{math} write \begin{math} L(p):=D_{u}G(p,0)\end{math}.
Taylor's formula gives
\begin{equation*}
    G (p, u) = L(p) u + \tfrac{1}{2} D_{u}^{2} G(p, 0)[u, u]+ R(p, u), \quad
    \|R(p, u)\|_{0, \gamma} \leq C \|u \|_{C^{2,\gamma}(\mathbb{S}^2)}^{3}.
\end{equation*}
For fixed \begin{math} p \end{math}, the first-order Taylor expansion of \begin{math} D_{u}G(p,\cdot) \end{math} at \begin{math} u=0 \end{math} and the zeroth-order expansion of \begin{math} D^{2}_{u}G(p,\cdot) \end{math} at the same point give the remainder estimates
\begin{equation*}
   \|D_{u}R(p,u)\|_{\mathcal{L}(\mathcal{X},\mathcal{Y})}\leq C\|u\|_{C^{2,\gamma}(\mathbb{S}^2)}^{2},
   \qquad
   \|D_{u}^{2}R(p,u)\|_{\mathcal{L}^{2}(\mathcal{X};\mathcal{Y})}\leq C\|u\|_{C^{2,\gamma}(\mathbb{S}^2)}.
\end{equation*}

\subsection{The eigenvalues at the ball}\label{sec:spectral}
Let \begin{math} \mathcal{H}_{k} \end{math} denote the space of real spherical harmonics of degree \begin{math} k \end{math}.
We denote by \begin{math} \Pi_{k} \end{math} the orthogonal projection in \begin{math} L^{2} (\mathbb{S}^{2}) \end{math} onto \begin{math} \mathcal{H}_{k} \end{math}.
We denote by \begin{math} K \end{math} the Newtonian single-layer boundary operator on the unit sphere,
 with kernel normalized as in the liquid-drop linearization of \cite[Proposition~8]{Frank} as follows: for \begin{math} h\in C(\mathbb S^2) \end{math},
\begin{equation*}
    Kh(\omega) := \int_{\mathbb{S}^{2}} \frac{h(\eta)}{\left\lvert \omega -
        \eta \right\rvert} \, d \eta,\quad \omega\in\mathbb{S}^{2}.
\end{equation*}
For \begin{math} h\in\mathcal H_{k} \end{math} and \begin{math} 0\leq r<1 \end{math} the expansion of the Newton kernel in Legendre polynomials gives
\begin{equation*}
   \int_{\mathbb{S}^{2}}\frac{h(\eta)}{\left\lvert r\omega-\eta\right\rvert}\,d\eta
      =\frac{4\pi}{2k+1}r^{k}h(\omega) .
\end{equation*}
Passing to the limit as \begin{math} r\uparrow1 \end{math} we get \begin{math} K |_{\mathcal{H}_{k}} = 4 \pi/(2 k + 1) \end{math}.

\begin{proposition}[Linearization]\label{prop:spectrum}
On \begin{math} \mathcal{X} \end{math}, \begin{math} L = D_{u} G (m, \lambda, 0) \end{math} is symmetric for the \begin{math} L^{2} \end{math}-pairing and
\begin{equation}
\label{eq:L}
    Lh = (- \Delta_{\mathbb{S}^{2}} - 2) h + \frac{3 m}{4 \pi} \left\lparen Kh -
        \frac{4 \pi}{3} h \right\rparen + \lambda m^{2} h.
\end{equation}
In particular, on the space \begin{math} \mathcal{H}_{k} \end{math} of real spherical harmonics of degree \begin{math} k \end{math}, its eigenvalue is
\begin{equation}
\label{eq:spectrum}
    q_{k}(m, \lambda)= (k - 1)(k + 2) - 2 \frac{(k -1)}{2 k + 1} m + \lambda m^{2}, \qquad k \geq 2.
\end{equation}
The operator \begin{math} L \end{math} is Fredholm of index zero from \begin{math} \mathcal{X} \end{math} to \begin{math} \mathcal{Y} \end{math}, and if \begin{math} n \end{math} is the only degree with \begin{math} q_{n}=0 \end{math} its range is \begin{math} \mathcal{Y}\cap\mathcal{H}_{n}^{\perp} \end{math}, with orthogonality in \begin{math} L^{2} \end{math}.
\end{proposition}
\begin{proof}[Proof of Proposition~\ref{prop:spectrum}]
Let \begin{math} h \in\mathcal X \end{math}.
The variation of the mean curvature operator is, in our convention, \begin{math} DH = - (\Delta_{\mathbb{S}^{2}} + 2) h \end{math}.
For the potential we have
\begin{equation*}
  \int_{B_{1}}\frac{dy}{\left\lvert x-y\right\rvert}
   =2\pi(1-\left\lvert x\right\rvert^{2}/3),\qquad \left\lvert x\right\rvert\leq1.
\end{equation*}
For \begin{math} r=1+th \end{math} the two contributions to the derivative of the boundary potential are therefore
\begin{equation*}
    \int_{\mathbb S^{2}}\frac{h(\eta)}{\lvert\omega-\eta\rvert}\,d\eta
    + h\lparen\omega\rparen \left.\frac{d}{d\rho}\right|_{\rho=1}
          2\pi\lparen1-\rho^{2}/3\rparen
    =Kh\lparen\omega\rparen-\frac{4\pi}{3}h\lparen\omega\rparen.
\end{equation*}
In \eqref{eq:U2} the three moment derivatives are \begin{math} \int_{\mathbb{S}^{2}} h(\omega)\,d\omega \end{math}, \begin{math} \int_{\mathbb{S}^{2}} \omega h(\omega)\,d\omega \end{math} and \begin{math} \int_{\mathbb{S}^{2}} h(\omega)\,d\omega \end{math}, all zero.
Only the derivative of \begin{math} \left\lvert x\right\rvert^{2} \end{math} remains, giving \begin{math} 8 \pi h/3 \end{math}.
Substitution into \eqref{eq:explicitgradient}, after subtracting the constant \begin{math} \mathcal{L}_{m,\lambda}(1) \end{math} as above, proves \eqref{eq:L}.
On \begin{math} \mathcal H_{k} \end{math} we thus obtain
\begin{equation*}
    k(k+1)-2+
    \frac{3m}{4\pi}\left\lparen\frac{4\pi}{2k+1}-\frac{4\pi}{3}\right\rparen+\lambda m^{2}
    =q_{k}(m,\lambda).
\end{equation*}

The operator \begin{math}(- \Delta) \end{math} is an isomorphism between the indicated spaces and the lower order terms are compact from \begin{math} \mathcal X \end{math} to \begin{math} \mathcal Y \end{math}.
By symmetry, the range is contained in \begin{math} \mathcal Y\cap(\ker L)^\perp \end{math}. Both spaces have codimension \begin{math} \dim\ker L \end{math} in \begin{math} \mathcal Y \end{math}, since the Fredholm index is zero.
Finally \begin{math} q_{k} = k^{2} + O(k) \end{math}, so only finitely many eigenvalues can be nonpositive.
\end{proof}

At \begin{math} (m_{*}, \lambda_{*}) \end{math} we have \begin{math} q_{2}=0 \end{math}, \begin{math} q_{3} = 18/7 \end{math}, \begin{math} q_{4} = 26/3 \end{math}, and
\begin{equation*}
    q_{k} \geq (k - 1) (k + 2) - 16 > 0,\quad\text{ for }\;k \geq 5.
\end{equation*} 
Hence the kernel of \begin{math} L(m_{*},\lambda_{*}) \end{math} is \begin{math} \mathcal{H}_{2} \end{math}.
Moreover \begin{math} q_{k}/(1 + k (k + 1)) \to 1 \end{math} uniformly as \begin{math} k\to\infty \end{math} for the parameters in a compact set.
Consequently, for \begin{math} (m,\lambda) \end{math} close to \begin{math} (m_{*}, \lambda_{*}) \end{math},
\begin{equation*}
    \int_{\mathbb S^{2}}w Lw\geq c\left\lVert w\right\rVert_{H^{1}\lparen\mathbb{S}^{2}\rparen}^{2},
    \qquad w\in\mathcal X,\quad w\perp \mathcal{H}_{2},
\end{equation*}
for some constant \begin{math} c>0 \end{math} independent of the parameters.

\subsection{Solving the complementary equation}\label{sec:bif}
By Proposition~\ref{prop:spectrum} the operator
\begin{equation*}
     L(20,\lambda_{*}):\ \mathcal{H}_{2}^{\perp}\cap\mathcal X
                  \longrightarrow \mathcal{H}_{2}^{\perp}\cap\mathcal Y
\end{equation*}
is an isomorphism.
Since \begin{math} L(m,\lambda)\end{math} preserves these spaces and depends continuously on the parameters in the operator norm, its restriction remains invertible and
\begin{equation*}
  \left\lVert w\right\rVert_{C^{2,\gamma}(\mathbb{S}^2)}\leq C\left\lVert L(m,\lambda) w\right\rVert_{0,\gamma},
     \qquad w\in \mathcal{H}_{2}^{\perp}\cap\mathcal X ,
\end{equation*}
with \begin{math} C \end{math} independent of \begin{math} (m,\lambda) \end{math} near \begin{math} (20,\lambda_{*}) \end{math}.

Now recall the notation \begin{math} u_{Q} (\omega) := \omega \cdot Q \omega \end{math}, where \begin{math} Q\in \operatorname{Sym}_0(3,\mathbb R)\end{math}.
With \begin{math} p = (m, \lambda) \end{math}, the implicit function theorem applied to
\begin{equation}
\label{eq:complementary}
    (I - \Pi_{2}) G(p, u_{Q} + w) = 0,
\end{equation}
gives a unique smooth function \begin{math} w = W(Q, p)\in \mathcal{H}_{2}^{\perp} \cap \mathcal{X} \end{math} for small \begin{math} Q \end{math}.
Since \begin{math} L(p)u_{Q}=q_{2}u_{Q} \end{math} for all nearby \begin{math} p \end{math}, differentiation at \begin{math} Q = 0 \end{math} gives
\begin{equation}
\label{eq:Wbound}
    W(0, p) = 0, \qquad D_{Q} W(0, p) = 0, \qquad W(Q, p) = O(|Q|^2)
\end{equation}
in \begin{math} C^{2, \gamma} \end{math}, uniformly in \begin{math} p \end{math}.
By uniqueness, \begin{math} W \end{math} has all the symmetries of \begin{math} u_{Q} \end{math}.
For instance, if \begin{math} Q \end{math} has a double eigenvalue the corresponding domain is axial after a rotation, and for diagonal \begin{math} Q \end{math} it is invariant under reflection in each coordinate plane.
In the latter case the vector \begin{math}\mathbf{b} \end{math} in \eqref{eq:chart} is zero, a fact we use in Appendix~\ref{app:sixth}.

For \begin{math} Q \end{math} near zero in \begin{math} \operatorname{Sym}_{0}(3,\mathbb{R}) \end{math}, define the reduced energy by
\begin{equation*}
    \Phi(Q, p) := E_{p}(u_{Q} + W(Q, p))- E_{p}(0).
\end{equation*}
We denote the first and second variations with respect to \begin{math} Q \end{math} by \begin{math} \delta_{Q}\Phi \end{math} and \begin{math} \delta^{2}_{Q}\Phi \end{math}, respectively.
Since \begin{math} G \end{math} belongs to \begin{math} \mathcal{H}_{2} \end{math} and \begin{math} D_{Q} W \in \mathcal{H}_{2}^{\perp} \end{math}, for every \begin{math} P\in \operatorname{Sym}_{0}(3,\mathbb{R}) \end{math},
\begin{align*}
    \delta_{Q}\Phi(Q,p)[P]
      &=\int_{\mathbb S^{2}}G(p,u_{Q}+W)
         (u_{P}+D_{Q}W[P])\\
      &=\int_{\mathbb S^{2}}G(p,u_{Q}+W) u_{P}.
\end{align*}
As \begin{math} u_{P} \end{math} ranges over \begin{math} \mathcal{H}_{2} \end{math} this gives the equivalence
\begin{equation*}
     \delta_{Q}\Phi(Q,p)=0
        \quad\Longleftrightarrow\quad G(p,u_{Q}+W(Q,p))=0 .
\end{equation*}
Every nearby solution is obtained in this way, since \begin{math} \Pi_{2} u \end{math} determines \begin{math} Q \end{math} and the complementary equation \eqref{eq:complementary} has a unique small solution.

For \begin{math} Q = t \operatorname{diag} (- 1/2, - 1/2, 1) \end{math} the degree two component of the gradient is a multiple of \begin{math} P_{2} \end{math}.
In this case we also write \begin{math} W(m, \lambda, t)\end{math} for the correction, and \begin{math} \Phi(t,m,\lambda)\end{math} for the reduced energy.
Along this axial line we have \begin{math} u_{Q} = tP_{2} \end{math}, and \eqref{eq:Wbound} gives \begin{math} W(m,\lambda,t) = O(t^{2}) \end{math}.
Since \begin{math} G(p,0)=0 \end{math}, the chain rule gives \begin{math} \partial_{t}\Phi(0,m,\lambda)=0 \end{math} and
\begin{equation*}
    \partial_{tt}\Phi(0,m,\lambda)
        = \int_{\mathbb{S}^{2}} P_{2}\,L(m,\lambda)P_{2}
        = q_{2}(m,\lambda)\,\|P_{2}\|_{2}^{2},
\end{equation*}
where the last equality follows from \eqref{eq:spectrum}.
Dividing by \begin{math} N = \|P_{2}\|_{2}^{2} = 4\pi/5 \end{math} therefore makes the coefficient of \begin{math} t \end{math} equal to \begin{math} q_{2}(m,\lambda) \end{math}, so we can write
\begin{equation}
\label{eq:quotient}
    N^{-1} \partial_{t} \Phi = t h(m, \lambda, t), \qquad h(m, \lambda, 0) = q_{2}(m, \lambda).
\end{equation}
The function \begin{math} h \end{math} is smooth also at zero, since
\begin{equation*}
    h(m,\lambda,t)=\frac{1}{N}\int_{0}^{1}
       \partial_{tt}\Phi(\rho t,m,\lambda)\,d\rho .
\end{equation*}

\subsection{The second variation}\label{sec:hessianforms}
We solved the complementary equation \eqref{eq:complementary} in the class \begin{math} C^{2,\gamma} \end{math}.
To compare the Morse index of the constrained energy \begin{math} \mathcal{E}_{m, \lambda} \end{math} in~\eqref{eq:energy} in the chart \eqref{eq:chart} with that of the reduced energy \begin{math} \Phi(Q, m, \lambda) \end{math} in~\eqref{eq:reduced-energy}, we consider the constrained second variation on
\begin{equation*}
    \mathcal{V} = \left\lbrace v \in H^{1}\lparen\mathbb{S}^{2}\rparen:\; \int_{\mathbb{S}^{2}} v = 0, \ \int_{\mathbb{S}^{2}} v \omega
        = 0 \right\rbrace.
\end{equation*}
The derivative of the chart \eqref{eq:chart} sends a direction \begin{math} v\in\mathcal{V} \end{math} to the first-order radial variation \begin{math} \dot r \end{math} given by \eqref{eq:radial-variation} with \begin{math} h=v \end{math}.
The formula for the correction derivatives extends this map to \begin{math} \mathcal{V} \end{math}.
The constant and degree-one corrections ensure that \begin{math} D\Psi(r_{u})[\dot r]=0 \end{math}, so the volume and barycenter are fixed to first order.
Conversely, any \begin{math} H^{1} \end{math}-radial variation satisfying these linearized constraints decomposes into a part \begin{math} v\in\mathcal{V} \end{math} and a linear combination of \begin{math} 1,\omega_{1},\omega_{2},\omega_{3} \end{math}.
The invertibility of \begin{math} B_{u} \end{math} makes the coefficients of this combination unique, so they are exactly the correction coefficients in \eqref{eq:radial-variation}.
At the ball, \begin{math} u=0 \end{math}, both correction derivatives vanish and \begin{math} \dot r=v \end{math}.
In the axial class we use the subspace of \begin{math} \mathcal{V} \end{math} invariant under rotations about the third axis,
 with \begin{math} \mathcal{H}_{2} \end{math} replaced by \begin{math} \operatorname{span}\{P_{2}\} \end{math}.
By \eqref{eq:scaling}, the indices and the local minima for \begin{math} \mathcal{F}_{\varepsilon, \kappa} \end{math} and \begin{math} \mathcal{E}_{m, \lambda} \end{math} correspond at fixed \begin{math} m,\lambda \end{math}.

\begin{lemma}[Second variation]\label{lem:hessianforms}
For \begin{math} p = (m, \lambda) \end{math} in a fixed compact parameter neighborhood and \begin{math} u \end{math} in a sufficiently small \begin{math} C^{2, \gamma} \end{math}-chart,
 \begin{math} \delta^{2}E_{p}(u)\end{math} extends to a bounded symmetric form on~\begin{math} \mathcal{V} \end{math}.
For any two such pairs \begin{math}(p, u) \end{math} and \begin{math}(p_{*}, u_{*})\end{math}, there is a common constant \begin{math} C>0 \end{math} such that
\begin{equation}
\label{eq:formcontinuity}
    \left\lvert \lparen \delta^{2}E_{p}(u) - \delta^{2}
        E_{p_{*}}(u_{*}) \rparen [v, w]
        \right\rvert \leq C \bigl\lparen \|u - u_{*}\|_{C^{2,\gamma}(\mathbb{S}^2)} +|p - p_{*}|\bigr\rparen
        \| v \|_{H^{1}\lparen\mathbb{S}^{2}\rparen} \| w \|_{H^{1}\lparen\mathbb{S}^{2}\rparen}.
\end{equation}
Near \begin{math} (m_{*}, \lambda_{*}, u = 0) \end{math}, the second variation is uniformly coercive on \begin{math} \mathcal{H}_{2}^{\perp} \cap \mathcal{V} \end{math}.
At \begin{math} u=u_{Q}+W(Q,p)\end{math} with \begin{math} \delta_{Q}\Phi=0 \end{math},
\begin{equation*}
   \operatorname{ind} \delta^{2}E_{p}(u)=
   \operatorname{ind} \delta^{2}_{Q}\Phi,\qquad
   \ker \delta^{2}E_{p}(u)\simeq \ker \delta^{2}_{Q}\Phi.
\end{equation*} The assertions also hold on restricting to axial variations and replacing \begin{math} \mathcal{H}_{2} \end{math} by \begin{math} \operatorname{span}\{P_{2}\}\end{math}.
\end{lemma}

The proof of this lemma is provided in Appendix~\ref{app:forms}.

To deduce local minimality from the second variation, we use coercivity to bound the energy increase along small perturbations.
Suppose that \begin{math} v\in\mathcal X \end{math} satisfies \begin{math} \delta E_{p}(u)[v]=0 \end{math} and
\begin{math} \delta^{2}E_{p}(u)[v,v]\geq c\|v\|_{H^{1}(\mathbb{S}^{2})}^{2} \end{math} for some \begin{math} c>0 \end{math}.
If \begin{math} \|v\|_{C^{2,\gamma}(\mathbb{S}^2)} \end{math} is sufficiently small, \eqref{eq:formcontinuity} gives the same lower bound with \begin{math} c/2 \end{math} along the segment \begin{math} u+\rho v \end{math}, \begin{math} 0\leq\rho\leq1 \end{math}.
Taylor's formula then gives
\begin{equation}
\label{eq:coercive-energy-growth}
    E_{p}(u+v)-E_{p}(u)
        = \int_{0}^{1}(1-\rho)\delta^{2}E_{p}(u+\rho v)[v,v]\,d\rho
        \geq \frac{c}{4}\|v\|_{H^{1}(\mathbb{S}^{2})}^{2}.
\end{equation}
At a critical point with a coercive Hessian on \begin{math} \mathcal V \end{math}, this proves strict local minimality in the chart.

For the reduction, fix \begin{math} Q \end{math} and take \begin{math} u=u_{Q}+W(Q,p) \end{math} and \begin{math} v\in\mathcal{H}_{2}^{\perp}\cap\mathcal X \end{math}.
The complementary equation \eqref{eq:complementary} gives \begin{math} \delta E_{p}(u)[v]=0 \end{math}, and Lemma~\ref{lem:hessianforms} gives uniform coercivity in these directions.
Thus \eqref{eq:coercive-energy-growth} shows that the correction \begin{math} W(Q,p) \end{math} minimizes the energy locally among perturbations with degree-two component \begin{math} u_{Q} \end{math}, even when \begin{math} Q \end{math} is not a critical point of \begin{math} \Phi \end{math}.
In the proof of Lemma~\ref{thm:vertex}, this estimate controls the complementary directions at the degenerate ball, while the quartic term of the reduced energy controls the degree-two directions.

\section{The complete axial connection}\label{sec:unfolding}\label{sec:index}
To determine how the axial branches connect, we compute the cubic and quartic coefficients of the axial reduced energy.

\subsection{The cubic coefficient}
Consider the volume-preserving ellipsoids \begin{math} \Omega_{t} = T_{t} B_{1} \end{math} with
\begin{equation*}
    T_{t} = \operatorname{diag} (e^{-t/2}, e^{-t/2}, e^{t}).
\end{equation*}
Writing \begin{math} r_{t} \end{math} for the radial profile of \begin{math} \Omega_{t} \end{math}, we have \begin{math} \left.\partial_{t}r_{t}\right|_{t=0}=P_{2} \end{math}, so this family follows the axial degree-two direction to first order.
Along this family, the perimeter and the two interaction integrals have the exact expressions
\begin{align}
    \operatorname{Per} (\Omega_{t}) & = 4 \pi\int_{0}^{1} \sqrt{e^{t}
        (1 - z^{2}) + e^{-2 t} z^{2}} \, dz, \label{eq:ellP} \\
    \int_{\Omega_{t}} \int_{\Omega_{t}} \frac{1}{\left\lvert x - y \right\rvert} \, dx \, dy 
    & = (32\pi^{2}/15)\int_{0}^{1} \left\lbrack e^{-t} (1 - z^{2}) + e^{2 t} z^{2}
        \right\rbrack^{-1/2} \, dz, \label{eq:ellC} \\
    \int_{\Omega_{t}} \int_{\Omega_{t}} \left\lvert x - y \right\rvert^{2} \, dx \, dy 
    & = (32\pi^{2}/15)\frac{(2 e^{-t} + e^{2 t})}{3}. \label{eq:ellA}
\end{align}
The area formula follows from the cofactor transformation of the sphere's area measure.
For \eqref{eq:ellC}, the distribution of \begin{math} x - y \end{math} in \begin{math} B_{1} \times B_{1} \end{math} is radial, so a determinant-one linear transformation separates its angular and radial integrals.
For \eqref{eq:ellA}, use \begin{math} \int_{\Omega} \int_{\Omega} \left\lvert x - y \right\rvert^{2} \, dx \, dy = 2 \left\lvert \Omega \right\rvert \int_{\Omega} \left\lvert x \right\rvert^{2} \, dx \end{math} for centered sets.

Expanding in \begin{math} t \end{math} and using \begin{math} \int_{0}^{1} z^{2 j} \, dz = 1/(2 j + 1) \end{math} we get
\begin{align}
    (1/(4 \pi))\operatorname{Per} (\Omega_{t}) & = 1 + \frac{2}{5} t^{2} -
        \frac{2}{21} t^{3} + \frac{1}{70} t^{4} + O(t^{5}), \label{eq:ellseriesP} \\
    (15/(32\pi^{2}))\int_{\Omega_{t}} \int_{\Omega_{t}} \frac{1}{\left\lvert x - y \right\rvert} \, dx \, dy
     & = 1 - \frac{1}{5} t^{2} - \frac{1}{105} t^{3} + \frac{1}{28} t^{4} + O(t^{5}), \\
    (15/(32\pi^{2}))\int_{\Omega_{t}} \int_{\Omega_{t}} \left\lvert x - y \right\rvert^{2} \, dx \, dy &
        = 1 + t^{2} + \frac{1}{3} t^{3} + \frac{1}{4} t^{4} + O(t^{5}).
\end{align}
It follows that the coefficients of \begin{math} t^{2} \end{math} and \begin{math} t^{3} \end{math} in the energy of the ellipsoid are
\begin{equation*}
   \frac{2\pi}{5}q_{2},\qquad
   -\frac{8\pi}{21}-\frac{4\pi}{525}m+\frac{2\pi}{15}\lambda m^{2},
\end{equation*}
respectively, where \begin{math} q_{2}(m,\lambda)=4-\frac{2}{5}m+\lambda m^{2} \end{math} is the degree-two eigenvalue from \eqref{eq:spectrum}.

We want the cubic term of the reduced energy with \begin{math} t \end{math} the coefficient of \begin{math} P_{2} \end{math}.
For any path \begin{math} u = tv + t^{2} a + O(t^{3}) \end{math} in our coordinates the cubic term is
\begin{equation*}
   \langle Lv,a\rangle_{L^{2}}+\frac{1}{6}D^{3} E(0)[v,v,v].
\end{equation*}
For \begin{math} v=P_{2} \end{math} we have \begin{math} Lv=q_{2}P_{2} \end{math}.
In the reduced energy \begin{math} a \end{math} is orthogonal to \begin{math} P_{2} \end{math}.
For the ellipsoid its projection on this harmonic is \begin{math} -P_{2}/14 \end{math}, as we see by expanding
\begin{equation*}
    r_{t}(z)
       =\left\lbrack e^{t}(1-z^{2})+e^{-2t}z^{2}\right\rbrack^{-1/2},
       \qquad z=\omega_{3}.
\end{equation*}
Indeed
\begin{equation}
\label{eq:r2ell}
    r_{t} = 1 + tP_{2} + t^{2} \left\lparen - \frac{1}{5} - \frac{1}{14} P_{2} + \frac{27}{35}
        P_{4} \right\rparen + O(t^{3}).
\end{equation}
Since \begin{math} \left\lVert P_{2}\right\rVert_{L^{2}}^{2}=4\pi/5 \end{math}, we have to add \begin{math} 2\pi q_{2}/35 \end{math} to the cubic coefficient of the ellipsoid.
Thus, the cubic coefficient of the reduced energy is
\begin{equation}\label{eq:C3}
\begin{split}
   C_{3}(m,\lambda)
     &= -\frac{8\pi}{21}-\frac{4\pi}{525}m+\frac{2\pi}{15}\lambda m^{2}+\frac{2\pi}{35}q_{2}\\
     &= \frac{4\pi}{105}(3m\,\partial_{m}q_{2}-q_{2}) .
\end{split}
\end{equation}
In particular \begin{math} C_{3} \end{math} vanishes at the double root of \begin{math} q_{2} \end{math}.

Every rotation-invariant homogeneous polynomial of degree three on the space of symmetric traceless \begin{math} 3\times 3 \end{math} matrices is a multiple of \begin{math} \operatorname{tr}(Q^{3}) \end{math}.
Indeed, a symmetric homogeneous polynomial of degree three in three eigenvalues whose sum is zero is a multiple of their product.
Since \begin{math} \int_{\mathbb{S}^{2}} (\omega \cdot Q \omega)^{2} = (8 \pi/15) \operatorname{tr} Q^{2} \end{math} and \begin{math} \operatorname{tr}Q^{3}=3t^{3}/4 \end{math} on the axial line, we obtain
\begin{equation}\label{eq:normalform}
   \Phi(Q,p)
     =\frac{4\pi}{15}q_{2}\operatorname{tr}Q^{2}
       +\frac{4}{3}C_{3}\operatorname{tr}Q^{3}+O(|Q|^{4}).
\end{equation}

\subsection{The fourth order term}\label{sec:vertex}
At \begin{math} (m_{*},\lambda_{*}) \end{math}, the quadratic and cubic terms in \eqref{eq:normalform} vanish, so the quartic term determines local minimality of the ball and the leading behavior of the axial branch at fixed mass \begin{math} m_{*} \end{math}.

\begin{lemma}\label{thm:vertex}
Let \begin{math} \Omega(t)\end{math} be the domain given by \eqref{eq:chart} with \begin{math} u=tP_{2}+W(m,\lambda,t)\end{math}.
At \begin{math} (20, 1/100) \end{math} there holds
\begin{equation}
\label{eq:C4}
    \mathcal{E}(\Omega(t)) - \mathcal{E}(B_{1}) =
        C_{4}^{*} t^{4} + O(t^{5}),\quad \text{with }\; C_{4}^{*} = \frac{7632 \pi}{15925} > 0.
\end{equation}
The ball is a strict local minimum modulo translations.
For \begin{math} m=20 \end{math}, there is a branch of nonspherical critical domains \begin{math} \Omega(t) \end{math} with
\begin{equation}
\label{eq:vertexbranch}
    \lambda (t) = \frac{1}{100} - \frac{477}{79625} t^{2} + O(t^{3}),
        \qquad \mathcal{E}(\Omega(t)) - \mathcal{E}(B_{1})= - C_{4}^{*} t^{4} + O(t^{5}).
\end{equation}
\end{lemma}
\begin{proof}[Proof of Lemma~\ref{thm:vertex}]
We first compute \begin{math} C_{4}^{*} \end{math}.

We fix \begin{math} (m, \lambda) = (20, 1/100) \end{math}.
Here \begin{math} q_{2} = C_{3} = 0 \end{math}, while the complementary Hessian is positive by Section~\ref{sec:spectral}.

\paragraph{The equation in degree four.}
The coefficient of \begin{math} P_{2} \end{math} on the ellipsoid is \begin{math} t-t^{2}/14+O(t^{3})\end{math}, as shown by \eqref{eq:r2ell}.
Since \begin{math} q_{2} = C_{3} = 0 \end{math}, this change of parameter does not affect the fourth order term.

For \begin{math} r = 1 + tv \end{math} the second-order boundary expansions are
\begin{align}
    H & = 2 - t (\Delta_{\mathbb{S}^{2}} + 2) v + 2 t^{2} (v
        \Delta_{\mathbb{S}^{2}} v + v^{2}) + O(t^{3}), \label{eq:Hexp} \\
    \int_{\Omega[r]} \frac{dy}{\left\lvert r (\omega) \omega - y \right\rvert} & = \frac{4
        \pi}{3} + t \left\lparen Kv - \frac{4 \pi}{3} v \right\rparen + t^{2} \left\lparen
        \frac{\pi}{3} v^{2} - \frac{1}{2} vKv + \frac{3}{4} K(v^{2}) \right\rparen +
        O(t^{3}). \label{eq:Uexp}
\end{align}
See Appendix~\ref{app:geometry}.
For \begin{math} v=P_{2} \end{math} the nonconstant part of the quadratic term in the attractive potential is that of \begin{math} (4 \pi/3) v^{2} \end{math}.
Using the relations
\begin{equation*}
   P_{2}^{2}=\frac{1}{5}+\frac{2}{7}P_{2}+\frac{18}{35}P_{4},\qquad
   KP_{j}=\frac{4\pi}{2j+1}P_{j},
\end{equation*}
we obtain for the coefficient of \begin{math} t^{2}P_{4} \end{math} in \eqref{eq:EL}
\begin{equation}\label{eq:Q4}
   Q_{4}=\frac{18}{35}\left(-10+\frac{3m}{4}
     \left\lparen\frac{1}{3}-\frac{2}{5}+\frac{1}{3}\right\rparen+
       \frac{\lambda m^{2}}{2}\right)
   =-\frac{36}{7}+\frac{18m}{175}+\frac{9\lambda m^{2}}{35}.
\end{equation}
Substituting \begin{math} m=20 \end{math} and \begin{math} \lambda=1/100 \end{math} into \eqref{eq:Q4} gives \begin{math} Q_{4}=-72/35 \end{math} for the quadratic contribution of the first-order profile \begin{math} tP_{2} \end{math} to the degree-four equation.
The factor \begin{math} r^{2} \end{math} in \eqref{eq:explicitgradient} creates no further term since \begin{math} LP_{2}=0 \end{math}.
For the ellipsoid we must add \begin{math} q_{4}(27/35) = 234/35 \end{math} by \eqref{eq:r2ell}.
The ellipsoid has chart coordinate \begin{math} u=\Pi_{\geq 2}(r_t-1) \end{math}. Thus at \begin{math} (m,\lambda)=(20,1/100) \end{math},
\begin{equation}
\label{eq:rell}
    (I - \Pi_{2}) G(u) = t^{2} f_{4} P_{4} + O(t^{3}),
        \quad\text{with }\;f_{4} = \frac{162}{35}.
\end{equation}
No higher degree occurs at this order, since \begin{math} P_{2}^{2} \end{math} has degree four.

\paragraph{The correction to the ellipsoid.}
The coefficient of \begin{math} t^{4} \end{math} in the ellipsoid energy \begin{math} \mathcal{E}_{m,\lambda}(\Omega_{t}) \end{math} from \eqref{eq:energy} when \begin{math} (m,\lambda)=(20,1/100) \end{math} is \begin{math} 36\pi/35 \end{math}, by \eqref{eq:ellseriesP} and the two expansions following it.
Add \begin{math} t^{2} a P_{4} \end{math} to its coordinates in \eqref{eq:chart}.
By \eqref{eq:rell} and Taylor's formula the resulting coefficient turns out to be
\begin{equation*}
    \frac{36 \pi}{35} + f_{4} a \left\lVert P_{4} \right\rVert_{L^{2}}^{2} + \frac{1}{2} q_{4} a^{2} \left\lVert
        P_{4} \right\rVert_{L^{2}}^{2}.
\end{equation*}
After adding the correction, the coefficient of \begin{math} t^{2}P_{4} \end{math} on the left-hand side of the complementary equation \eqref{eq:complementary} is \begin{math} f_{4}+q_{4}a \end{math}.
Setting this coefficient to zero determines \begin{math} a=-f_{4}/q_{4} \end{math}.
The coefficient of \begin{math} t^{2}P_{4} \end{math} in the corrected radius is therefore
\begin{equation*}
    \frac{27}{35} - \frac{f_{4}}{q_{4}} = \frac{108}{455}.
\end{equation*}
With this choice of \begin{math} a \end{math} the complementary residual is \begin{math} O(t^{3}) \end{math}.
At the same degree-two amplitude the corrected profile therefore differs from the exact one by \begin{math} O(t^{3}) \end{math} in the complementary space, by invertibility there.
Since the first variation in that space vanishes at the exact profile, the energy error is \begin{math} O(t^{6}) \end{math}.
Finally, from \begin{math} \|P_{4}\|_{L^{2}}^{2}=4\pi/9 \end{math} we obtain
\begin{align}
\label{eq:quarticcalc}
    C_{4}^{*} & = \frac{36 \pi}{35} - \frac{1}{2} \frac{(162/35)^{2}}{26/3} \frac{4
        \pi}{9} = \frac{7632 \pi}{15925} > 0.
\end{align}
This proves \eqref{eq:C4}.

\paragraph{Local minimality of the ball.}
A rotation-invariant polynomial in \begin{math} Q \end{math} is a symmetric polynomial in its three eigenvalues.
Since their sum is zero, it is generated by \begin{math} \operatorname{tr} Q^{2} \end{math} and \begin{math} \operatorname{tr} Q^{3} \end{math}.
In degree four only \begin{math} (\operatorname{tr} Q^{2})^{2} \end{math} occurs; equivalently \begin{math} \operatorname{tr} Q^{4} = (\operatorname{tr} Q^{2})^{2}/2 \end{math}.
Its axial value determines it, giving
\begin{equation}
\label{eq:fullquartic}
    \Phi(Q) = \frac{4}{9} C_{4}^{*}(\operatorname{tr} Q^{2})^{2} + 
    O(|Q|^{5}),
\end{equation}
for the constant \begin{math} C_{4}^{*} \end{math} in~\eqref{eq:quarticcalc}. This is strictly positive for nonzero small \begin{math} Q \end{math}.

Write \begin{math} u=u_{Q}+W(Q)+w \end{math}, with \begin{math} w\perp \mathcal{H}_{2} \end{math}.
Applying \eqref{eq:coercive-energy-growth} in the complementary direction \begin{math} w \end{math} gives
\begin{equation*}
    E(u_{Q} + W(Q)+ w)-E(u_{Q} + W(Q))\geq c^{\prime} \left\lVert
        w \right\rVert_{H^{1}\lparen\mathbb{S}^{2}\rparen}^{2}.
\end{equation*}
Combining this with \eqref{eq:fullquartic} we obtain, for small \begin{math} \left\lVert u\right\rVert_{C^{2,\gamma}(\mathbb{S}^2)} \end{math},
\begin{equation*}
   E(u)-E(0)
    \geq c(|Q|^{4}+\left\lVert w\right\rVert_{H^{1}\lparen\mathbb{S}^{2}\rparen}^{2}),
\end{equation*}
which proves strict local minimality modulo translations.

At fixed mass \begin{math} m=20 \end{math}, the reduced energy becomes
\begin{equation*}
    \Phi(t, \lambda)= 160 \pi (\lambda - \lambda_{*}) t^{2} +
        C_{4}^{*} t^{4} + O(|\lambda - \lambda_{*}| |t|^{3} +
        \left\lvert t \right\rvert^{5}).
\end{equation*}
The critical point equation is equivalent to \begin{math} Nh(20,\lambda,t)=0 \end{math} for \begin{math} t\neq 0 \end{math}, where \begin{math} Nh \end{math}
is the smooth extension of \begin{math}\partial_{t}\Phi/t \end{math} from \eqref{eq:quotient}.
Taylor expansion of this quotient gives
\begin{equation*}
    Nh(20,\lambda,t)=320\pi(\lambda-\lambda_{*})+4C_{4}^{*}t^{2}
        +O(|\lambda-\lambda_{*}|\,|t|+|t|^{3}).
\end{equation*}
At \begin{math} (\lambda,t)=(\lambda_{*},0) \end{math}, the quotient vanishes and its derivative with respect to
\begin{math} \lambda \end{math} is \begin{math} 320\pi\neq 0 \end{math}.
The implicit function theorem therefore gives a unique smooth branch \begin{math} \lambda(t) \end{math}
with \begin{math} \lambda(0)=\lambda_{*} \end{math}.
Substituting \begin{math} \lambda=\lambda(t) \end{math} into the quotient equation gives
\begin{equation*}
    (320\pi+O(|t|))(\lambda(t)-\lambda_{*})=-4C_{4}^{*}t^{2}+O(|t|^{3}),
\end{equation*}
so \begin{math} \lambda(t)-\lambda_{*}=-C_{4}^{*}t^{2}/(80\pi)+O(t^{3})
    =-477t^{2}/79625+O(t^{3}) \end{math}.
Substitution proves the energy formula in \eqref{eq:vertexbranch}.
\end{proof}

\subsection{The equation for the axial curve}
For \begin{math} t\neq 0 \end{math}, the axial critical point equation reduces to
\begin{math} h(m,\lambda,t)=0 \end{math} by \eqref{eq:quotient}. The smooth extension to
\begin{math} t=0 \end{math} lets us study this zero set through the line of balls. We expand
\begin{math} h \end{math} near \begin{math} (20,\lambda_{*},0) \end{math} to see how varying
\begin{math} \lambda \end{math} changes the zero set in the \begin{math} (m,t) \end{math} plane.

On the line of balls, the divided equation is determined by the degree-two eigenvalue,
\begin{equation*}
    h(m,\lambda,0)=q_{2}(m,\lambda)
        =\frac{(m-20)^{2}}{100}+(\lambda-\lambda_{*})m^{2}.
\end{equation*}
Thus the double root at \begin{math} m=20 \end{math} gives the quadratic mass term at
\begin{math} \lambda=\lambda_{*} \end{math}, while varying \begin{math} \lambda \end{math}
shifts the value at \begin{math} (m,t)=(20,0) \end{math} by exactly
\begin{math} 400(\lambda-\lambda_{*}) \end{math}.

To see how the equation changes away from the line of balls, we use the cubic coefficient of the reduced energy.
By \eqref{eq:quotient} and \eqref{eq:C3}, the coefficient of \begin{math} t \end{math} in
\begin{math} h \end{math} is
\begin{equation*}
    \partial_{t}h(m,\lambda,0)=\frac{3}{N}C_{3}(m,\lambda)
        =\frac{3m\,\partial_{m}q_{2}-q_{2}}{7}.
\end{equation*}
Both \begin{math} q_{2} \end{math} and \begin{math} \partial_{m}q_{2} \end{math} vanish at
\begin{math} (20,\lambda_{*}) \end{math}, so the term linear in \begin{math} t \end{math}
vanishes there. Its first variation in mass gives the mixed term
\begin{math} (m-20)t \end{math}, with coefficient
\begin{equation*}
    \partial_{m}\partial_{t}h(20,\lambda_{*},0)
        =\frac{60}{7}\partial_{m}^{2}q_{2}(20,\lambda_{*})=\frac{6}{35}.
\end{equation*}
The coefficient of \begin{math} t^{2} \end{math} comes from the quartic term in \eqref{eq:C4},
\begin{equation*}
    \frac{1}{2}\partial_{t}^{2}h(20,\lambda_{*},0)
        =\frac{4C_{4}^{*}}{N}=\frac{7632}{3185}.
\end{equation*}

Taylor expansion in \begin{math} (m,t) \end{math} at \begin{math} \lambda=\lambda_{*} \end{math}
then begins with a quadratic form in \begin{math} (m-20,t) \end{math}. By smoothness,
varying \begin{math} \lambda \end{math} adds the shift computed at \begin{math} (20,0) \end{math}
and an error of order at most \begin{math} |\lambda-\lambda_{*}|(|m-20|+|t|) \end{math}. Hence,
\begin{equation}
\label{eq:vertexunfolding}
\begin{split}
    h(m, \lambda, t) = {} & 400 (\lambda - \lambda_{*}) +
        \frac{(m - 20)^{2}}{100} + \frac{6}{35}(m - 20) t +
        \frac{7632}{3185} t^{2} \\[0.25em]
    & + O (\left\lvert \lambda - \lambda_{*} \right\rvert (\left\lvert m - 20 \right\rvert + \left\lvert t
        \right\rvert) + (\left\lvert m - 20 \right\rvert + \left\lvert t \right\rvert)^{3}).
\end{split}
\end{equation}
Denote the remainder by \begin{math} R \end{math} and put \begin{math} r = \left\lvert m - 20 \right\rvert + \left\lvert t \right\rvert \end{math}.
Taylor's formula in \begin{math} m,t \end{math} at \begin{math} \lambda=\lambda_{*} \end{math} bounds its derivatives of order \begin{math} j\leq2 \end{math} by \begin{math} Cr^{3-j} \end{math}.
Also \begin{math} \partial_{\lambda}h(20,\lambda,0)=400 \end{math} for all nearby \begin{math} \lambda \end{math}.
Integration in \begin{math} \lambda \end{math} gives
\begin{equation}
\label{eq:differentiatedremainder}
    \lvert D^{j}_{m, t} R \rvert \leq C \bigl\lparen \lvert \lambda - \lambda_{*} \rvert r^{\max\{1 - j, 0 \}} + r^{3 - j} \bigr\rparen, \qquad j = 0, 1, 2.
\end{equation}
In particular \begin{math} \left\lvert D^{2}_{m, t} R \right\rvert \leq C (\left\lvert \lambda - \lambda_{*} \right\rvert + r) \end{math}.

\subsection{The curve joining the two bifurcation masses}
The quadratic form in \eqref{eq:vertexunfolding} is positive definite. Its coefficient of
\begin{math} (m-m_{*})^{2} \end{math} is positive and its discriminant is
\begin{equation*}
    \left\lparen \frac{6}{35} \right\rparen^{2} - \frac{4}{100} \frac{7632}{3185} = \frac{36}{1225}
        - \frac{7632}{79625} < 0.
\end{equation*}
By \eqref{eq:differentiatedremainder}, we can choose a closed disk \begin{math} \mathbb D_{*} \end{math} about \begin{math} (20,0) \end{math} in the \begin{math} (m,t) \end{math} plane and a constant \begin{math} c>0 \end{math} such that
\begin{equation*}
 D^{2}_{m,t}h(m,\lambda,t)\geq cI\qquad\text{on }\mathbb D_{*}
\end{equation*}
for all \begin{math} \lambda \end{math} close to \begin{math} \lambda_{*} \end{math}.
At \begin{math} \lambda=\lambda_{*} \end{math} the function and its \begin{math} (m,t) \end{math}-gradient vanish at the center.
It follows that \begin{math} h \end{math} is positive on the boundary, uniformly for \begin{math} \lambda \end{math} close to \begin{math} \lambda_{*} \end{math}.
For \begin{math} d=\lambda-\lambda_{*}\geq 0 \end{math} we have \begin{math} h(20,\lambda,0)=400d \end{math} and \begin{math} |\nabla_{m,t}h(20,\lambda,0)|\leq Cd \end{math}.
Writing \begin{math} \rho=((m-20)^2+t^2)^{1/2} \end{math} we get
\begin{equation*}
 h(m,\lambda,t)\geq 400d-Cd\rho+\tfrac{c}{2}\rho^2
 \geq 400d-C'd^2+\tfrac{c}{4}\rho^2 .
\end{equation*}
For small \begin{math} d\geq0 \end{math} this excludes zeros other than the center at \begin{math} d=0 \end{math}.

Suppose now that \begin{math} \eta=\lambda_{*}-\lambda>0 \end{math}.
The value at the center is \begin{math} -400\eta \end{math}. On each ray put
\begin{equation*}
 g_{\theta}(\rho)=h(20+\rho\cos\theta,\lambda,\rho\sin\theta).
\end{equation*}
There is a zero before the ray leaves the disk. At any such zero Taylor's formula, applied from \begin{math} \rho \end{math} back to \begin{math} 0 \end{math}, gives
\begin{equation*}
  \rho g'_{\theta}(\rho)\geq 400\eta+\tfrac{c}{2}\rho^{2}>0 .
\end{equation*}
Thus the zero is unique and regular. Its radius is a smooth \begin{math} 2\pi \end{math}-periodic function of \begin{math} \theta \end{math} by the implicit function theorem.
This gives a simple closed curve containing every zero in the disk.

The quadratic part of \eqref{eq:vertexunfolding} lies between \begin{math} a\rho^2 \end{math} and \begin{math} b\rho^2 \end{math} for some \begin{math} 0<a<b \end{math}.
By \eqref{eq:differentiatedremainder}, \begin{math} |R|\leq C(\rho^3+\eta\rho) \end{math}.
Taking the disk small to begin with, we have \begin{math} |R|\leq a\rho^2/2+200\eta \end{math} there. Hence
\begin{equation*}
  \tfrac{a}{2}\rho^2-600\eta\leq h(m,\lambda,t)
    \leq (b+a/2)\rho^2-200\eta .
\end{equation*}
It follows that \begin{math} c\sqrt{\eta}\leq\rho\leq C\sqrt{\eta} \end{math} everywhere on the curve, with constants independent of \begin{math} \lambda \end{math}.
Since \begin{math} W(m,\lambda,t)=O(t^2) \end{math} in \begin{math} C^{2,\gamma} \end{math} and the corrections in Lemma~\ref{lem:chart} are quadratic, this proves part~3 of Theorem~\ref{thm:oval}.

In the variables \begin{math} x=(m-20)/\sqrt{\eta} \end{math} and \begin{math} y=t/\sqrt{\eta} \end{math},
estimate~\eqref{eq:differentiatedremainder} gives, for any \begin{math} M>0 \end{math}, a constant \begin{math} C_{M}>0 \end{math} such that
\begin{equation*}
   \big\lVert \eta^{-1}R\left\lparen20+\sqrt{\eta}\,x,\lambda_{*}-\eta,\sqrt{\eta}\,y\right\rparen
       \big\rVert_{C^{2}(\{|x|+|y|\leq M\})}
        \leq C_{M}\sqrt{\eta}
\end{equation*}
Combining the expansion~\eqref{eq:vertexunfolding} with the preceding estimate for the rescaled remainder, we conclude that \begin{math} h/\eta \end{math} converges in \begin{math} C^{2} \end{math} on bounded sets to
\begin{equation*}
    - 400 + \frac{x^{2}}{100} + \frac{6}{35} xy + \frac{7632}{3185} y^{2}.
\end{equation*}
By \eqref{eq:vertexunfolding} and the bounds just proved, the rescaled curve lies in a fixed closed annulus.
In polar coordinates the limit has the form \begin{math} -400+a(\theta)r^{2} \end{math}, where
\begin{equation*}
    a(\theta)
      =\frac{\cos^{2}\theta}{100}+\frac{6}{35}\sin\theta\cos\theta
          +\frac{7632}{3185}\sin^{2}\theta>0.
\end{equation*}
At its positive zero \begin{math} r=20/\sqrt{a(\theta)} \end{math} the radial derivative is \begin{math} 40\sqrt{a(\theta)} \end{math}, strictly positive.
Since each ray meets the curve just once, the implicit function theorem on the compact circle gives convergence of its rescaled radius to \begin{math} 20/\sqrt{a(\theta)} \end{math} in \begin{math} C^{2} \end{math}.

Since \begin{math} h = q_{2} \end{math} at \begin{math} t = 0 \end{math}, the curve meets the line of balls precisely at
\begin{equation}
\label{eq:ovalcontacts}
    (m, t) = (m_{2, -}, 0), \,  (m_{2, +}, 0), \quad\text{where}\
    \quad m_{2,\pm} := \frac{1 \pm \sqrt{1 - 100 \lambda}}{5 \lambda}.
\end{equation}
Both points lie in \begin{math} \mathbb D_{*} \end{math} for \begin{math} \lambda \end{math} close to \begin{math} \lambda_{*} \end{math}.
At either one \begin{math} \partial_{m}h(m,\lambda,0) = \partial_{m} q_{2}(m,\lambda) \neq 0 \end{math}, so the intersections are transverse.
Deleting the two points from the simple closed curve leaves two open arcs, one with \begin{math} t > 0 \end{math} and the other with \begin{math} t < 0 \end{math}.
Each has both points as ends.

Fix \begin{math} \lambda \end{math} and let \begin{math} (m,t) \end{math} lie on the curve.
Set \begin{math} u=tP_{2}+W(m,\lambda,t) \end{math} and let \begin{math} \Omega_u \end{math} be the domain given by the chart~\eqref{eq:chart}.
The chart enforces the volume and barycenter constraints, and the correction \begin{math} W(m,\lambda,t) \end{math} solves the complementary equation~\eqref{eq:complementary}.
The remaining axial equation is \begin{math} N^{-1}\partial_t\Phi=th(m,\lambda,t)=0 \end{math} by~\eqref{eq:quotient}.
Since \begin{math} h=0 \end{math} on the curve, \begin{math} (m,\Omega_u) \end{math} is an axial critical pair.

The chart corrections have degrees zero and one, and \begin{math} W(m,\lambda,t) \end{math} is orthogonal to \begin{math} P_{2} \end{math}.
Thus the \begin{math} P_{2} \end{math} coefficient of the radial displacement is
\begin{equation*}
    t=\frac{\langle r_u-1,P_{2}\rangle_{L^{2}(\mathbb S^{2})}}{\|P_{2}\|_{L^{2}(\mathbb S^{2})}^{2}}.
\end{equation*}
For \begin{math} t\neq0 \end{math} this coefficient rules out the centered unit ball, the only ball with the prescribed volume and barycenter.
At \begin{math} t=0 \end{math}, the correction vanishes and the chart gives the unit ball.
The displayed coefficient, together with the mass coordinate, gives a smooth inverse on the image of \begin{math} (m,t)\mapsto(m,\Omega_u) \end{math}.
This inverse remains smooth at a fold of the mass coordinate, since it recovers both \begin{math} m \end{math} and \begin{math} t \end{math} directly from the pair.
The curve of critical pairs is therefore smoothly embedded.
Finally, \begin{math} |R_m\Omega_u|=R_m^{3}(4\pi/3)=m \end{math}, so dilation gives the corresponding drop of mass \begin{math} m \end{math}.

Conversely, write the chart coordinate of a nearby axial critical pair as \begin{math} u=tP_{2}+w \end{math}, with \begin{math} w \end{math} orthogonal to \begin{math} P_{2} \end{math}.
The complementary equation~\eqref{eq:complementary} has a unique small solution for each \begin{math} (m,\lambda,t) \end{math}, so \begin{math} w=W(m,\lambda,t) \end{math}.
If \begin{math} t=0 \end{math}, then \begin{math} W(m,\lambda,0)=0 \end{math} and the domain is the ball.
If \begin{math} t\neq0 \end{math}, the remaining equation \begin{math} th=0 \end{math} implies \begin{math} h=0 \end{math}, so \begin{math} (m,t) \end{math} lies on the curve constructed above.
Choose fixed neighborhoods of \begin{math} 20 \end{math} and \begin{math} B_1 \end{math} small enough for this uniqueness to hold and for the corresponding \begin{math} (m,t) \end{math} to lie in the disk.
The estimates in part~3 show that, upon decreasing \begin{math} \delta \end{math}, the whole curve lies in these neighborhoods.

To see that axial stationarity implies stationarity under arbitrary volume-preserving variations, let \begin{math} v \end{math} be the normal speed of such a variation on \begin{math} \partial\Omega_u \end{math}.
Let \begin{math} R_{\theta} \end{math} denote rotation through angle \begin{math} \theta \end{math} about the third axis and set
\begin{equation*}
    \bar v(x)=\frac{1}{2\pi}\int_{0}^{2\pi} v(R_{\theta}^{-1}x)\,d\theta,
    \quad\text{ for }\; x\in\partial\Omega_u.
\end{equation*}
A further rotation shifts the integration variable, so \begin{math} \bar v \end{math} is axial.
Since the rotations preserve surface measure on \begin{math} \partial\Omega_u \end{math}, the surface integrals of \begin{math} \bar v \end{math} and \begin{math} v \end{math} agree and are zero by the volume constraint.
An axial deformation with speed \begin{math} \bar v \end{math} can therefore be adjusted to keep the volume fixed by a dilation with zero first derivative at the initial domain.
Its barycenter lies on the axis, so translating the varied domains back to the origin preserves axial symmetry, volume, and energy.

Write \begin{math} \delta\mathcal{E}_{m,\lambda}(\Omega_u)[v] \end{math} for the first variation at \begin{math} \Omega_u \end{math} of the energy \begin{math} \mathcal E_{m,\lambda} \end{math} defined in~\eqref{eq:energy}, under a deformation with normal speed \begin{math} v \end{math}.
By rotational invariance and linearity,
\begin{equation*}
    \delta\mathcal{E}_{m,\lambda}(\Omega_u)[\bar v]
    =\frac{1}{2\pi}\int_{0}^{2\pi}\delta\mathcal{E}_{m,\lambda}(\Omega_u)[v\circ R_{\theta}^{-1}]\,d\theta
    =\delta\mathcal{E}_{m,\lambda}(\Omega_u)[v].
\end{equation*}
Axial stationarity gives \begin{math} \delta\mathcal{E}_{m,\lambda}(\Omega_u)[\bar v]=0 \end{math}, and hence \begin{math} \delta\mathcal{E}_{m,\lambda}(\Omega_u)[v]=0 \end{math} for the original variation.

For \begin{math} \lambda = \lambda_{*} \end{math} the only zero of \begin{math} h \end{math} is \begin{math} (m_{*}, 0) \end{math}.
For \begin{math} \lambda > \lambda_{*} \end{math} sufficiently close to \begin{math} \lambda_{*} \end{math} the minimum is positive.
We shall exclude nonaxial solutions in both cases below.

Return to \begin{math} \lambda<\lambda_{*} \end{math}. At either root \begin{math} m_{0}=m_{2,\pm} \end{math} we have
\begin{equation*}
   \partial_{m}h(m_{0},\lambda,0)
      =\partial_{m}q_{2}(m_{0},\lambda)
      =\pm\frac{2}{5}\sqrt{1-100\lambda}\neq0,
      \quad \partial_{t}h(m_0,\lambda,0)=\frac{3m_{0}}{7}\partial_{m}h(m_0,\lambda,0).
\end{equation*}
Hence the curve is locally a graph
\begin{equation*}
    m=m_{0}-\frac{3m_{0}}{7}t+O(t^{2}).
\end{equation*}
At both bifurcations the elongated part goes to the left and the flattened part to the right.

\subsection{The two turning points and the axial index}\label{sec:ovalstability}
Throughout this subsection we fix the axis and take \begin{math} \lambda<\lambda_{*}=1/100 \end{math} sufficiently close to \begin{math} \lambda_{*} \end{math}.

\begin{proof}[Proof of part (2) of Theorem~\ref{thm:oval}]
By Lemma~\ref{lem:hessianforms}, the complementary axial directions are coercive, so the axial index is determined by the sign of \begin{math} \partial_{tt}\Phi \end{math}.
Differentiating \begin{math} \partial_{t} \Phi = Nt h \end{math}, we obtain
\begin{equation}
\label{eq:ovalaxialsign}
    \partial_{tt} \Phi = N t \partial_{t} h \quad \text{on } h = 0, \qquad N = 4 \pi/5.
\end{equation}

A tangent line to \begin{math} h = 0 \end{math} is vertical precisely when \begin{math} \partial_{t} h = 0 \end{math}.
Since the region enclosed by the curve is strictly convex, there are just two such tangents, one on the left and one on the right.
At both points \begin{math} \partial_{m} h \neq 0 \end{math} and \begin{math} \partial_{tt} h > 0 \end{math}, so we can solve for \begin{math} m \end{math} in terms of \begin{math} t \end{math}, with \begin{math} m^{\prime}(t) = 0 \end{math} and \begin{math} m^{\prime \prime}(t) = - \partial_{tt} h / \partial_{m} h \neq 0 \end{math}.
Differentiating the expansion~\eqref{eq:vertexunfolding} in \begin{math} t \end{math} and imposing \begin{math} \partial_{t} h=0 \end{math} gives the first relation below, with the error controlled by~\eqref{eq:differentiatedremainder}.
Substituting this relation into \begin{math} h=0 \end{math} eliminates \begin{math} t \end{math} from the leading quadratic terms and gives the second relation.
\begin{equation*}
    t=-\frac{6}{35}\frac{3185}{(2\cdot7632)}(m-20)+O(\eta),
    \qquad
    \frac{147}{21200}(m-20)^{2}=400\eta+O(\eta^{3/2}).
\end{equation*}
Thus
\begin{equation}
\label{eq:ovalfolds}
\begin{split}
    m & = 20 \mp 400 \sqrt{\frac{53(\lambda_{*} - \lambda)}{147}} + O(\lambda_{*} - \lambda), \\
    t & = - \frac{91}{2544}(m - 20) + O(\lambda_{*} - \lambda).
\end{split}
\end{equation}
In particular \begin{math} t > 0 \end{math} at the minimum and \begin{math} t < 0 \end{math} at the maximum.
Since \begin{math} 400\sqrt{53/147}>200 \end{math}, both turning points are outside the interval in \eqref{eq:ovalcontacts}.

Since \begin{math} t\neq0 \end{math} at either fold, we have
\begin{equation*}
   \partial_{m}(th)=t \partial_{m} h\neq0,\qquad
   \partial_{tt}(th)=t \partial_{tt} h\neq0.
\end{equation*}
Hence the axial kernel at the fold has dimension one.

Near the smaller bifurcation mass \begin{math} \partial_{t} h<0 \end{math}, while near the larger one \begin{math} \partial_{t} h>0 \end{math}.
On each arc it changes sign only once.
Thus, going from \begin{math} m_{2,-} \end{math} to \begin{math} m_{2,+} \end{math}, the sign of \begin{math} t \partial_{t} h \end{math} changes from negative to positive on the elongated arc and from positive to negative on the flattened one.
Wherever this sign is positive, Lemma~\ref{lem:hessianforms} and Taylor's formula give a strict local minimum among axial domains.
\end{proof}

In particular the flattened solution just to the right of \begin{math} m_{2, -} \end{math} is a local minimum in the axial class.
Between \begin{math} m_{2,-} \end{math} and \begin{math} m_{2,+} \end{math} the two nonspherical axial solutions have opposite signs of \begin{math} t \end{math}.
When both are to the left of \begin{math} m_{2,-} \end{math} they are elongated, and to the right of \begin{math} m_{2,+} \end{math} they are flattened.

\subsection{At and above the critical attraction}\label{sec:above}
To determine where the ball's second variation can become degenerate as the mass varies, we compare the values of \begin{math} \lambda \end{math} for which the eigenvalues \begin{math} q_{k}(m,\lambda) \end{math} in~\eqref{eq:spectrum} can vanish, across all spherical harmonic degrees \begin{math} k\geq2 \end{math}.
Let \begin{math} \lambda>0 \end{math} and put
\begin{equation*}
     \lambda_{k}:=\frac{k-1}{(k+2)(2k+1)^{2}}\quad\text{for }k\geq2.
\end{equation*}
Then \begin{math} q_{k}=0 \end{math} has real roots precisely for \begin{math} \lambda\leq\lambda_{k} \end{math}, and they are
\begin{equation*}
  m_{k,\pm}:=\frac{(k-1)}{\lambda(2k+1)}
               \left\lparen 1\pm\sqrt{1-\frac{\lambda}{\lambda_{k}}}\right\rparen .
\end{equation*}
The numbers \begin{math} \lambda_{k} \end{math} decrease strictly from \begin{math} \lambda_{2}=\lambda_{*} \end{math} to zero.
Indeed the logarithmic derivative of the expression defining \begin{math} \lambda_{k} \end{math}, considered for real \begin{math} k\geq2 \end{math}, is
\begin{equation*}
     \frac{3}{(k-1)(k+2)}-\frac{4}{2k+1}<0 .
\end{equation*}
Thus for fixed \begin{math} \lambda>0 \end{math} only finitely many degrees can occur in the kernel.
Their number tends to infinity as \begin{math} \lambda\downarrow0 \end{math}.
This count concerns the linearized equation alone.

For \begin{math} \lambda>\lambda_{*} \end{math} we have \begin{math} q_{k}>0 \end{math} at every mass and the ball is a strict local minimum modulo translations.
For \begin{math} \lambda = \lambda_{*} \end{math} the only zero occurs for \begin{math} k=2 \end{math} and \begin{math} m = 20 \end{math}.
The ball is still a strict local minimum by Lemma~\ref{thm:vertex}.

We now exclude nonspherical critical pairs in a fixed neighborhood of \begin{math} (20,B_1) \end{math} for \begin{math} \lambda_*\leq\lambda<\lambda_*+\delta \end{math}, with \begin{math} \delta>0 \end{math} small.
Take first \begin{math} \lambda = \lambda_{*} \end{math}.
For \begin{math} Q\in \operatorname{Sym}_{0}(3,\mathbb{R}) \end{math} write \begin{math} S := \operatorname{tr} Q^{2} \end{math}.
Using \eqref{eq:C3}, \eqref{eq:normalform} and \eqref{eq:fullquartic} we find
\begin{align*}
   \Phi(Q,m,\lambda_{*})
       & = \frac{\pi}{375}(m-20)^{2} S
            +\frac{32\pi}{525}(m-20) \operatorname{tr}Q^{3}
            +\frac{4}{9}C_{4}^{*} S^{2}\\
       &\quad +O((m-20)^{2}\left\lvert Q\right\rvert^{3}
              +\left\lvert m-20\right\rvert\left\lvert Q\right\rvert^{4}+\left\lvert Q\right\rvert^{5}),
\end{align*}
with \begin{math} C_{4}^{*} \end{math} as in~\eqref{eq:quarticcalc}. Indeed \begin{math} \partial_{m}C_{3}(20,\lambda_{*})=8\pi/175 \end{math}.
If \begin{math} r_{1},r_{2},r_{3} \end{math} are the eigenvalues of \begin{math} Q \end{math}, their sum is zero and
\begin{equation*}
  \prod_{i<j}(r_{i}-r_{j})^{2}
      =\frac{1}{2} S^{3}-3(\operatorname{tr}Q^{3})^{2}\geq0.
\end{equation*}
This proves \begin{math} \left\lvert \operatorname{tr} Q^{3} \right\rvert \leq S^{3/2}/\sqrt{6} \end{math}, with equality precisely when two eigenvalues coincide.

Differentiating along \begin{math} Q \end{math} we get
\begin{align*}
    \delta_{Q}\Phi[Q]
       & =\frac{2\pi}{375}(m-20)^{2} S
            +\frac{32\pi}{175}(m-20) \operatorname{tr}Q^{3}
            +\frac{16}{9}C_{4}^{*} S^{2}\\
       &\quad +o([(m-20)^{2}+\left\lvert Q\right\rvert^{2}]|Q|^{2}) .
\end{align*}
Thus, choosing \begin{math} \sqrt{S} = \sqrt{(3/2)} \left\lvert t \right\rvert \end{math}, the sum of the first three terms is bounded below by
\begin{equation*}
    N t^{2} \left(\frac{(m - m_{*})^{2}}{100} - \frac{6}{35} \left\lvert m - m_{*}
        \right\rvert \left\lvert t \right\rvert + \frac{7632}{3185} t^{2} \right).
\end{equation*}
The expression in parentheses is a positive definite quadratic form in \begin{math} \left\lvert m-m_{*}\right\rvert,\left\lvert t\right\rvert \end{math}.
Absorbing the remainder we get, at \begin{math} \lambda=\lambda_{*} \end{math},
\begin{equation*}
    \delta_{Q}\Phi[Q]
       \geq c((m-m_{*})^{2}+|Q|^{2})|Q|^{2}.
\end{equation*}
If \begin{math} \lambda \end{math} increases, the change in the radial derivative is
\begin{equation*}
   (\lambda-\lambda_{*})
      \left\lbrack\frac{8\pi}{15}m^{2}S+O(|Q|^{3})\right\rbrack
\end{equation*}
by the exact quadratic term and Taylor's formula.
Since \begin{math} S=|Q|^{2} \end{math} and \begin{math} m \end{math} is close to \begin{math} m_{*}=20 \end{math}, we conclude, in a fixed neighborhood and for \begin{math} \lambda_{*}\leq\lambda<\lambda_*+\delta \end{math},
\begin{equation*}
    \delta_{Q}\Phi[Q] \geq c \bigl\lparen (m - m_{*})^{2} + |Q|^{2} + \lambda - \lambda_{*} \bigr\rparen |Q|^{2} > 0,
\end{equation*}
provided \begin{math}  Q\neq 0 \end{math}. This proves part~4 of Theorem~\ref{thm:oval}.

\section{The nonaxial connection and full indices}\label{sec:fulloval}

\subsection{The additional zero directions}\label{sec:additional-zero-directions}
By Lemma~\ref{lem:hessianforms}, the second variation \begin{math} \delta^{2}E_{m,\lambda}(u) \end{math}
of the chart energy \begin{math} E_{m,\lambda}(u)=\mathcal{E}_{m,\lambda}(\Omega_u) \end{math}
is uniformly coercive on \begin{math} \mathcal{H}_{2}^{\perp}\cap\mathcal{V} \end{math}
for all \begin{math} (m,\lambda,u) \end{math} sufficiently close to \begin{math} (m_{*},\lambda_{*},0) \end{math}.
Rotation invariance gives the representation
\begin{equation*}
    \Phi(Q, m, \lambda) = \varphi(m, \lambda, S, T), \qquad S =
        \operatorname{tr} Q^{2}, \quad T = \operatorname{tr} Q^{3}.
\end{equation*}
The polynomials here generate the invariants, as observed in Section~\ref{sec:vertex}.
To obtain a smooth function of these invariants, apply Schwarz's theorem~\cite{Schwarz} with the parameters fixed by the group.
An invariant cutoff first extends the local energy to the space required by the theorem.
Comparing \eqref{eq:normalform} and \eqref{eq:fullquartic} with the Taylor expansion in \begin{math} S,T \end{math}, and using the fact that 
\begin{equation*}
   \partial_{T} \varphi(m,\lambda,0,0)=\frac{4}{3}C_{3}(m,\lambda)
      =\frac{16\pi}{315}(3m\,\partial_{m}q_{2}-q_{2}),
\end{equation*}
there follows that
\begin{equation}
\label{eq:Fcoefficients}
\begin{split}
    \partial_{S} \varphi (m, \lambda, 0, 0) & = \frac{4 \pi}{15} q_{2}, \qquad \partial_{SS} \varphi (20,
        \lambda_{*}, 0, 0) = \frac{8}{9} C_{4}^{*} \\[0.25em]
    \partial_{T} \varphi (20, \lambda_{*}, 0, 0) & = 0, \quad\ \qquad \partial_{Tm} \varphi (20, \lambda_{*}, 0, 0) = \frac{32 \pi}{525},
\end{split}
\end{equation}
with \begin{math} C^{*}_4 \end{math} given in \eqref{eq:quarticcalc}. Thus on the axial curve, where \begin{math} S = 3 t^{2}/2 \end{math} and \begin{math} T = 3 t^{3}/4 \end{math},
\begin{equation}
\label{eq:FTsign}
    \partial_{T} \varphi = \frac{32 \pi}{525} (m - m_{*}) + O (\left\lvert \lambda - \lambda_{*}
        \right\rvert + (m - m_{*})^{2} + t^{2}).
\end{equation}

We now vary the two equal eigenvalues of the axial matrix in opposite directions, keeping the third fixed.
For \begin{math} Q=\operatorname{diag}(-t/2+z,-t/2-z,t) \end{math} we have
\begin{equation*}
      S=\frac{3}{2}t^{2}+2z^{2},\qquad T=\frac{3}{4}t^{3}-3tz^{2}.
\end{equation*}
At \begin{math} z=0 \end{math} the equation \begin{math} \partial_{t}\Phi=0 \end{math} for \begin{math} t\neq0 \end{math} gives
\begin{math} 3t \partial_{S} \varphi+(9/4) t^{2}\partial_{T} \varphi=0 \end{math}.
Consequently
\begin{equation}\label{eq:ovalbiaxialsign}
    \left.\partial_{zz}\Phi\right|_{z=0}=4 \partial_{S} \varphi-6t \partial_{T} \varphi=-9t \partial_{T} \varphi.
\end{equation}
A rotation through \begin{math} \pi/4 \end{math} about the third axis takes this direction into the off-diagonal one in the first two coordinates.
Reflection in the first coordinate plane changes the sign of the latter and fixes the former.
Thus the two directions are orthogonal for the Hessian and give the same second variation.
Their mixed terms with the axial direction also vanish, by rotation through \begin{math} \pi/2 \end{math}.
Changing the axis gives two zero directions.

We locate the zeros of \begin{math} \partial_{T} \varphi \end{math} on the two open arcs before counting negative directions.
Write \begin{math} \eta = \lambda_{*} - \lambda > 0 \end{math}.
It follows from \eqref{eq:FTsign} and Theorem~\ref{thm:oval} that any such zero satisfies \begin{math} \left\lvert m - m_{*} \right\rvert = O (\eta) \end{math}.
Consider therefore the strip \begin{math} \left\lvert m-20\right\rvert\leq C\eta \end{math} with \begin{math} C \end{math} fixed and large.
Since both folds and both intersections with the line of balls lie outside this strip, the curve consists there of two graphs \begin{math} t = t (m) \end{math}.
On these graphs, \eqref{eq:vertexunfolding} gives
\begin{equation*}
    t = \pm \sqrt{\frac{79625\eta}{477}} + O (\eta), \qquad m = m_{*} + O (\eta).
\end{equation*}
In particular
\begin{equation*}
    \partial_{t} h=2\frac{7632}{3185}t+O(\eta),\qquad
    \partial_{m} h=\frac{6}{35}t+O(\eta) .
\end{equation*}
Hence \begin{math} \partial_{t} h \neq 0 \end{math} and \begin{math} t^{\prime} (m) \end{math} is bounded.
Since \begin{math} S=3t^{2}/2 \end{math} and \begin{math} T=3t^{3}/4 \end{math}, differentiating \begin{math} \partial_{T} \varphi \end{math} with respect to \begin{math} t \end{math} gives \begin{math} 3t\partial_{TS} \varphi+(9t^{2}/4) \partial_{TT} \varphi \end{math}, of order \begin{math} \sqrt{\eta} \end{math}.
Consequently
\begin{equation*}
    \frac{d}{dm} \partial_{T} \varphi (m, \lambda, 3 t (m)^{2}/2, 3 t (m)^{3}/4) = \frac{32 \pi}{525} + O (\sqrt{\eta}) > 0.
\end{equation*}
By \eqref{eq:FTsign}, for \begin{math} C \end{math} large enough the values at the left and right edges have opposite signs.
There is exactly one zero on each graph.
At both zeros \begin{math} Nt \partial_{t} h = 2 N (7632/3185) t^{2} + o (t^{2}) \end{math} with \begin{math} N = \|P_{2}\|_{2}^{2} = 4\pi/5 \end{math}, so the axial Hessian is positive.

At either fold the sign in \eqref{eq:ovalbiaxialsign} is positive.
On the elongated arc it changes from positive to negative at \begin{math} \partial_{T} \varphi = 0 \end{math}, and on the flattened arc from negative to positive.
On the open arcs, away from the folds and the two zeros of \begin{math} \partial_{T} \varphi \end{math}, the full index is therefore
\begin{equation*}
   I_{\mathrm{full}}=I_{\mathrm{ax}}+
          \begin{cases}
             2 & \text{if }t \partial_{T} \varphi>0,\\
             0 & \text{if }t \partial_{T} \varphi<0.
          \end{cases}
\end{equation*}
The table gives the full Morse index on each open segment as the arc is traversed from \begin{math} m_{2,-} \end{math} to \begin{math} m_{2,+} \end{math}.
\begin{equation*}
\setlength{\arraycolsep}{3pt}
\begin{array}{@{}c | ccccc@{}}
    \text{Arc} & \text{Initial index} & \text{First event} & \text{Middle index} & \text{Second event} & \text{Final index} \\
    \hline
    \text{elongated} & 1 & \text{mass turn} & 0 & \text{nonaxial endpoint} & 2 \\
    \text{flattened} & 2 & \text{nonaxial endpoint} & 0 & \text{mass turn} & 1.
\end{array}
\end{equation*}

\paragraph{Local minima modulo rotations.}
Let us justify the removal of the two rotational directions.
By uniqueness we have
\begin{equation*}
    u_{RQR^{T}} + W(RQR^{T}, p)= R(u_{Q} + W(Q, p)), \quad\text{ for }\; R \in SO(3),
\end{equation*}
where the rotation acts on functions by \begin{math} (Rf) (\omega) := f (R^{-1} \omega) \end{math}.
The left hand side defines a map that depends smoothly on \begin{math} R \end{math} with values in \begin{math} C^{2, \gamma} \end{math}.
Thus, the orbit of a critical graph is differentiable without having to assume differentiability of the action on arbitrary graphs.

At \begin{math} Q = t \operatorname{diag} (- 1/2, - 1/2, 1) \end{math} with \begin{math} t \neq 0 \end{math},
 the simple eigenvalue \begin{math} t \end{math} is separated from the other two by \begin{math} 3|t|/2 \end{math}.
A nearby matrix has a unique unit eigenvector close to \begin{math} e_{3} \end{math} for its continuation.
By a rotation close to the identity we can take this vector to \begin{math} e_{3} \end{math}, so that \begin{math} Q_{13} = Q_{23} = 0 \end{math}.
To see which directions these conditions remove, let \begin{math} A \end{math} be a skew-symmetric matrix. Differentiating \begin{math} e^{sA}Qe^{-sA} \end{math} at \begin{math} s=0 \end{math} gives the orbit tangent vector \begin{math} AQ-QA \end{math}. Since the first two diagonal entries of \begin{math} Q \end{math} are equal, this vector can have nonzero entries only in the \begin{math} i3 \end{math} and \begin{math} 3i \end{math} positions, where
\begin{equation*}
    (AQ-QA)_{i3}=\frac{3t}{2}A_{i3},\qquad i=1,2.
\end{equation*}
For any symmetric traceless perturbation \begin{math} \delta Q \end{math}, the choices \begin{math} A_{i3}=2(\delta Q)_{i3}/(3t) \end{math} make \begin{math} \delta Q-(AQ-QA) \end{math} satisfy the two linear conditions. The orbit tangent vector subtracted in this way is unique, so the tangent space to the slice is complementary to the tangent space to the orbit.
The conditions therefore fix the direction of the simple eigenvector while leaving the symmetric block in the first two coordinates free, subject to the trace constraint. Axial symmetry at the level of \begin{math} Q \end{math} would also require this block to be a scalar matrix. In particular, the slice retains both directions that split the two equal eigenvalues to first order.

The matrix slice is spanned by the axial direction that varies \begin{math} t \end{math} and the two biaxial directions that split the repeated eigenvalue. As shown above, the mixed terms vanish in this basis. Thus \eqref{eq:ovalaxialsign} controls the axial direction and \eqref{eq:ovalbiaxialsign} controls both biaxial directions. If both are positive, the reduced Hessian is positive definite on the slice.

To pass to the full second variation, write a chart variation as \begin{math} v=u_{\delta Q}+w \end{math}, where \begin{math} w\in\mathcal{H}_{2}^{\perp}\cap\mathcal{V} \end{math} and \begin{math} (\delta Q)_{13}=(\delta Q)_{23}=0 \end{math}. The completed square in the proof of Lemma~\ref{lem:hessianforms} writes the full second variation as the sum of the reduced form on \begin{math} \delta Q \end{math} and the complementary form on \begin{math} w-D_{Q}W(Q,p)[\delta Q] \end{math}. The reduced form controls the squared norm of \begin{math} \delta Q \end{math}, while the complementary form controls the squared \begin{math} H^{1} \end{math}-norm of the shifted variation. Since \begin{math} D_{Q}W(Q,p) \end{math} is bounded into \begin{math} H^{1} \end{math}, the two bounds together give
\begin{equation*}
    \delta^{2}E_{p}(u)[v,v]\geq c\|v\|_{H^{1}(\mathbb{S}^{2})}^{2}
\end{equation*}
for some \begin{math} c>0 \end{math} at the critical graph \begin{math} u=u_{Q}+W(Q,p) \end{math}.

The slice conditions are linear in the chart, so the segment from \begin{math} u \end{math} to a nearby competitor in the slice stays in the slice. 
The Taylor estimate \eqref{eq:coercive-energy-growth} gives a strict energy increase for every nonzero such perturbation sufficiently small in the \begin{math} C^{2,\gamma} \end{math}-topology.
For an arbitrary nearby competitor, first translate its barycenter to the origin and then rotate its degree-two matrix into the slice as above. 
These operations keep the competitor close to the given graph. Indeed the graph is smooth: evaluation of its smooth rotation orbit at a fixed point gives smoothness in the angular variable, using local smooth sections of the map \begin{math} R\mapsto R^{-1}\omega \end{math}.
To see the effect of centering, let \begin{math} r' \end{math} be a nearby radius and \begin{math} b \end{math} its barycenter. The change of direction
\begin{math} \omega\mapsto(r'(\omega)\omega-b)/|r'(\omega)\omega-b| \end{math} tends to the identity in \begin{math} C^{2,\gamma} \end{math} as \begin{math} b\to0 \end{math}, with uniformly bounded inverse in that space.
The new radius is \begin{math} |r'(\omega)\omega-b| \end{math} composed with this inverse.
Composition preserves smallness of the difference from the reference radius by the uniform bound; the reference radius itself is smooth. The same argument applies to the small rotation.
Both operations preserve volume and energy. Equality can therefore occur only if the resulting graph coincides with \begin{math} u \end{math}, which gives strict local minimality modulo rigid motions.

\subsection{The arc of solutions without axial symmetry}

Recall that the reduced energy \begin{math} \Phi(Q,p) \end{math} in \eqref{eq:reduced-energy} is the energy of the corrected graph \begin{math} u_{Q}+W(Q,p) \end{math} relative to the ball. We say that \begin{math} Q \end{math} is critical for \begin{math} \Phi \end{math} if, at fixed \begin{math} p=(m,\lambda) \end{math}, the first variation \begin{math} \delta_{Q}\Phi(Q,p)[\delta Q] \end{math} vanishes for every symmetric traceless variation \begin{math} \delta Q \end{math}. The complementary equation \eqref{eq:complementary} already gives stationarity in the remaining directions, so for such a critical matrix the corrected graph is stationary for the volume-constrained energy.
Differentiating \begin{math} S=\operatorname{tr}Q^{2} \end{math} and \begin{math} T=\operatorname{tr}Q^{3} \end{math} and taking the traceless part of the gradient gives the criticality condition
\begin{equation*}
    2 \partial_{S} \varphi Q + 3 \partial_{T} \varphi (Q^{2} - SI/3) = 0.
\end{equation*}
Consequently each eigenvalue is a root of
\begin{equation*}
      3 \partial_{T} \varphi x^{2}+2 \partial_{S} \varphi x-S \partial_{T} \varphi=0 .
\end{equation*}
If the eigenvalues are distinct, this polynomial vanishes identically.
Thus the two equations are \begin{math} \partial_{S} \varphi = \partial_{T} \varphi = 0 \end{math}.
At the two axial points \begin{math} A_{\pm} \end{math} the same equations hold by \eqref{eq:ovalbiaxialsign} and axial stationarity.

Consider first a neighborhood of either of these points and put
\begin{equation*}
    Q = \operatorname{diag} (- t/2 + z, - t/2 - z, t).
\end{equation*}
At \begin{math} z=0 \end{math} the determinant with respect to \begin{math} t,m \end{math} is
\begin{align*}
  \det\bigg[\frac{\partial(\partial_{S} \varphi,\partial_{T} \varphi)}{\partial(t,m)}\bigg]
    &=3t(\partial_{SS} \varphi\partial_{Tm} \varphi-\partial_{TS} \varphi\partial_{Sm} \varphi)+O(t^{2})\\
    &=\frac{8}{3}C_{4}^{*}\frac{32\pi}{525}t+O(\eta)\neq0 .
\end{align*}
Recall that \begin{math} C_{4}^{*} = 7632\pi/15925 \end{math} is the quartic coefficient given in \eqref{eq:quarticcalc} and that \begin{math} \eta = \lambda_{*} - \lambda > 0 \end{math}.
Here \begin{math} t^{2}/\eta\to79625/477 \end{math} by the estimate above.
The implicit function theorem gives \begin{math} t,m \end{math} as smooth functions of \begin{math} z^{2} \end{math} near zero.
If \begin{math} 0<\left\lvert z\right\rvert<3|t|/2 \end{math}, all three eigenvalues are distinct.
Any axis of symmetry of the domain must pass through its barycenter, which is at the origin.
Rotations about such an axis would preserve the radial function and therefore its degree-two projection, since the spherical harmonic projection commutes with rotations.
Invariance of this projection would imply \begin{math} RQR^{T}=Q \end{math} for every rotation \begin{math} R \end{math} about the axis.
Then the restriction of \begin{math} Q \end{math} to the perpendicular plane would be a scalar multiple of the identity, giving a repeated eigenvalue.
Thus the domain has no axis of symmetry when the three eigenvalues are distinct.

The two signs of \begin{math} z \end{math} give the same solution up to rotation.
The neighborhoods just obtained may shrink to zero with \begin{math} \eta \end{math}.

To see that the two branches meet we instead solve for \begin{math} m,S \end{math} as functions of \begin{math} \lambda,T \end{math}.
At \begin{math} (20,\lambda_{*},0,0) \end{math} the matrix of derivatives is
\begin{equation*}
    \frac{\partial (\partial_{S} \varphi, \partial_{T} \varphi)}{\partial (m, S)} = \begin{pmatrix} 0
        & \frac{8}{9} C_{4}^{*} \\[1mm]
    \frac{32 \pi}{525} & \partial_{TS} \varphi (20, \lambda_{*}, 0, 0) \end{pmatrix}.
\end{equation*}
It is nonsingular since its determinant is \begin{math} -(8/9)C_{4}^{*}(32\pi/525) \neq 0 \end{math}. 
The implicit function theorem now gives unique smooth functions
\begin{equation}
\label{eq:nonaxialimplicit}
    m = m (\lambda, T), \qquad S = S (\lambda, T), \qquad \partial_{S} \varphi = \partial_{T} \varphi
        = 0,
\end{equation}
in a fixed neighborhood of \begin{math} (\lambda, T) = (\lambda_{*}, 0) \end{math}, with \begin{math} m = 20 \end{math} and \begin{math} S = 0 \end{math} at its center.
Here we use that Schwarz's theorem defines \begin{math} \varphi \end{math} on an open set, before imposing any restriction on \begin{math} S,T \end{math}.

Differentiate the first equation at the base point.
Since \begin{math} \partial_{Sm} \varphi = 0 \end{math} and
\begin{math} \partial_{S \lambda} \varphi = (4 \pi/15) \partial_{\lambda} q_{2} = 320 \pi/3 \end{math}, it gives
\begin{equation*}
    S_{\lambda} = - \frac{120 \pi}{C_{4}^{*}} = - \frac{79625}{318}.
\end{equation*}
We expand \begin{math} S(\lambda,0) \end{math} to first order at \begin{math} \lambda=\lambda_{*} \end{math}.
By smoothness, \begin{math} m(\lambda,0)-20=O(\eta) \end{math} for \begin{math} \eta = \lambda_{*} - \lambda > 0 \end{math}, and varying \begin{math} T \end{math} from zero changes both functions by \begin{math} O(\left\lvert T \right\rvert) \end{math}.
Thus
\begin{equation}
\label{eq:nonaxialscale}
    S (\lambda, T) = \frac{79625}{318} \eta + O (\eta^{2} + |T|), \qquad m (\lambda, T) = 20 + O (\eta +|T|).
\end{equation}

The admissible values of \begin{math} T \end{math} are those for which \begin{math} (S(\lambda,T),T) \end{math} is realized by a real symmetric traceless matrix.
Its eigenvalues \begin{math} r_{1}, r_{2}, r_{3} \end{math} must satisfy
\begin{equation*}
    \sum_{j=1}^{3}r_{j}=0,\qquad
    \sum_{1\leq i<j\leq3}r_{i}r_{j}=-\frac{S}{2},\qquad
    r_{1}r_{2}r_{3}=\frac{T}{3}.
\end{equation*}
The characteristic equation is
\begin{equation*}
    r^{3} - \frac{S}{2} r - \frac{T}{3} = 0,
\end{equation*}
with discriminant \begin{math} S^{3}/2 - 3 T^{2} \end{math}.
Thus the necessary and sufficient conditions are
\begin{equation}
\label{eq:realinvariants}
    S \geq 0, \qquad 6 T^{2} \leq S^{3}.
\end{equation}
For \begin{math} S>0 \end{math}, equality gives a double root and strict inequality three distinct roots.
An orthonormal eigenbasis can always be chosen with positive orientation, in any given order.
Thus each admissible pair determines one matrix up to rotations.

By the expansion~\eqref{eq:nonaxialscale}, \begin{math} S \leq C (\eta + \left\lvert T \right\rvert) \end{math}.
Hence any admissible \begin{math} T \end{math} satisfies
\begin{equation*}
    \left\lvert T \right\rvert \leq C (\eta + \left\lvert T \right\rvert)^{3/2} \leq C^{\prime} (\eta^{3/2} + \left\lvert T \right\rvert^{3/2}).
\end{equation*}
Taking the neighborhood small so that \begin{math} C^{\prime} \left\lvert T \right\rvert^{1/2} \leq 1/2 \end{math}, we obtain \begin{math} \left\lvert T \right\rvert \leq 2 C^{\prime} \eta^{3/2} \end{math}.
Fix \begin{math} C_{0}>2C^{\prime} \end{math} sufficiently large.
In the entire interval \begin{math} \left\lvert T\right\rvert\leq C_{0}\eta^{3/2} \end{math} we then have
\begin{equation}
\label{eq:nonaxialuniformscale}
    S = \frac{79625}{318} \eta + O (\eta^{3/2}) > 0, \qquad m = 20 + O (\eta), \qquad S_{T} = O (1).
\end{equation}

The problem is now reduced to finding the zeros of
\begin{equation*}
    T - \frac{S (\lambda, T)^{3/2}}{\sqrt{6}} = 0, \qquad T + \frac{S (\lambda, T)^{3/2}}{\sqrt{6}} = 0.
\end{equation*}
The derivatives of the two left hand sides are
\begin{equation*}
    1\mp\frac{3}{2\sqrt{6}}\sqrt{S}\,S_{T}=1+O\left\lparen\sqrt{\eta}\right\rparen>0.
\end{equation*}
At \begin{math} T = 0 \end{math} the values \begin{math} \mp S^{3/2}/\sqrt{6} \end{math} have opposite signs.
At \begin{math} T=C_{0}\eta^{3/2} \end{math} both are positive and at \begin{math} T=-C_{0}\eta^{3/2} \end{math} both are negative, by \eqref{eq:nonaxialuniformscale} and the choice of \begin{math} C_{0} \end{math}.
There is just one root of each equation, \begin{math} T_{+} (\lambda) > 0 \end{math} and \begin{math} T_{-} (\lambda) < 0 \end{math} respectively, and
\begin{equation}
\label{eq:nonaxialendpoints}
    T_{\pm} (\lambda) = \pm \frac{1}{\sqrt{6}} \left\lparen \frac{79625}{318}
        \right\rparen^{3/2} \eta^{3/2} + O (\eta^{2}).
\end{equation}
We conclude that conditions~\eqref{eq:realinvariants} are met exactly for \begin{math} T \in \left\lbrack T_{-}, T_{+} \right\rbrack \end{math}, with strict inequality in the interior.

Let \begin{math} r_{1}\leq r_{2}\leq r_{3} \end{math} be the three roots and take \begin{math} Q=\operatorname{diag}(r_{1},r_{2},r_{3}) \end{math}.
Substitution of \begin{math} u_{Q} + W (Q, m, \lambda) \end{math} into \eqref{eq:chart} gives a continuous family of critical domains, smooth in \begin{math} T \end{math} in the open interval, since the roots are then simple.
The inverse on rotation classes is given by \begin{math} T=\operatorname{tr}Q^{3} \end{math}, where \begin{math} u_{Q} \end{math} is the degree two projection of the radial displacement.

At either end \begin{math} Q \end{math} has a repeated eigenvalue. The domain is axial after a rotation taking the simple eigendirection to the third axis.
Conversely an axial solution on the open arcs with \begin{math} \partial_{T} \varphi = 0 \end{math} necessarily satisfies \begin{math} \partial_{S} \varphi = 0 \end{math}.
By the uniqueness proved above the ends are precisely \begin{math} A_{-} \end{math} and \begin{math} A_{+} \end{math}.
We have
\begin{equation*}
    t^{2} = \frac{2}{3} S = \frac{79625}{477} \eta + O (\eta^{3/2}),
\end{equation*}
and \begin{math} T=3t^{3}/4 \end{math} gives the sign of \begin{math} t \end{math}.
The local representation \begin{math} Q = \operatorname{diag} (- t/2 + z, - t/2 - z, t) \end{math} with \begin{math} (t, m) \end{math} smooth in \begin{math} z^{2} \end{math} applies at each end; the two signs of \begin{math} z \end{math} differ by a rotation.

Conversely let \begin{math} u \end{math} be a nearby solution without axial symmetry.
Recall that \begin{math} (\Pi_{2} u)(\omega) = u_{Q}(\omega) = \omega \cdot Q \omega \end{math}.
If \begin{math} Q=0 \end{math} or \begin{math} Q \end{math} has a repeated eigenvalue, uniqueness of \begin{math} W \end{math} gives a ball or an axial solution up to rotation.
Thus the eigenvalues are distinct and \begin{math} \partial_{S} \varphi = \partial_{T} \varphi = 0 \end{math}.
By \eqref{eq:nonaxialimplicit} and \eqref{eq:realinvariants} we must have
\begin{equation*}
     m=m(\lambda,T),\qquad S=S(\lambda,T),\qquad
                  T_{-}<T<T_{+}.
\end{equation*}
This proves that we have found all such solutions in fixed neighborhoods of \begin{math} B_{1} \end{math} and \begin{math} m=20 \end{math}.

\subsection{Full index and mass ordering of the nonaxial arc}\label{sec:fullclassification}
To finish the proof of Theorem~\ref{cor:nonaxialconnection} it remains to determine the sign of \begin{math} \partial_{TT} \varphi - (\partial_{ST} \varphi)^{2}/\partial_{SS} \varphi \end{math} along the arc.
The index is computed with respect to all variations that preserve the volume and the center of mass.

At the meeting point, the Taylor expansion of the reduced energy about \begin{math} Q=0 \end{math} through order six, with \begin{math} m_{*}=20 \end{math}, is given by
\begin{equation}
\label{eq:sixthenergy}
    \Phi (Q, m_{*}, \lambda_{*}) = K_{*} S^{2} + D_{*} ST + E_{*} S^{3} + J_{*} T^{2} + O (|Q|^{7}),
\end{equation}
where as usual \begin{math} S = \operatorname{tr} Q^{2} \end{math}, \begin{math} T = \operatorname{tr} Q^{3} \end{math}, and \begin{math} K_{*} = 3392 \pi/15925 \end{math}.
Appendix~\ref{app:sixth} computes the coefficients of this expansion and records the values of \begin{math} D_{*}, E_{*}, J_{*} \end{math} in \eqref{eq:sixthcoefficients}.
From the terms \begin{math} K_{*} S^{2} + D_{*} ST + J_{*} T^{2} \end{math} in \eqref{eq:sixthenergy}, we obtain
\begin{equation*}
    D^{2}_{S,T}\varphi(m_{*},\lambda_{*},0,0) =
    \begin{pmatrix}
        2K_{*} & D_{*} \\
        D_{*} & 2J_{*}
    \end{pmatrix}.
\end{equation*}
The term \begin{math} E_{*} S^{3} \end{math} is cubic in the invariant variables and contributes zero to this Hessian.
Since \begin{math} K_{*}>0 \end{math}, the quadratic Taylor polynomial in the rotationally invariant variables \begin{math} S \end{math} and \begin{math} T \end{math}, for a fixed increment \begin{math} \delta T \end{math}, is minimized at \begin{math} \delta S=-D_{*}\delta T/(2K_{*}) \end{math}.
Substituting this value of \begin{math} \delta S \end{math} into the quadratic Taylor polynomial gives \begin{math} \sigma_{*}(\delta T)^{2}/2\end{math}, where \begin{math} \sigma_{*} \end{math} is the Schur complement of the \begin{math} SS \end{math} entry of the Hessian.
Replacing the values of \begin{math} K_{*}, D_{*}, J_{*} \end{math} gives
\begin{equation}
\label{eq:sigma}
    \sigma_{*} \coloneqq 2 J_{*} - \frac{D_{*}^{2}}{2 K_{*}} = - \frac{5798446014464 \pi}{9737791408345}
        < 0.
\end{equation}
By smoothness, we have
\begin{equation}
\label{eq:schursign}
    \partial_{SS} \varphi > 0, \quad\text{ and }\quad\partial_{TT} \varphi - \frac{(\partial_{ST} \varphi)^{2}}{\partial_{SS} \varphi} = \sigma_{*} + O (\eta) < 0
\end{equation}
uniformly on the arc and at its endpoints, for small \begin{math} \eta = \lambda_{*} - \lambda > 0 \end{math}.
The error follows from \begin{math} m - 20 = O (\eta) \end{math}, \begin{math} S = O (\eta) \end{math} and \begin{math} T = O (\eta^{3/2}) \end{math}, and smoothness of the derivatives of \begin{math} \varphi \end{math}.

\paragraph{Index in the interior.}
For \begin{math} Q=\operatorname{diag}(-t/2+z,-t/2-z,t) \end{math}, we have
\begin{equation*}
    S = \operatorname{tr}(Q^{2}) = \frac{3}{2} t^{2} + 2 z^{2}, \quad T = \operatorname{tr}(Q^{3}) = \frac{3}{4} t^{3} - 3 tz^{2},
    \quad \det\bigg[\frac{\partial (S, T)}{\partial (t, z)}\bigg] = 3 z (4 z^{2} -
        9 t^{2}).
\end{equation*}
The determinant is nonzero when the eigenvalues are distinct.
Hence \begin{math} (S, T) \end{math} determine local coordinates for the two diagonal directions.
For a skew-symmetric matrix \begin{math} A \end{math}, the derivative of the rotation path \begin{math} e^{sA}Qe^{-sA} \end{math} at \begin{math} s=0 \end{math} is the commutator \begin{math} [A,Q]=AQ-QA \end{math}.
For \begin{math} Q=\operatorname{diag}(r_{1},r_{2},r_{3}) \end{math}, we have \begin{math} [A,Q]_{ij}=(r_{j}-r_{i}) A_{ij} \end{math}.
Since the eigenvalues are distinct, varying the three independent entries \begin{math} A_{ij} \end{math} with \begin{math} i<j \end{math} gives all three off-diagonal directions.
Since \begin{math} \partial_{S} \varphi = \partial_{T} \varphi = 0 \end{math}, the Hessian of the reduced energy \begin{math} Q\mapsto\Phi(Q,m,\lambda) \end{math}, restricted to diagonal variations, is congruent to
\begin{equation*}
    D^{2}_{S,T}\varphi(m,\lambda,S,T) =
    \begin{pmatrix} \partial_{SS} \varphi & \partial_{ST} \varphi \\
    \partial_{ST} \varphi & \partial_{TT} \varphi \end{pmatrix}.
\end{equation*}
By \eqref{eq:schursign}, the \begin{math} SS \end{math} entry is positive and its Schur complement is negative. Their product is the determinant, so the matrix has one positive and one negative eigenvalue.
By invariance the three rotational directions are in the kernel.
By Lemma~\ref{lem:hessianforms}, the full constrained Morse index is one and the kernel of the constrained second variation has dimension three.

Let \begin{math} U \end{math} be a critical domain represented by a point in the interior of the nonaxial arc.
For \begin{math} a\in\mathbb{R}^{3} \end{math}, let \begin{math} A \end{math} be the skew-symmetric matrix defined by \begin{math} Ax=a\times x \end{math}.
Under the rotation \begin{math} U_{s}=e^{sA}U \end{math}, a boundary point \begin{math} x\in\partial U \end{math} moves along \begin{math} e^{sA}x \end{math} with velocity \begin{math} Ax \end{math} at \begin{math} s=0 \end{math}.
Taking the component along the outward unit normal \begin{math} \nu_{U}(x) \end{math} gives the normal velocity \begin{math} (a\times x)\cdot\nu_{U}(x) \end{math} in Theorem~\ref{cor:nonaxialconnection}.

\paragraph{Monotonicity of mass.}
Differentiate \begin{math} \partial_{S} \varphi = \partial_{T} \varphi = 0 \end{math} at fixed attraction \begin{math} \lambda \end{math}, using \begin{math} T \end{math} as the parameter along the arc.
Eliminating \begin{math} \partial_{T}S(\lambda,T) \end{math} from
\begin{equation*}
    \partial_{Sm}\varphi\,\partial_{T}m + \partial_{SS} \varphi\,\partial_{T}S + \partial_{ST} \varphi = 0,
    \qquad \partial_{Tm}\varphi\,\partial_{T}m + \partial_{TS} \varphi\,\partial_{T}S + \partial_{TT} \varphi = 0
\end{equation*}
gives
\begin{equation}
\label{eq:massmonotonicity}
    \frac{dm}{dT} = - \frac{\partial_{TT} \varphi - (\partial_{ST} \varphi)^{2}/\partial_{SS} \varphi}{\partial_{Tm} \varphi - \partial_{ST} \varphi\,\partial_{Sm} \varphi/\partial_{SS} \varphi} =
        \frac{2718021569280}{278222611667} + O (\eta) > 0.
\end{equation}
The numerator of the fraction is the Schur complement in \eqref{eq:schursign} and tends to \begin{math} \sigma_{*}<0 \end{math}. The denominator tends to \begin{math} 32\pi/525>0 \end{math}, so \begin{math} dm/dT \end{math} is positive for small \begin{math} \eta \end{math}.
This identity extends smoothly to the endpoints for the invariant functions \begin{math} (m (\lambda, T), S (\lambda, T)) \end{math}.
Thus mass increases strictly from the flattened endpoint \begin{math} T_{-} \end{math} to the elongated endpoint \begin{math} T_{+} \end{math}.
Write their masses as \begin{math} m_{\mathrm{flattened}} \end{math} and \begin{math} m_{\mathrm{elong}} \end{math}.
Integrating \eqref{eq:massmonotonicity} from \begin{math} T_{-} \end{math} to \begin{math} T_{+} \end{math} and using \eqref{eq:nonaxialendpoints}, we obtain
\begin{equation}
\label{eq:massgap}
    m_{\mathrm{elong}} - m_{\mathrm{flattened}} = - \frac{2 \sigma_{*}}{(32 \pi/525)
        \sqrt{6}} \left\lparen \frac{79625}{318} \right\rparen^{3/2} \eta^{3/2} + O (\eta^{2}) > 0.
\end{equation}
At each mass strictly between these values, there is exactly one nearby nonaxial critical domain modulo rotations.

\paragraph{The two endpoints.}
Recall from Subsection~\ref{sec:additional-zero-directions} that at either axial endpoint the axial Hessian is positive and the two transverse eigenvalues vanish.
Thus, by Lemma~\ref{lem:hessianforms}, the full constrained Morse index is zero and the kernel consists of two rotational directions and two transverse directions.
We now compute the first nonzero change in energy along one of the transverse directions.

Fix the attraction parameter \begin{math} \lambda \end{math} and choose one of the axial endpoints \begin{math} A_{-}(\lambda) \end{math} or \begin{math} A_{+}(\lambda) \end{math}.
In the following calculation, hold \begin{math} m=m_{0} \end{math} fixed, where \begin{math} m_{0}=m_{\mathrm{flattened}} \end{math} at \begin{math} A_{-}(\lambda) \end{math} and \begin{math} m_{0}=m_{\mathrm{elong}} \end{math} at \begin{math} A_{+}(\lambda) \end{math}.
Denote the chosen endpoint's nonzero axial amplitude by \begin{math} t_{0} \end{math}.
As before, consider \begin{math} Q (t, z) = \operatorname{diag} (- t/2 + z, - t/2 - z, t) \end{math}. Write \begin{math} \Phi(t,z)=\Phi(Q(t,z),m_{0},\lambda) \end{math}.
At the endpoint, \begin{math} \partial_{t}\Phi(t_{0},0)=0 \end{math} by axial stationarity, and \begin{math} \partial_{tt}\Phi(t_{0},0)=Nt_{0}\partial_{t}h(m_{0},\lambda,t_{0})>0 \end{math} by \eqref{eq:ovalaxialsign} and the positivity established in Subsection~\ref{sec:additional-zero-directions}.
The implicit function theorem therefore gives a unique smooth function \begin{math} t=t(z) \end{math} near \begin{math} z=0 \end{math} with \begin{math} t(0)=t_{0} \end{math} and \begin{math} \partial_{t}\Phi(t(z),z)=0 \end{math}.
For the diagonal matrices \begin{math} Q(t,z) \end{math}, the invariants \begin{math} S \end{math} and \begin{math} T \end{math} are even functions in \begin{math} z \end{math} at fixed \begin{math} t \end{math}.
Thus \begin{math} \partial_{t}\Phi(t,z) \end{math} is even in \begin{math} z \end{math}, and uniqueness gives \begin{math} t(-z)=t(z) \end{math}.
At the endpoint \begin{math} p_{0}=(m_{0},\lambda,3t_{0}^{2}/2,3t_{0}^{3}/4) \end{math}, there holds \begin{math} \partial_{S} \varphi = \partial_{T} \varphi = 0 \end{math}.
Set
\begin{equation*}
    \mathbf{v} := (3 t_{0}, 9 t_{0}^{2}/4)^{T}, \qquad \mathbf{w} := (2, - 3 t_{0})^{T}.
\end{equation*}
The increments of \begin{math} (S, T) \end{math} are \begin{math} \mathbf{v} (t - t_{0}) + \mathbf{w} z^{2} + O ((t - t_{0})^{2} + \left\lvert t - t_{0} \right\rvert z^{2}) \end{math}.
Since \begin{math} t(z)-t_{0}=O(z^{2}) \end{math}, the axial equation becomes
\begin{equation*}
    0=\bigl(\mathbf{v}^{T}D^{2}_{S,T}\varphi(p_{0})\mathbf{v}\bigr)(t-t_{0})+
        \bigl(\mathbf{v}^{T}D^{2}_{S,T}\varphi(p_{0})\mathbf{w}\bigr) z^{2}+O(z^{4}).
\end{equation*}
Solving for \begin{math} t-t_{0} \end{math} and substituting into the quadratic term in Taylor's formula for \begin{math} \varphi \end{math} we get
\begin{equation}
\label{eq:endpointquartic}
\begin{split}
    t (z) - t_{0} & = - \frac{\mathbf v\cdot D^{2}_{S,T}\varphi(p_{0})\mathbf{w}}{\mathbf v\cdot D^{2}_{S,T}\varphi(p_{0})\mathbf{v}} z^{2} + O (z^{4}), \\[2pt]
    \Phi (t (z), z) - \Phi (t_{0}, 0) & = \frac{\det D^{2}_{S,T}\varphi(p_{0})\, (v_{1} w_{2} - v_{2} w_{1})^{2}}
        {2 \mathbf v\cdot D^{2}_{S,T}\varphi(p_{0})\mathbf{v}} \, z^{4} + O (z^{6}).
\end{split}
\end{equation}
The axial second derivative is \begin{math} \mathbf v\cdot D^{2}_{S,T}\varphi(p_{0})\mathbf{v} = \partial_{tt} \Phi (t_{0}, 0) > 0 \end{math}, and \begin{math} v_{1} w_{2} - v_{2} w_{1} = - 27 t_{0}^{2}/2\end{math} is not zero.
By \eqref{eq:schursign}, \begin{math} \det D^{2}_{S,T}\varphi(p_{0})<0 \end{math}, so the leading coefficient is negative.
Now set 
\begin{equation*} 
    Q_{z}:=Q(t(z),z) \quad\text{ and }\quad u_{z}:=u_{Q_{z}}+W(Q_{z},(m_{0},\lambda)).
\end{equation*}
The radial graph in \eqref{eq:chart} maps \begin{math} u_{z} \end{math} to a domain \begin{math} \Omega_{u_{z}} \end{math} of volume \begin{math} 4\pi/3 \end{math} with barycenter at the origin.
For \begin{math} p=(m_{0},\lambda) \end{math}, the reference energy \begin{math} E_{p}(0) \end{math} cancels in the difference of reduced energies, so
\begin{equation*}
    E_{p}(u_{z})-E_{p}(u_{0})=\Phi(t(z),z)-\Phi(t_{0},0).
\end{equation*}
After division by \begin{math} z^{4} \end{math}, the remainder in \eqref{eq:endpointquartic} is \begin{math} O(z^{2}) \end{math} and tends to zero as \begin{math} z\to0 \end{math}, with \begin{math} m=m_{0} \end{math} and \begin{math} \lambda \end{math} held fixed. The quotient therefore tends to the strictly negative quartic coefficient.
Thus \begin{math} \Omega_{u_{z}} \end{math} has strictly lower energy than the axial endpoint \begin{math} \Omega_{u_{0}} \end{math} for all sufficiently small nonzero \begin{math} z \end{math}, so the endpoint is not a local minimizer under the constraints.

\paragraph{Proof of part (3) of Theorem~\ref{cor:nonaxialconnection}.}
Fix \begin{math} \eta=\lambda_{*}-\lambda>0 \end{math} sufficiently small.
For \begin{math} m_{2,-}<m<m_{2,+} \end{math} there are exactly two nearby nonspherical axial solutions, one on each arc.
Indeed, \begin{math} h(m,\lambda,0)=q_2(m,\lambda)<0 \end{math}, while \begin{math} h \end{math} is positive at the two ends of the vertical chord of \begin{math} \mathbb D_{*} \end{math} at mass \begin{math} m \end{math}.
Strict convexity in \begin{math} t \end{math} gives exactly one zero of each sign.
By \eqref{eq:massgap}, the two masses of the endpoints of the nonaxial arc are separated by a gap of order \begin{math} \eta^{3/2} \end{math}.
The endpoint scale in \eqref{eq:nonaxialscale} and the contact masses in \eqref{eq:ovalcontacts} give
\begin{equation*}
    m_{\mathrm{flattened}},m_{\mathrm{elong}}=20+O(\eta),
    \qquad m_{2,\pm}=20\pm200\sqrt{\eta}+O(\eta) .
\end{equation*}
Consequently \begin{math} (m_{\mathrm{flattened}},m_{\mathrm{elong}})\subset(m_{2,-},m_{2,+}) \end{math}.
Take \begin{math} m \end{math} in the smaller interval.
The two axial solutions at this mass lie in the strip \begin{math} \left\lvert m-20\right\rvert\leq C\eta \end{math}, one on each of the two graphs constructed above.
On both graphs \begin{math} t \partial_{t} h>0 \end{math} and \begin{math} \partial_{T} \varphi \end{math} increases with \begin{math} m \end{math}.
Its zero on the elongated graph is \begin{math} m_{\mathrm{elong}} \end{math}, and on the flattened graph \begin{math} m_{\mathrm{flattened}} \end{math}.
Hence
\begin{equation*}
    \partial_{T} \varphi < 0 \;\text{ on the elongated domain}, \qquad \partial_{T} \varphi > 0 \; \text{ on the flattened
        domain}.
\end{equation*}
In both cases \begin{math} (-9 t)\partial_{T} \varphi \end{math} is positive.
By \eqref{eq:ovalaxialsign} and \eqref{eq:ovalbiaxialsign}, the reduced Hessian is positive in the axial direction and in both biaxial directions that split the repeated eigenvalue.
These three directions span the matrix slice complementary to rotations. As shown in Subsection~\ref{sec:additional-zero-directions}, positivity on this slice and coercivity on the complementary modes give a strict energy increase for every nearby volume-preserving perturbation that remains nonzero after aligning the barycenter and axis.
It follows that both drops are strict local minima modulo rigid motions.

In view of~\eqref{eq:massmonotonicity}, just one domain without axial symmetry has the given mass.
Its full constrained Morse index is one.
Finally, \begin{math} q_{2} = - 400 \eta + O (\eta^{2}) < 0 \end{math} at the ball and \begin{math} q_{k}>0 \end{math} for \begin{math} k\geq3 \end{math}.
The volume and barycenter constraints exclude degrees zero and one, and the constrained Hessian acts on the spherical harmonics of degree \begin{math} k \end{math} by multiplication by \begin{math} q_{k} \end{math} (see Subsection~\ref{sec:spectral}).
The negative eigenspace is therefore exactly the five-dimensional space of degree-two spherical harmonics, so the ball has full constrained Morse index equal to five.
This proves Theorem~\ref{cor:nonaxialconnection}.

\section{About the classical model and further questions}\label{sec:diagram}\label{sec:double}
Setting \begin{math} \lambda=0 \end{math} in \eqref{eq:energy} removes the quadratic attractive term and recovers the classical liquid drop model where the functional depends only on the perimeter and Coulomb repulsion.

\paragraph{The two masses for small attraction.}
As \begin{math} \lambda\downarrow0 \end{math} the two masses at which the ball has a zero eigenvalue in degree two satisfy, by \eqref{eq:introcontacts},
\begin{equation}
\label{eq:smallattractioncontacts}
    m_{2, -} = 10 + 250 \lambda + O (\lambda^{2}), \qquad m_{2, +} = \frac{2}{5
        \lambda} - 10 - 250 \lambda + O (\lambda^{2}).
\end{equation}
As \begin{math} \lambda\downarrow0 \end{math}, the lower mass \begin{math} m_{2,-} \end{math} converges to \begin{math} m=10 \end{math}, the degree-two bifurcation mass for the classical liquid drop model established by Frank~\cite{Frank}.
The upper mass \begin{math} m_{2,+} \end{math} tends to infinity. The reduction used near \begin{math} m=20 \end{math} need not apply there. Indeed, by \eqref{eq:spectrum},
\begin{equation*}
 q_k-q_2=(k-2)\left(k+3-\frac{6m}{5(2k+1)}\right),\qquad k\geq3 .
\end{equation*}
At \begin{math} m=5(k+3)(2k+1)/6>20 \end{math} and \begin{math} \lambda=(2m/5-4)/m^2 \end{math}, the ball has zero eigenvalues in both degrees \begin{math} 2 \end{math} and \begin{math} k \end{math}.
These values of \begin{math} \lambda \end{math} tend to zero.
For \begin{math} \lambda=0 \end{math}, nonspherical equilibria of arbitrarily large mass arise from bifurcations in higher degrees; see De Regibus, Grossi and Musso~\cite[Theorem~1]{DGM}.

At \begin{math} (m,\lambda)=(10,0) \end{math}, \begin{math} q_{2}=0 \end{math}, \begin{math} \partial_{m}q_{2}=-2/5 \end{math} and \begin{math} q_{k}>0 \end{math} for \begin{math} k\geq3 \end{math}.
The linearized operator is invertible on the complement of the degree-two harmonics, so the reduction in Subsection~\ref{sec:bif} applies near \begin{math} (10,0) \end{math}.
For an axial perturbation, write \begin{math} u=tP_{2}+W(m,\lambda,t) \end{math}, where \begin{math} W \end{math} is the correction obtained by solving the complementary equation \eqref{eq:complementary}.
The remaining stationarity equation is \begin{math} t h(m,\lambda,t)=0 \end{math}, with \begin{math} h(m,\lambda,0)=q_{2}(m,\lambda) \end{math} by \eqref{eq:quotient}.
Since \begin{math} \partial_{m}h(10,0,0)=\partial_{m}q_{2}(10,0)\neq0 \end{math}, we can solve \begin{math} h=0 \end{math} for \begin{math} m \end{math} near the lower root and obtain
\begin{equation*}
    m(\lambda,t)
       =m_{2,-}(\lambda)(1-3t/7)+O(t^{2}).
\end{equation*}
At \begin{math} \lambda=0 \end{math} this gives Frank's branch~\cite{Frank}.
At the upper root, on the contrary, \begin{math} \lambda m^{2} \end{math} is of the same order as \begin{math} m \end{math}.
The description in Theorem~\ref{thm:oval} is local near \begin{math} \lambda_{*} \end{math} and does not extend by this argument to small \begin{math} \lambda \end{math}.

Consider again \begin{math} \lambda=0 \end{math}.
On Frank's branch \eqref{eq:C3} gives \begin{math} C_{3}(10,0)=-16\pi/35 \end{math}.
For \begin{math} Q=\operatorname{diag}(-t/2+z,-t/2-z,t) \end{math} we obtain from \eqref{eq:normalform} at \begin{math} z=0 \end{math},
 taking derivatives at fixed mass and then setting \begin{math} m=10-30t/7+O(t^{2}) \end{math}, the following expansions for the reduced energy:
\begin{equation*}
  \partial_{tt}\Phi=-\frac{48\pi}{35}t+O(t^{2}),\qquad
  \partial_{zz}\Phi=\frac{192\pi}{35}t+O(t^{2}) .
\end{equation*}
We learn that for \begin{math} t<0 \end{math} the flattened drop is a local minimum among axial domains, but has two negative directions when this restriction is removed.
Compare with the numerical results of Xu and Du~\cite{XuDu}.

\paragraph{Two nearly spherical lobes.}
Del Pino, Frank and Musso~\cite{DFM} constructed classical small-mass critical sets with two nearly spherical lobes joined by a thin neck.
Whether their family connects to the branch from \begin{math} m = 10 \end{math} is open.
With fixed attraction \begin{math} \lambda \end{math}, write a physical drop as a homothety: \begin{math} E = \ell \Omega \end{math}.
The Euler-Lagrange equation scales as
\begin{equation*}
    H_{\partial \Omega} (x) + \ell^{3} \int_{\Omega} \frac{1}{|x - y|}\,dy +
        \frac{2 \pi \lambda \ell^{6}}{3} \int_{\Omega}|x - y|^{2}dy = \widetilde
        \Lambda.
\end{equation*}
For bounded rescaled lobes, the attraction term has size \begin{math} O (\lambda \ell^{6}) \end{math}, compared with the Coulomb term of size \begin{math} O (\ell^{3}) \end{math}.
To perturb the construction in~\cite{DFM}, however, one would have to estimate the effect of this term after inversion of the linearized operator and in the equation which determines the width of the neck.
Both estimates must hold as the neck shrinks.
The solutions with several necks in~\cite{DMZ} are constructed at large mass. The small-mass estimate above does not apply to them.

\paragraph{Other powers.}
Replace the interaction kernels in the unit-surface-tension energy \begin{math} \mathcal{F}_{1,\lambda} \end{math} by the Riesz kernels \begin{math} |x-y|^{-\alpha} \end{math} and \begin{math} |x-y|^{\beta} \end{math}, respectively for \begin{math} 0<\alpha<3 \end{math} and \begin{math} \beta>0 \end{math}.
The energy of a drop \begin{math} E \end{math} with \begin{math} |E|=m \end{math} is then
\begin{equation*}
    \operatorname{Per}(E) + \frac{1}{2}\int_{E}\!\int_{E} \frac{1}{|x-y|^{\alpha}}\,dx\,dy
    + \frac{\pi\lambda}{3}\int_{E}\!\int_{E} |x-y|^{\beta}\,dx\,dy.
\end{equation*}
Writing \begin{math} E=R_{m}\Omega \end{math} with \begin{math} |\Omega|=4\pi/3 \end{math} and dividing the energy by \begin{math} R_{m}^{2} \end{math} as in \eqref{eq:scaling} gives the mass-dependent factors \begin{math} m^{(4-\alpha)/3} \end{math} and \begin{math} \lambda m^{(4+\beta)/3} \end{math} in the repulsive and attractive terms, respectively.
The analog of \begin{math} q_{2} \end{math} takes the form
\begin{equation*}
    4 - cm^{(4 - \alpha)/3} + d \lambda m^{(4 + \beta)/3}, \quad\text{ for some }\; c, d
        > 0.
\end{equation*}
Along volume-preserving ellipsoids the cubic coefficient vanishes at a double root of \begin{math} q_{2} \end{math}.
For an interaction with kernel \begin{math}|x-y|^{\mu} \end{math}, where either \begin{math} \mu=-\alpha \end{math} or \begin{math} \mu=\beta \end{math}, the ratio of its value on \begin{math} T_{t}B_{1} \end{math} to its value on the ball is, as in \eqref{eq:ellC},
\begin{align*}
   &\int_{0}^{1}\left\lbrack e^{-t}(1-z^{2})+e^{2t}z^{2}\right\rbrack^{\mu/2}\,dz\\
   &\qquad=1+\frac{\mu(\mu+3)}{10}t^{2}
        +\frac{\mu(\mu+3)(2\mu+3)}{210}t^{3}+O(t^{4}) .
\end{align*}
The ratio of the cubic coefficient to the quadratic one is \begin{math} (2\mu+3)/21 \end{math}, and for perimeter it is \begin{math} -5/21 \end{math}.
At a root, the three quadratic contributions add up to zero.
Adding \begin{math} 5/21 \end{math} times this sum to the cubic coefficient cancels the perimeter term and multiplies each quadratic interaction term by \begin{math} 2(\mu+4)/21 \end{math}.
Since the mass factor is \begin{math} m^{(4+\mu)/3} \end{math} and the quadratic coefficient is \begin{math} (2\pi/5) q_{2} \end{math}, the coefficient of \begin{math} t^3 \end{math} along this family is
\begin{equation*}
    \frac{4\pi}{35}\,m\,\partial_{m}q_{2}\quad\hbox{ when }\;q_{2}=0.
\end{equation*}

This cancellation alone does not imply Theorem~\ref{thm:oval}.
One would still have to compute the fourth order term after solving the complementary equation and verify the analog of the discriminant inequality in Section~\ref{sec:unfolding}.
The regularity of the boundary potential also depends on \begin{math} \alpha \end{math}.
For \begin{math} (\alpha, \beta) = (1, 2) \end{math} the attractive term contributes the same eigenvalue in every degree \begin{math} k \geq 2 \end{math}.
For other powers, different degrees can determine the stability threshold on different mass intervals, as shown by Bonacini and Topaloglu~\cite{BT}.

\appendix
\section{Radial identities and the second-order boundary potential}\label{app:geometry}
For a positive radial function \begin{math} r \end{math}, set \begin{math} \mathsf{R} = (r^{2} + \left\lvert \nabla r \right\rvert^{2})^{1/2} \end{math}.
The metric, normal and area measure of the coordinate transformation \begin{math} X (\omega) = r (\omega) \omega \end{math}, for \begin{math} \omega \in\mathbb S^{2} \end{math}, give
\begin{equation*}
    g_{ij} = r^{2} \delta_{ij} + (\partial_{i}r)(\partial_{j}r), \qquad \nu = (r \omega - \nabla r)/\mathsf{R},
        \qquad dS = r \mathsf{R} \, d \omega,
\end{equation*}
respectively, where \begin{math} \partial_{i}r \end{math} is the derivative along the \begin{math} i \end{math}th vector of a local orthonormal frame and \begin{math} d\omega \end{math} is the standard surface measure on the unit sphere \begin{math} \mathbb{S}^{2} \end{math}.
The normal component \begin{math} V=\vartheta\,\omega\cdot\nu \end{math} of a radial velocity \begin{math} \vartheta \omega \end{math} thus satisfies \begin{math} V \, dS = r^{2} \vartheta \, d \omega \end{math}.
The surface area of the radial graph is
\begin{equation*}
    \int_{X(\mathbb{S}^{2})} dS
    = \int_{\mathbb{S}^{2}} r(\omega)\mathsf{R}(\omega)\,d\omega
    = \int_{\mathbb{S}^{2}} r(\omega)\sqrt{r(\omega)^{2}+|\nabla_{\mathbb{S}^{2}}r(\omega)|^{2}}\,d\omega.
\end{equation*}
Differentiating this integral under the radial variation \begin{math} r+s \vartheta \end{math} at \begin{math} s=0 \end{math} and integrating by parts on \begin{math} \mathbb{S}^{2} \end{math} gives the first variation formula
\begin{equation}
\label{eq:curvaturediv}
    r^{2} H = \mathsf{R} + \frac{r^{2}}{\mathsf{R}} - \operatorname{div} \left\lparen \frac{r}{\mathsf{R}} \nabla r
        \right\rparen.
\end{equation}
Here \begin{math} H \end{math} is the scalar mean curvature of the radial graph with respect to the outward unit normal \begin{math} \nu \end{math}, with the convention that \begin{math} H=2 \end{math} on the unit sphere.
Polar integration gives the volume, first moment and second moment, respectively, as
\begin{equation*}
    \int_{\mathbb{S}^{2}} \frac{r(\omega)^{3}}{3}\,d\omega,\quad
    \int_{\mathbb{S}^{2}} \frac{r(\omega)^{4}\omega}{4}\,d\omega,\quad\text{ and}
\quad    \int_{\mathbb{S}^{2}} \frac{r(\omega)^{5}}{5}\,d\omega.
\end{equation*}

\subsection{Expansion at the unit sphere}\label{app:newton}

\subsubsection{Curvature through quadratic order}
Set \begin{math} r = 1 + t\vartheta \end{math}, with \begin{math} \vartheta \in C^{2, \gamma} (\mathbb{S}^{2}) \end{math}.
As \begin{math} t\to0 \end{math}, the following expansions hold in \begin{math} C^{1,\gamma}(\mathbb{S}^{2}) \end{math}, 
\begin{equation*}
    \mathsf{R} = 1 + t\vartheta + \frac{t^{2}}{2} \left\lvert \nabla \vartheta \right\rvert^{2} + O (t^{3}), \qquad
        \frac{r}{\mathsf{R}} = 1 - \frac{t^{2}}{2} \left\lvert \nabla \vartheta \right\rvert^{2} + O (t^{3}),
\end{equation*}
uniformly for \begin{math} \vartheta \end{math} in any fixed bounded subset of \begin{math} C^{2,\gamma}(\mathbb{S}^{2}) \end{math}. Consequently
\begin{equation*}
    \mathsf{R} + \frac{r^{2}}{\mathsf{R}} = 2 + 2 t\vartheta + O (t^{3}), \qquad \operatorname{div}
        \left\lparen \frac{r}{\mathsf{R}} \nabla r \right\rparen = t \Delta \vartheta + O (t^{3}).
\end{equation*}
There is no quadratic gradient term in the first expression: its two contributions cancel in surface dimension two.
Multiplying \eqref{eq:curvaturediv} by
\begin{math} r^{-2} = 1 - 2 t\vartheta + 3 t^{2} \vartheta^{2} + O (t^{3}) \end{math} gives
\begin{equation*}
    H = 2 - t (\Delta + 2) \vartheta + 2 t^{2} (\vartheta^{2} + \vartheta \Delta \vartheta) + O (t^{3}), \quad \text{ in }\; C^{0,\gamma}(\mathbb{S}^{2}).
\end{equation*}

\subsubsection{The Newton potential on the boundary}
The Newtonian potential generated by the domain \begin{math} \Omega \end{math} at a point \begin{math} x \end{math} is
\begin{equation*}
    v_{\Omega}(x) := \int_{\Omega} \frac{1}{|x-y|}\,dy.
\end{equation*}
For \begin{math} x\in\partial\Omega \end{math}, the following boundary integral representation holds:
\begin{equation}
\label{eq:newtonboundary}
    v_{\Omega}(x) = \frac{1}{2} \int_{\partial \Omega}
        \frac{(y - x) \cdot \nu_{y}}{\left\lvert y - x \right\rvert} \, dS_{y}.
\end{equation}
This follows by applying the divergence theorem to the vector field \begin{math} (y-x)/|y-x| \end{math} on \begin{math} \Omega\setminus B_{\rho}(x) \end{math}, 
by the identity \begin{math} \operatorname{div}_{y}\bigl((y-x)/|y-x|\bigr)=2/|y-x| \end{math} for \begin{math} y\neq x \end{math}, and by letting \begin{math} \rho\to0 \end{math}. 
The other two contributions go to zero with \begin{math} \rho \end{math}: the integral of the absolute value of the flux over the small sphere, bounded by \begin{math} 4\pi\rho^{2} \end{math}, and the omitted integral by \begin{math} \int_{0}^{\rho}4\pi r\,dr \end{math}.

For \begin{math} x = r (\omega) \omega \end{math} and \begin{math} y = r (\xi) \xi \end{math}, the vector surface measure is
\begin{equation*}
    \nu_{y} \, dS_{y} = (r (\xi)^{2} \xi - r (\xi) \nabla r
        (\xi)) \, d \xi.
\end{equation*}
Write
\begin{equation}
\label{eq:boundarynotation}
    a = \vartheta (\omega), \quad b = \vartheta (\xi), \quad \varsigma = \omega \cdot \xi,
        \quad \mathsf{L} = \left\lvert \omega - \xi \right\rvert = (2 - 2 \varsigma)^{1/2},
        \quad \boldsymbol{\tau} = \nabla \vartheta (\xi).
\end{equation}
For \begin{math} r = 1 + t\vartheta \end{math} the square of the denominator in \eqref{eq:newtonboundary} is
\begin{equation*}
   \left\lvert\omega-\xi+t(a\omega-b\xi)\right\rvert^{2}
    =\mathsf{L}^{2}(1+t(a+b)+t^{2}ab)+t^{2}(a-b)^{2}.
\end{equation*}
Expanding the reciprocal of its square root gives
\begin{equation}
\label{eq:kernelseries}
    \frac{1}{\mathsf{L}} \left\lbrack 1 - \frac{t}{2} (a + b) + t^{2} \left\lparen
        \frac{3}{8} (a + b)^{2} - \frac{1}{2} ab - \frac{(a - b)^{2}}{2
        \mathsf{L}^{2}} \right\rparen \right\rbrack + O (t^{3}/\mathsf{L}).
\end{equation}
Here \begin{math} \left\lvert a - b \right\rvert \leq C \mathsf{L} \end{math}, so the expansion is uniform after multiplication by \begin{math} \mathsf{L} \end{math}.

The numerator can be written as \begin{math} N_{0} + tN_{1} + t^{2} N_{2} + O (t^{3}) \end{math}, with
\begin{equation*}
    N_{0} = 1 - \varsigma, \quad N_{1} = (3 - 2 \varsigma) b - \varsigma a + \omega \cdot \boldsymbol{\tau}, \quad N_{2} =
        (3 - \varsigma) b^{2} - 2 \varsigma ab + (a + b) \omega \cdot \boldsymbol{\tau}.
\end{equation*}
These identities follow by expanding \begin{math} r (\xi)^{3} - r (\omega) r (\xi)^{2} \varsigma + r (\omega) r (\xi) \omega \cdot \nabla r (\xi) \end{math}.

Multiplication with \eqref{eq:kernelseries} gives the first-order coefficient
\begin{equation*}
    U^{(1)} (\omega) = \frac{1}{2} \int_{\mathbb{S}^{2}} \frac{1}{\mathsf{L}}
        \left(\frac{5 - 3 \varsigma}{2} b - \frac{1 + \varsigma}{2} a + \omega \cdot \boldsymbol{\tau} \right)\, d
        \xi
\end{equation*}
and the second-order coefficient
\begin{equation}
\label{eq:secondbeforeibp}
    U^{(2)} (\omega) = \frac{1}{2} \int_{\mathbb{S}^{2}} \frac{1}{\mathsf{L}}
        \left(\frac{1 + \varsigma}{8} a^{2} + \frac{13 - 3 \varsigma}{8} b^{2} - \frac{3 (1 + \varsigma)}{4} ab + \frac{a + b}{2} \, \omega \cdot \boldsymbol{\tau} \right) d \xi.
\end{equation}
Since \begin{math} \left\lvert a-b\right\rvert\leq C \mathsf{L} \end{math}, all the integrands are bounded by \begin{math} C/\mathsf{L} \end{math}.

\subsubsection{Integration by parts and simplification}
For fixed \begin{math} \omega \in \mathbb{S}^{2} \end{math}, define the vector field \begin{math} V := (\omega - \varsigma \xi)/\mathsf{L} \end{math} on \begin{math} \mathbb{S}^{2} \setminus \{\omega\} \end{math}, where \begin{math} \varsigma \end{math} is the dot product of \begin{math} \omega \end{math} and \begin{math} \xi \end{math} and \begin{math} \mathsf{L} \end{math} is their chord length, as in \eqref{eq:boundarynotation}.
The identities \begin{math} \nabla_{\xi} \varsigma = \omega - \varsigma \xi \end{math}, \begin{math} \Delta_{\xi} \varsigma = - 2 \varsigma \end{math} and \begin{math} \left\lvert \nabla_{\xi} \varsigma \right\rvert^{2} = 1 - \varsigma^{2} \end{math} give
\begin{equation*}
    \operatorname{div}_{\xi} V = - \frac{2 \varsigma}{\mathsf{L}} + \frac{1 - \varsigma^{2}}{\mathsf{L}^{3}} = \frac{1 - 3 \varsigma}{2 \mathsf{L}}.
\end{equation*}
For any \begin{math} f\in C^{1}(\mathbb{S}^{2}) \end{math}, there holds
\begin{equation}
\label{eq:kernelibp}
    \int_{\mathbb{S}^{2}} \frac{\omega \cdot \nabla f (\xi)}{\mathsf{L}} \, d \xi = -
        \int_{\mathbb{S}^{2}} \frac{(1 - 3 \varsigma)}{2 \mathsf{L}} f (\xi) \, d \xi.
\end{equation}
To justify the integration by parts, delete a small spherical cap.
Since \begin{math} \left\lvert V\right\rvert^{2}=(1+\varsigma)/2\leq1 \end{math}, the flux across the boundary of a cap of radius \begin{math} \rho \end{math} is \begin{math} O(\rho) \end{math} and tends to zero.

In the integral for \begin{math} U^{(1)} \end{math}, the term \begin{math} \omega \cdot \boldsymbol{\tau} \end{math} is \begin{math} \omega \cdot \nabla_{\xi} b \end{math}.
Applying \eqref{eq:kernelibp} with \begin{math} f(\xi) = b = \vartheta(\xi) \end{math} replaces this term under the integral by \begin{math} -(1-3\varsigma)b/2 \end{math}.
Adding it to the existing term \begin{math} (5-3\varsigma)b/2 \end{math} gives \begin{math} 2b \end{math}.
Polar integration around \begin{math} \omega \end{math} gives
\begin{equation*}
    \int_{\mathbb{S}^{2}} \frac{1}{\mathsf{L}} \, d\xi = 4 \pi, \qquad
    \int_{\mathbb{S}^{2}} \frac{\varsigma}{\mathsf{L}} \, d\xi = \frac{4 \pi}{3}.
\end{equation*}
In the notation of \eqref{eq:boundarynotation}, the Newtonian single-layer operator \begin{math} K \end{math} from Section~\ref{sec:spectral} is
\begin{equation*}
    (Kf)(\omega) = \int_{\mathbb{S}^{2}} \frac{f(\xi)}{\mathsf{L}} \, d\xi,
    \qquad \mathsf{L} = \left\lvert \omega - \xi \right\rvert .
\end{equation*}
The term \begin{math} 2b \end{math} thus contributes \begin{math} (K\vartheta)(\omega) \end{math} after multiplication by the prefactor \begin{math} 1/2 \end{math}.
The two polar integrals evaluate the remaining term, which is proportional to \begin{math} a = \vartheta(\omega) \end{math}.
Together they give
\begin{equation*}
    U^{(1)} = K\vartheta - \frac{4 \pi}{3} \vartheta.
\end{equation*}

For the quadratic term we apply \eqref{eq:kernelibp} to \begin{math} b \end{math} and \begin{math} b^{2} \end{math}.
In \eqref{eq:secondbeforeibp} this amounts to the substitution, under the integral with weight \begin{math} 1/\mathsf{L} \end{math},
\begin{equation*}
   \frac{(a+b)}{2}\,\omega\cdot \boldsymbol{\tau}
      \quad\longmapsto\quad
      -\frac{(1-3\varsigma)}{4}ab-\frac{(1-3\varsigma)}{8}b^{2}.
\end{equation*}
The mixed term and the square of \begin{math} b \end{math} reduce to \begin{math} - ab \end{math} and \begin{math} 3 b^{2}/2 \end{math}, respectively.
The remaining integral, before multiplication by \begin{math} 1/2 \end{math}, is
\begin{equation*}
   \frac{a^{2}}{8}\int_{\mathbb S^{2}}\frac{(1+\varsigma)}{\mathsf{L}}\,d\xi
         =\frac{2\pi}{3}a^{2}.
\end{equation*}
We conclude that
\begin{equation*}
    U^{(2)} = \frac{\pi}{3} \vartheta^{2} - \frac{1}{2} \vartheta K\vartheta + \frac{3}{4} K (\vartheta^{2}).
\end{equation*}
Together with the constant term \begin{math} 4 \pi/3 \end{math} this proves \eqref{eq:Uexp}.
The remainder estimate in the \begin{math} C^{0, \gamma} \end{math}-topology follows from the smoothness proved in~\cite{Frank,DGM}.

\subsubsection{Quadratic attraction on the constrained chart}
For a centered graph of volume \begin{math} 4 \pi/3 \end{math}, the moment identity gives
\begin{equation*}
    \int_{\Omega[r]}|r (\omega) \omega - y|^{2}dy = \frac{4 \pi}{3}
        r (\omega)^{2} + \frac{1}{5} \int_{\mathbb{S}^{2}} r^{5}.
\end{equation*}
For \begin{math} r = 1 + t\vartheta \end{math} with \begin{math} \int_{\mathbb{S}^{2}} \vartheta(\omega)\,d\omega = \int_{\mathbb{S}^{2}} \omega \vartheta(\omega)\,d\omega = 0 \end{math}, direct unconstrained expansion gives
\begin{equation*}
    \int_{\Omega[r]}|r (\omega) \omega - y|^{2} \, dy = \frac{32
        \pi}{15} + \frac{8 \pi}{3} t\vartheta + t^{2} \left\lparen \frac{4 \pi}{3} \vartheta^{2} + 3 \int_{\mathbb{S}^{2}} \vartheta(\xi)^{2} \, d\xi - 3
        \omega \cdot \int_{\mathbb{S}^{2}} \xi \vartheta(\xi)^{2} \, d\xi \right\rparen + O (t^{3}).
\end{equation*}
Here the extra constant also includes the varying-volume contribution to
\begin{math} \left\lvert \Omega[r] \right\rvert r^{2} \end{math}.
For a single Legendre harmonic, the vector integral vanishes by parity.
On imposing the constraints we change only degrees zero and one at order two.
Thus the quadratic coefficient and \begin{math} (4 \pi/3) \vartheta^{2} \end{math} have the same \begin{math} L^{2}(\mathbb{S}^{2}) \end{math} orthogonal projection onto the closed span of the spherical harmonics of degrees \begin{math} k \geq 2 \end{math}.

\section{The fifth- and sixth-order reduced coefficients}\label{app:sixth}
We compute \begin{math} \sigma_{*} \end{math} in \eqref{eq:sigma} using the centered volume chart and the same matrix coordinate \begin{math} Q \end{math} as in the reduction.
We keep \begin{math} (m, \lambda) = (20, 1/100) \end{math} throughout.
The calculation uses harmonic projections and spherical moments.
After division of the energy by \begin{math} \pi \end{math} the coefficients in \eqref{eq:sixthenergy} are rational.

\subsection{The two corrections needed in the energy}
Let \begin{math} \vartheta_{Q} (\omega) = \omega \cdot Q \omega \end{math}.
Here \begin{math} W(tQ) \end{math} denotes \begin{math} W(tQ,20,1/100) \end{math}, the Lyapunov--Schmidt correction defined by the complementary equation \eqref{eq:complementary} at the fixed parameters.
We expand this correction as
\begin{equation*}
    W (tQ) = t^{2} W_{2} (Q) + t^{3} W_{3} (Q) + O
        (t^{4}).
\end{equation*}
Recall that the constant required to preserve volume is added separately.
We claim that
\begin{equation}
\label{eq:Wtwothree}
\begin{split}
    W_{2} (Q) & = \frac{6}{13} \Pi_{4} (\vartheta_{Q}^{2}), \\
    W_{3} (Q) & = - \frac{1003}{2366} \Pi_{4} (\vartheta_{Q}^{3}) -
        \frac{941}{1209} \Pi_{6} (\vartheta_{Q}^{3}).
\end{split}
\end{equation}
For the first formula evaluate \eqref{eq:Hexp} and \eqref{eq:Uexp} on \begin{math} \vartheta_{Q} \end{math}.
The linear term of the stationary equation vanishes since \begin{math} q_{2}=0 \end{math}.
At order two the only component in the complement is that of degree four.
Before adding \begin{math} W_{2} \end{math} this component is
\begin{equation*}
   \left\lbrack -10+15\left\lparen\frac{1}{3}-\frac{2}{5}+\frac{1}{3}\right\rparen+2\right\rbrack
      \Pi_{4}(\vartheta_{Q}^{2})=-4\Pi_{4}(\vartheta_{Q}^{2}).
\end{equation*}
The three contributions are those of the curvature, the Newton potential and the attraction, respectively.
Thus \begin{math} (26/3) W_{2}=4\Pi_{4}(\vartheta_{Q}^{2}) \end{math}.
For \begin{math} \vartheta_{Q}=P_{2} \end{math} we recover \begin{math} (108/455) P_{4} \end{math},
where \begin{math} P_{j} \end{math} denotes the degree-\begin{math} j \end{math} Legendre polynomial evaluated at \begin{math} \omega_{3} \end{math}.
Explicitly,
\begin{equation*}
    P_{2}(\omega_{3}) = \frac{3\omega_{3}^{2}-1}{2}, \qquad
    P_{4}(\omega_{3}) = \frac{35\omega_{3}^{4}-30\omega_{3}^{2}+3}{8}.
\end{equation*}

To compute the cubic correction, put \begin{math} r = 1 + t\vartheta_{Q} + t^{2} W_{2} + \sigma(t) \end{math}, where the constant shift \begin{math} \sigma(t) \end{math} enforces \begin{math} \langle r^{3} \rangle = 1 \end{math} and \begin{math} \langle f \rangle := 1/(4 \pi)\int_{\mathbb{S}^{2}} f \end{math}.
Coordinate reflections make the barycenter zero on these diagonal-matrix paths.
Differentiating the volume constraint gives the constant correction \begin{math} -\langle r^{2}h\rangle/\langle r^{2}\rangle \end{math} to the radial variation \begin{math} h \end{math}.
We obtain from \eqref{eq:explicitgradient}
\begin{equation}
\label{eq:exactdiagonalgradient}
    G = \Pi_{\geq 2} \left\lbrack r^{2} \left\lparen F_{r} - \frac{\langle r^{2} F_{r} \rangle}{\langle
        r^{2} \rangle} \right\rparen \right\rbrack, \qquad F_{r} = H + 15 \frac{U_{r}}{\pi} + 2 r^{2},
\end{equation}
with \begin{math} U_{r} (\omega) = \int_{\Omega[r]}|r (\omega) \omega - y|^{-1}\, dy \end{math}.
The constant part of the attractive potential drops out.
If \begin{math} A(t)=\sum_{k=0}^{j} t^{k}A_{k}+O(t^{j+1}) \end{math} as \begin{math} t\to 0 \end{math}, we write \begin{math} \left\lbrack t^{j}\right\rbrack A:=A_{j} \end{math} for its coefficient of \begin{math} t^{j} \end{math}.
In particular, \begin{math} \left\lbrack t^{3}\right\rbrack G \end{math} is the cubic coefficient of \begin{math} G \end{math} along the path \begin{math} r=r(t) \end{math}.
Projecting this coefficient onto the spherical harmonics of degrees four and six gives
\begin{equation}
\label{eq:cubiccomplementresidual}
    \Pi_{4} \left\lbrack t^{3} \right\rbrack G = \frac{1003}{273} \Pi_{4} (\vartheta_{Q}^{3}), \qquad
        \Pi_{6} \left\lbrack t^{3} \right\rbrack G = \frac{3764}{169} \Pi_{6} (\vartheta_{Q}^{3}).
\end{equation}
Cubic products contain no degree above six and are even under \begin{math} \omega \mapsto - \omega \end{math}.
After removing degree zero and the degree-two kernel, only the displayed complementary degrees remain.
Let \begin{math} L:=D_{u}G(20,1/100,0) \end{math} be the linearization of the constrained gradient at the unit ball, given by \eqref{eq:L}.
By \eqref{eq:spectrum}, \begin{math} L \end{math} acts on the harmonics of degrees four and six by multiplication by \begin{math} q_{4}=26/3 \end{math} and \begin{math} q_{6}=372/13 \end{math}, respectively.
Inversion gives \eqref{eq:Wtwothree}.

Let us detail the check of \eqref{eq:cubiccomplementresidual}.
After a rotation we have \begin{math} Q = \operatorname{diag} (a, b, - a - b) \end{math}.
Both sides are homogeneous cubics in \begin{math} a,b \end{math}.
At the four pairs
\begin{equation*}
    (a,b)=
      (-1/2,-1/2),\quad (1,-1),\quad
      (1,2),\quad (2,-3)
\end{equation*}
the recursions below give the two identities in \eqref{eq:cubiccomplementresidual}.
The matrix with rows \begin{math} (a^{3}, a^{2} b, ab^{2}, b^{3}) \end{math} has determinant \begin{math} - 105/4 \end{math}.
This proves both identities for arbitrary \begin{math} a,b \end{math}.

Adding \begin{math} t^{3} W_{3} \end{math} to the perturbation changes \begin{math} G \end{math} by \begin{math} t^{3} LW_{3}+O(t^{4}) \end{math}, since the perturbation is already of order \begin{math} t \end{math}.
Thus the contribution to the cubic coefficient in degree \begin{math} j \end{math} is \begin{math} \Pi_{j}(LW_{3})=q_{j}\Pi_{j} W_{3} \end{math}.
In the two complementary degrees the cancellation is
\begin{equation*}
\begin{array}{c | ccc}
    \text{degree} & \lbrack t^{3} \rbrack G \text{ before } W_{3} & W_{3} & \lbrack t^{3} \rbrack G
        + q_{j} W_{3} \\
    \hline 4 & (1003/273)\Pi_{4} \lparen \vartheta_{Q}^{3} \rparen & (-1003/2366) \Pi_{4} \lparen
        \vartheta_{Q}^{3} \rparen & 0 \\[0.5em]
    6 & (3764/169) \Pi_{6} \lparen \vartheta_{Q}^{3} \rparen & (-941/1209) \Pi_{6} \lparen \vartheta_{Q}^{3}
        \rparen & 0
\end{array}
\end{equation*}
The remaining kernel term is \begin{math} (5088/3185) S\vartheta_{Q} \end{math}, with \begin{math} S=\operatorname{tr}(Q^{2}) \end{math} the squared Frobenius norm of the fixed matrix \begin{math} Q \end{math}, in agreement with the quartic reduced energy.
This verifies the complementary equation at cubic order, with the volume correction included.

Set \begin{math} u (t) = t\vartheta_{Q} + W (tQ) \end{math} and \begin{math} u_{0} (t) = t\vartheta_{Q} + t^{2} W_{2} + t^{3} W_{3} \end{math}.
The difference satisfies \begin{math} e_{t} = u_{0} (t) - u (t) = O (t^{4}) \end{math} in \begin{math} C^{2, \gamma} \end{math} and belongs to the complement.
For the energy \begin{math} E(u)=\mathcal{E}_{20,\,1/100}(\Omega_{u}) \end{math} from \eqref{eq:energy} in the centered volume chart \eqref{eq:chart}, the complementary equation \eqref{eq:complementary} gives \begin{math} \delta E (u (t)) \left\lbrack e_{t} \right\rbrack = 0 \end{math}.
Taylor's integral formula and Lemma~\ref{lem:hessianforms} then give
\begin{equation*}
    E (u_{0} (t)) - E
        (u (t)) = \int_{0}^{1} (1 - s) \delta^{2}
        E (u (t) + s e_{t}) \left\lbrack e_{t},
        e_{t} \right\rbrack \, ds = O (t^{8}).
\end{equation*}
It is for this reason that only \begin{math} W_{2} \end{math} and \begin{math} W_{3} \end{math} enter the calculation.

\subsection{Finite recurrences for the potential, volume, and curvature}
Use \begin{math} X = \omega_{1}^{2} \end{math} and \begin{math} Y = \omega_{2}^{2} \end{math}, with \begin{math} \omega_{3}^{2} = 1 - X - Y \end{math}.
The angular coefficients of the finite expansions below are polynomials in \begin{math} (X, Y) \end{math}.
Their spherical averages are determined by
\begin{equation}
\label{eq:sphericalmoments}
    \langle X^{a} Y^{b} \rangle = \frac{(2 a) ! (2 b) ! (a + b) !}{a ! b ! (2 a + 2 b + 1) !}.
\end{equation}
For two such polynomials \begin{math} p,q\in\mathbb{R}[X,Y] \end{math}, the spherical derivatives follow from
\begin{equation}
\label{eq:polynomiallaplacian}
    \Delta_{\mathbb{S}^{2}} (X^{a} Y^{b}) = 2 a (2 a - 1) X^{a - 1}
        Y^{b} + 2 b (2 b - 1) X^{a} Y^{b - 1} - 2 (a + b) (2 a +
        2 b + 1) X^{a} Y^{b},
\end{equation}
\begin{equation}
\label{eq:polynomialgradient}
    \nabla p \cdot \nabla q = 4 X (\partial_{X}p)(\partial_{X}q)
        + 4 Y (\partial_{Y}p)(\partial_{Y}q)
        - 4 (X \partial_{X}p + Y \partial_{Y}p)(X \partial_{X}q + Y \partial_{Y}q).
\end{equation}
The Laplacian is triangular in polynomial degree.
For a polynomial \begin{math} p\in\mathbb{R}[X,Y] \end{math} of total degree \begin{math} j \end{math}, let \begin{math} f=\Pi_{2j}p \end{math} denote its spherical harmonic component of degree \begin{math} 2j \end{math}.
To construct \begin{math} f \end{math}, take its homogeneous part of degree \begin{math} j \end{math} in \begin{math} X,Y \end{math} to be that of \begin{math} p \end{math}, then determine its lower-degree terms successively from \begin{math} (\Delta_{\mathbb{S}^{2}} + 2 j (2 j + 1)) f = 0 \end{math}.
Repeat with \begin{math} p-f \end{math} to obtain the lower-degree harmonic components.
This determines all projections in \eqref{eq:Wtwothree} and \eqref{eq:cubiccomplementresidual} by rational arithmetic.

To impose the volume constraint on \begin{math} r = 1 + t\vartheta_{Q} + t^{2} W_{2} + t^{3} W_{3} + \sigma(t) \end{math} we use \begin{math} \langle r^{3} \rangle = 1 \end{math}.
For \begin{math} n\geq 1 \end{math}, let \begin{math} r_{<n} \end{math} be the radius obtained by replacing \begin{math} \sigma(t) \end{math} in \begin{math} r \end{math} with the already determined terms \begin{math} \sum_{k=1}^{n-1}t^{k}\left\lbrack t^{k}\right\rbrack\sigma \end{math}.
In the coefficient of \begin{math} t^{n} \end{math} in \begin{math} r^{3} \end{math}, the new term from \begin{math} \sigma(t) \end{math} can appear in any one of the three factors and is multiplied by the constant term \begin{math} 1 \end{math} from the other two.
Its contribution is therefore \begin{math} 3\left\lbrack t^{n}\right\rbrack\sigma \end{math}, and the rest of the coefficient comes from \begin{math} r_{<n}^{3} \end{math}.
Since the coefficient of \begin{math} t^{n} \end{math} in \begin{math} \langle r^{3}\rangle \end{math} must vanish, we obtain
\begin{equation}
\label{eq:volumerecurrence}
    \left\lbrack t^{n} \right\rbrack \sigma = - \tfrac{1}{3} \langle \left\lbrack t^{n} \right\rbrack r_{<n}^{3} \rangle.
\end{equation}

The Newton potential must be evaluated at \begin{math} r(\omega)\omega \end{math}.
Expanding at a fixed point outside the ball and then evaluating the series at this moving point would require a justification.
We use instead the following estimate.

\begin{lemma}[Boundary error estimate]\label{lem:boundaryjets}
Let \begin{math} r_{t} \end{math} remain in a sufficiently small fixed \begin{math} C^{2, \gamma} (\mathbb{S}^{2}) \end{math} neighborhood of \begin{math} 1 \end{math}, and set \begin{math} X_{t} (\omega) = r_{t} (\omega) \omega \end{math}.
Let \begin{math} V_{t} \end{math} be the normalized Newtonian potential defined below.
Suppose the interior and exterior approximations \begin{math} V_{N}^{-} \end{math} and \begin{math} V_{N}^{+} \end{math} to \begin{math} V_{t} \end{math} are smooth up to the boundary from their respective sides and satisfy the equations and decay condition below.
\begin{equation*}
    \begin{gathered}
        V_{t} (x) = \frac{1}{\pi} v_{\Omega[r_t]} (x)
            = \frac{1}{\pi} \int_{\Omega[r_t]} \frac{dy}{\left\lvert x - y \right\rvert},
        \qquad - \Delta V_{t} = 4\,\mathbf{1}_{\Omega[r_t]}, \\
        - \Delta V_{N}^{-} = 4 \ \text{in } \Omega[r_t], \quad
        \Delta V_{N}^{+} = 0 \ \text{outside } \overline{\Omega[r_t]},\quad
        V_{N}^{+} (x) = O (\left\lvert x \right\rvert^{-1}) \ \text{at infinity}.
    \end{gathered}
\end{equation*}
On the boundary use the same outward normal for both fields, and set
\begin{equation*}
    f_{N} := \left. \lparen V_{N}^{-} - V_{N}^{+} \rparen \right|_{\partial \Omega[r_t]}, \qquad
        g_{N} := \left. \lparen \partial_{\nu} V_{N}^{-} - \partial_{\nu} V_{N}^{+} \rparen
        \right|_{\partial \Omega[r_t]}.
\end{equation*}
Then, with a constant uniform in the fixed neighborhood,
\begin{equation}
\label{eq:boundaryerror}
    \bigl\lVert \lparen V_{t} - V_{N}^{\pm} \rparen \circ X_{t} \bigr\rVert_{C^{0, \gamma}(\mathbb{S}^{2})}
        \leq C \bigl(\lVert f_{N} \circ X_{t} \rVert_{C^{1, \gamma}(\mathbb{S}^{2})}
        + \lVert g_{N} \circ X_{t} \rVert_{C^{0, \gamma}(\mathbb{S}^{2})}\bigr).
\end{equation}
For a smooth path \begin{math} r_{t} \end{math}, matching the value and normal derivative with errors \begin{math} O (t^{N + 1}) \end{math} in these norms identifies the boundary-potential coefficients through order \begin{math} N \end{math}.
\end{lemma}
\begin{proof}[Proof of Lemma~\ref{lem:boundaryjets}]
Write \begin{math} \Sigma := \partial \Omega[r_t] \end{math} and \begin{math} \mathcal{G} (x):= 1/(4 \pi|x|) \end{math}.
Both \begin{math} V_{t} \end{math} and \begin{math} \nabla V_{t} \end{math} are continuous across \begin{math} \Sigma \end{math}.
Indeed, uniformly for \begin{math} x \end{math} on either side,
\begin{equation*}
   \int_{B_{\rho}(x)}\frac{dy}{\left\lvert x-y\right\rvert^{j}}
      =\frac{4\pi}{(3-j)}\rho^{3-j},\quad\text{ for }\; j=1,2,
\end{equation*}
and the integrals away from a small ball are continuous.
Thus the function \begin{math} w := V_{t} - V_{N}^{\pm} \end{math} is harmonic on either side, tends to zero at infinity and satisfies
\begin{equation*}
   w^{-}-w^{+}=-f_{N},\qquad \partial_{\nu}w^{-}-\partial_{\nu}w^{+}=-g_{N}
          \quad\hbox{on }\Sigma.
\end{equation*}
Adding Green's formulas in the interior and exterior, whose outward normals are opposite, we obtain for \begin{math} x\notin\Sigma \end{math}
\begin{equation*}
    w (x) = \int_{\Sigma} \partial_{\nu_{y}} \mathcal{G} (x - y) f_{N}
        (y) \, dS_{y} - \int_{\Sigma} \mathcal{G} (x - y) g_{N} (y) \, dS_{y}.
\end{equation*}
By the divergence theorem, the integral of \begin{math} \partial_{\nu_{y}}\mathcal{G}(x-y) \end{math} over \begin{math} \Sigma \end{math} is \begin{math} - 1 \end{math} inside and \begin{math} 0 \end{math} outside.
For \begin{math} x \in \Sigma \end{math} put
\begin{equation*}
    Bf (x) := \int_{\Sigma} \partial_{\nu_{y}} \mathcal{G} (x - y) (f
        (y) - f (x)) \, dS_{y}, \qquad \mathcal{P}g (x) :=
        \int_{\Sigma} \mathcal{G} (x - y) g (y) \, dS_{y}.
\end{equation*}
Subtract \begin{math} f_{N}(x) \end{math} from the density in the first integral for \begin{math} w \end{math} before taking the limit at \begin{math} x \end{math}.
Since \begin{math} \left\lvert f_{N}(y)-f_{N}(x)\right\rvert\leq C\left\lvert y-x\right\rvert \end{math}, the integral with this difference has the same limit from the two sides.
Indeed, along the normal at \begin{math} x \end{math} the integrand is bounded by \begin{math} C|y-x|^{-1} \end{math}.
Adding back the constant part gives
\begin{equation*}
    w^{-} (x) = Bf_{N} (x) - f_{N} (x) - \mathcal{P}g_{N} (x), \qquad
    w^{+} (x) = Bf_{N} (x) - \mathcal{P}g_{N} (x).
\end{equation*}

In local coordinates with origin \begin{math} y \end{math} and horizontal tangent plane, the surface is the graph of a function with zero value and gradient at zero and uniformly bounded \begin{math} C^{2, \gamma} \end{math} norm.
Thus,
\begin{equation*}
    |(x - y) \cdot \nu_{y}|\leq C \left\lvert x - y \right\rvert^{2}, \quad\text{ for }x, y \in \Sigma.
\end{equation*}
Since \begin{math} \left\lvert\nu_{x}-\nu_{y}\right\rvert\leq C\left\lvert x-y\right\rvert \end{math}, a unit tangent vector \begin{math} \tau \end{math} at \begin{math} x \end{math} satisfies
\begin{math} \left\lvert\tau\cdot\nu_{y}\right\rvert\leq C\left\lvert x-y\right\rvert \end{math}.
It follows by differentiation that the kernels in \begin{math} B \end{math} and \begin{math} \mathcal{P} \end{math} are bounded by \begin{math} C/|x - y| \end{math} 
and their tangential derivatives in \begin{math} x \end{math} by \begin{math} C/|x - y|^{2} \end{math}.

Let \begin{math} \delta_x:=\left\lvert x-x^{\prime}\right\rvert \end{math} be small.
The area of \begin{math} \Sigma\cap B_{\rho}(x) \end{math} is bounded by \begin{math} C \rho^{2} \end{math}.
Thus the integral of either absolute kernel over \begin{math} \left\lvert y-x\right\rvert<4\delta_x \end{math} is at most \begin{math} C\delta_x \end{math}, also when evaluated at \begin{math} x^{\prime} \end{math}.
Outside this set we join \begin{math} x \end{math} to \begin{math} x^{\prime} \end{math} by a surface path of length at most \begin{math} 2\delta_x \end{math}.
The integral of the difference of the kernels in absolute value is bounded by
\begin{equation*}
    C\delta_x \int_{\delta_x}^{C} \rho^{-2} \rho \, d \rho \leq C\delta_x (1 + \left\lvert \log \delta_x \right\rvert).
\end{equation*}
In \begin{math} Bf \end{math} there is in addition the change of the subtracted value, bounded after integration by \begin{math} C \left\lVert f \right\rVert_{C^{1}} \delta_x \end{math}.
We have proved
\begin{equation*}
\begin{split}
    \left\lvert \mathcal{P}g (x) - \mathcal{P}g (x^{\prime}) \right\rvert & \leq C \left\lVert g
        \right\rVert_{\infty} \delta_x (1 + \left\lvert \log \delta_x \right\rvert), \\
    \left\lvert Bf (x) - Bf (x^{\prime}) \right\rvert & \leq C \left\lVert f
        \right\rVert_{C^{1}} \delta_x (1 + \left\lvert \log \delta_x \right\rvert).
\end{split}
\end{equation*}
Since \begin{math} \delta_x (1 + \left\lvert \log \delta_x \right\rvert) \leq C_{\gamma} \delta_x^{\gamma} \end{math} and the mapping \begin{math} X_{t} \end{math} is uniformly bi-Lipschitz, the two trace formulas give \eqref{eq:boundaryerror}.
\end{proof}

For the approximate potentials, use the finite solid-harmonic sums
\begin{equation*}
    V_{N}^{-} = - \frac{2}{3} \rho^{2} + \sum_{n = 0}^{N} t^{n} \sum_{j = 0}^{2 n} a_{n, j} (\omega) \rho^{j}, \qquad V_{N}^{+} = \sum_{n = 0}^{N} t^{n} \sum_{j = 0}^{2 n} b_{n,
        j} (\omega) \rho^{-j - 1},
\end{equation*}
Here \begin{math} a_{n, j}, b_{n, j} \end{math} are degree-\begin{math} j \end{math} spherical harmonics, with \begin{math} a_{0, 0} = 2 \end{math} and \begin{math} b_{0, 0} = 4/3 \end{math}.
Each interior solid harmonic \begin{math} \rho^{j} a_{n,j}(\omega) \end{math} is harmonic throughout \begin{math} \mathbb{R}^{3} \end{math}, and each exterior solid harmonic \begin{math} \rho^{-j-1} b_{n,j}(\omega) \end{math} is harmonic away from the origin. Since \begin{math} \Delta \rho^{2} = 6 \end{math}, the quadratic term supplies the interior source. Thus, for every truncation order \begin{math} N \end{math},
\begin{equation*}
    -\Delta V_{N}^{-} = 4 \quad \text{in }\; \Omega[r_t], \qquad
    \Delta V_{N}^{+} = 0 \quad \text{in }\; \mathbb R^3\setminus\overline{\Omega[r_t]}.
\end{equation*}
The coefficient matching below enforces agreement of the boundary values and derivatives through order \begin{math} N \end{math} in \begin{math} t \end{math}.
At order \begin{math} n \end{math}, let \begin{math} V_{n, j} \end{math} and \begin{math} D_{n, j} \end{math} be the degree-\begin{math} j \end{math} parts of the value and radial-derivative errors produced by orders \begin{math} k < n \end{math}:
\begin{equation*}
\begin{split}
    V_{n, j} & = \Pi_{j} \left\lbrack t^{n} \right\rbrack \left(- \frac{2}{3} r^{2} + \sum_{k < n}
        \sum_{\ell} t^{k} (a_{k, \ell} r^{\ell} - b_{k, \ell} r^{-\ell - 1}) \right), \\
    D_{n, j} & = \Pi_{j} \left\lbrack t^{n} \right\rbrack \left( - \frac{4}{3} r + \sum_{k < n}
        \sum_{\ell} t^{k} (\ell a_{k, \ell} r^{\ell - 1} + (\ell + 1)
        b_{k, \ell} r^{-\ell - 2}) \right).
\end{split}
\end{equation*}
The coefficients which cancel them are
\begin{equation}
\label{eq:transmissionrecurrence}
    a_{n, j} = \frac{-D_{n, j} - (j + 1) V_{n, j}}{2 j + 1}, \qquad b_{n, j} =
        \frac{-D_{n, j} + jV_{n, j}}{2 j + 1}.
\end{equation}
They solve \begin{math} a_{n, j} - b_{n, j} = - V_{n, j} \end{math} and \begin{math} ja_{n, j} + (j + 1) b_{n, j} = - D_{n, j} \end{math}.
Induction gives agreement of the value and radial derivative through order \begin{math} N \end{math}.
Only \begin{math} j \leq 2 n \end{math} can occur at order \begin{math} n \end{math}, because the angular polynomial degree at order \begin{math} k \end{math} is at most \begin{math} 2 k \end{math}. Set \begin{math} b_{n,j}=0 \end{math} for \begin{math} j>2n \end{math}.

To apply Lemma~\ref{lem:boundaryjets} we need the jump of the \emph{normal} derivative.
Let \begin{math} f (\omega) \end{math} and \begin{math} \zeta_{\mathrm{rad}} (\omega) \end{math} be the jumps of the value and the radial derivative on \begin{math} \rho = r (\omega) \end{math}.
Differentiating the trace in \begin{math} \omega \end{math}, we obtain for the jump \begin{math} \zeta \end{math} of the normal derivative
\begin{equation}
\label{eq:normalerror}
    \zeta = \frac{\sqrt{r^{2} + \left\lvert \nabla r \right\rvert^{2}}}{r} \, \zeta_{\mathrm{rad}} - \frac{\nabla r \cdot \nabla
        f}{r \sqrt{r^{2} + \left\lvert \nabla r \right\rvert^{2}}}.
\end{equation}
The sums and \begin{math} r \end{math} are smooth in \begin{math} t,\omega \end{math}.
Since their jumps vanish through order \begin{math} N \end{math}, Taylor's formula and \eqref{eq:normalerror} give
\begin{equation*}
    \left\lVert f\right\rVert_{1,\gamma}+\left\lVert \zeta_{\mathrm{rad}}\right\rVert_{0,\gamma}
        +\left\lVert \zeta\right\rVert_{0,\gamma}\leq C_{N}\left\lvert t\right\rvert^{N+1}.
\end{equation*}
This is the estimate needed in Lemma~\ref{lem:boundaryjets}.

The exterior coefficients can also be obtained by expanding the Newton kernel in spherical harmonics on the fixed sphere \begin{math} \rho = 2 \end{math} and integrating first in the radial variable.
In degree \begin{math} j \end{math} the coefficient multiplying \begin{math} \rho^{-j-1} \end{math} in the expansion of the exterior potential divided by \begin{math} \pi \end{math} is
\begin{equation*}
    \frac{4}{2j+1}\Pi_{j}(\int_{0}^{r}\xi^{j+2}\,d\xi)
    =\frac{4}{(2j+1)(j+3)}\Pi_{j}(r^{j+3}) .
\end{equation*}
These integrations are justified by \begin{math} \max r<2 \end{math}.
In the exterior domain the difference between the true potential and the finite sum is harmonic, tends to zero at infinity and is \begin{math} O (t^{N + 1}) \end{math} on the boundary.
For \begin{math} R>2 \end{math}, apply the maximum principle to the difference and its negative in the region between the domain boundary and the sphere \begin{math} \rho=R \end{math}. The supremum of the absolute difference on \begin{math} \rho=2 \end{math} is then bounded by the larger of its suprema on the two boundary surfaces. As \begin{math} R\to\infty \end{math}, the supremum on the outer sphere tends to zero, so the bound \begin{math} O(t^{N+1}) \end{math} on the domain boundary also holds on \begin{math} \rho=2 \end{math}.
Projecting there on each harmonic of degree \begin{math} j\leq2N \end{math}, we obtain
\begin{equation*}
     \sum_{n=0}^{N}t^{n}b_{n,j}
       =\frac{4}{(2j+1)(j+3)}
         \Pi_{j}(r^{j+3})+O(t^{N+1}) .
\end{equation*}

We may now evaluate the finite sum at \begin{math} \rho=r(\omega) \end{math} and use Lemma~\ref{lem:boundaryjets} once more:
\begin{equation}
\label{eq:multipolejets}
    \frac{U_{r}}{\pi} = \sum_{j = 0}^{2 N} \frac{4 \, r^{-j - 1}}{(2 j + 1) (j
        + 3)} \Pi_{j} (r^{j + 3}) + O_{C^{0, \gamma}} (t^{N + 1}).
\end{equation}
Only the expansion on the fixed sphere \begin{math} \rho=2 \end{math} was used.

Finally put \begin{math} g = \left\lvert \nabla r \right\rvert^{2} \end{math} and \begin{math} A = (1 + g/r^{2})^{-1/2} \end{math}.
The exact curvature identity \eqref{eq:curvaturediv} reads
\begin{equation}
\label{eq:curvaturejets}
    H = r^{-2} \left\lbrack r (A + A^{-1}) - A \Delta_{\mathbb{S}^{2}} r - \nabla A
        \cdot \nabla r \right\rbrack.
\end{equation}
Expand each power by \begin{math} (1 + h)^{a} = \sum_{j = 0}^{N} \binom aj h^{j} + O (t^{N + 1}) \end{math}, where \begin{math} h = O (t) \end{math}.
Equations~\eqref{eq:sphericalmoments}--\eqref{eq:curvaturejets}, substituted into \eqref{eq:exactdiagonalgradient}, give the complementary coefficients above by finite additions and multiplications.

\subsection{Energy coefficients on two independent matrix paths}
For the same \begin{math} r (t) \end{math}, the perimeter divided by \begin{math} \pi \end{math} is
\begin{equation*}
    4 \left\langle r^{2} (1 + \left\lvert \nabla r \right\rvert^{2}/r^{2})^{1/2} \right\rangle,
\end{equation*}
where \begin{math} \langle f \rangle = \frac{1}{4\pi}\int_{\mathbb{S}^{2}} f(\omega)\,d\omega \end{math} denotes the average over the unit sphere.
Let \begin{math} c_{n}^{\mathrm{C}} \end{math} be the order-\begin{math} n \end{math} coefficient of the Coulomb double integral divided by \begin{math} \pi^{2} \end{math}.
Differentiating its two integration variables gives
\begin{equation}
\label{eq:coulombenergyrecurrence}
    c_{0}^{\mathrm{C}} = \frac{32}{15}, \qquad c_{n}^{\mathrm{C}} = \frac{8}{n} \left\langle \left\lbrack t^{n - 1} \right\rbrack
        \left\lparen \frac{U_{r}}{\pi} r^{2} \partial_{t} r \right\rparen \right\rangle 
        \quad\text{ for }\; n \geq 1.
\end{equation}
Thus, the boundary potential is needed only through order five for the sixth-order energy.
The attraction term in \eqref{eq:energy} is the quadratic interaction with kernel \begin{math} |x-y|^{2} \end{math}. Since \begin{math} \Omega[r] \end{math} has barycenter zero, the cross term in \begin{math} |x-y|^{2} \end{math} integrates to zero, and
\begin{equation*}
    \int_{\Omega[r]}\!\int_{\Omega[r]} |x-y|^{2}\,dx\,dy
    = 2|\Omega[r]|\int_{\Omega[r]} |x|^{2}\,dx
    = 2\big(\frac{4\pi}{3}\frac{4\pi}{5}\big)\langle r^{5}\rangle,
\end{equation*}
where the last equality follows by radial integration and the volume constraint. Including the prefactor in \eqref{eq:energy} and dividing by \begin{math} \pi \end{math} gives \begin{math} (2\lambda m^{2}/5)\langle r^{5}\rangle \end{math}, which is \begin{math} (8/5)\langle r^{5}\rangle \end{math} at \begin{math} (m,\lambda)=(20,1/100) \end{math}.
If \begin{math} A_{n} = \left\lbrack t^{n} \right\rbrack \langle r^{2} (1 + \left\lvert \nabla r \right\rvert^{2}/r^{2})^{1/2} \rangle \end{math}, the total coefficient divided by \begin{math} \pi \end{math} is
\begin{equation}
\label{eq:totalenergyrecurrence}
    4 A_{n} + \tfrac{15}{2} c_{n}^{\mathrm{C}} + \tfrac{8}{5} \langle \left\lbrack t^{n} \right\rbrack r^{5} \rangle.
\end{equation}
The factors are those of \eqref{eq:energy} at \begin{math} (20, 1/100) \end{math}.

Use \begin{math} Q = \operatorname{diag} (- 1/2, - 1/2, 1) \end{math}, for which \begin{math} \vartheta_{Q} = P_{2} \end{math}, and \begin{math} Q = \operatorname{diag} (1, - 1, 0) \end{math}, for which \begin{math} \vartheta_{Q} = X - Y \end{math}.
Their invariants are respectively \begin{math} (S, T) = (3/2, 3/4) \end{math} and \begin{math} (2, 0) \end{math} before multiplication by \begin{math} t \end{math}.
The recurrences give the following coefficients of the reduced energy divided by \begin{math} \pi \end{math}:
\begin{equation}
\label{eq:reducedenergytable}
\begin{array}{c | ccc}
    & t^{4} & t^{5} & t^{6} \\[3pt]
    \hline
    \rule{0pt}{22pt} P_{2} & \dfrac{7632}{15925} & \dfrac{6651072}{15940925} & -
        \dfrac{2321438401536}{32153084838875} \\[1em]
    X - Y & \dfrac{13568}{15925} & 0 & \dfrac{3060799516672}{289377763549875}.
\end{array}
\end{equation}
The coefficients of \begin{math} t \end{math}, \begin{math} t^{2} \end{math} and \begin{math} t^{3} \end{math} vanish.
Since \begin{math} \Pi_{4} (P_{2}^{3}) = (108/385) P_{4} \end{math} and \begin{math} \Pi_{6} (P_{2}^{3}) = (18/77) P_{6} \end{math}, the axial cubic correction is
\begin{equation*}
    W_{3} = - \frac{54162}{455455} P_{4} - \frac{5646}{31031} P_{6}.
\end{equation*}
The same energy recurrence on the uncorrected volume-preserving ellipsoid gives coefficients \begin{math} 36/35 \end{math}, \begin{math} 72/385 \end{math} and \begin{math} - 246/5005 \end{math} in orders four, five and six.
They agree independently with the exact single-integral formulas \eqref{eq:ellP}--\eqref{eq:ellA}; they differ from the reduced coefficients in \eqref{eq:reducedenergytable} because an ellipsoid does not solve the complementary equation.

Rotation invariance permits only \begin{math} S^{2} \end{math} in degree four, \begin{math} ST \end{math} in degree five, and \begin{math} S^{3} \end{math} and \begin{math} T^{2} \end{math} in degree six.
Thus the two paths determine every coefficient in \eqref{eq:sixthenergy}.
Solving the resulting equations gives
\begin{equation}
\label{eq:sixthcoefficients}
    \frac{D_{*}}{\pi} = \frac{5912064}{15940925}, \qquad \frac{E_{*}}{\pi} =
        \frac{382599939584}{289377763549875}, \qquad \frac{J_{*}}{\pi} = -
        \frac{876413645824}{6430616967775}.
\end{equation}
Substitution yields \eqref{eq:sigma}.
Its sign also follows directly: \begin{math} J_{*} < 0 \end{math} and \begin{math} K_{*} > 0 \end{math} imply \begin{math} \sigma_{*} < 0 \end{math}.

As a check, we computed the coefficients in rational arithmetic in two ways, by matching the potentials at the boundary and by using the exterior moments.
For \begin{math} Q=\operatorname{diag}(a,b,-a-b) \end{math} the two calculations agree through order six for
\begin{equation*}
 (a,b)=(-1/2,-1/2),\ (1,-1),\ (1,2),\ (2,-3),\ (1,0),\ (1,3),\ (2,1).
\end{equation*}
These seven checks suffice since the coefficient of order \begin{math} n \end{math} is homogeneous of degree \begin{math} n \end{math} in \begin{math} a,b \end{math}.
After division by \begin{math} a^n \end{math} it is a polynomial of degree at most \begin{math} n \end{math} in \begin{math} b/a \end{math}, and the seven ratios are distinct.
We also checked the first variation on the two paths in \eqref{eq:reducedenergytable} and the energy of the ellipsoids against \eqref{eq:ellP}--\eqref{eq:ellA}.

\section{Quadratic forms and the reduced index}\label{app:forms}
We use the notation of Section~\ref{sec:chart}.

\begin{proof}[Proof of Lemma~\ref{lem:hessianforms}]
Recall from Section~\ref{sec:hessianforms} that
\begin{equation*}
    \mathcal{V} = \left\lbrace v \in H^{1}\lparen\mathbb{S}^{2}\rparen:\; \int_{\mathbb{S}^{2}} v(\omega)\,d\omega = 0, \quad \int_{\mathbb{S}^{2}} \omega v(\omega)\,d\omega = 0 \right\rbrace.
\end{equation*}
Let \begin{math} r = r_{u} \end{math} and \begin{math} \psi = D r_{u}[v] \end{math}, \begin{math} \xi = D r_{u}[w] \end{math}.
Recall that \begin{math} \mathbf z(\omega) = (1, \omega_{1}, \omega_{2}, \omega_{3})^{T} \end{math}.
By differentiation of the constraints,
\begin{equation*}
   \psi=v-\mathbf z^{T}B_{u}^{-1}\int_{\mathbb S^{2}}\mathbf{d}_{u}v,\qquad
   \xi=w-\mathbf z^{T}B_{u}^{-1}\int_{\mathbb S^{2}}\mathbf{d}_{u}w .
\end{equation*}
In particular \begin{math} Dr_{u} \end{math} extends to a bounded linear operator \begin{math} \mathcal{V} \to H^{1}\lparen\mathbb{S}^{2}\rparen \end{math}, and
\begin{equation*}
   \left\lVert Dr_{u}-Dr_{u_{*}}\right\rVert_{\mathcal L(\mathcal V, H^1(\mathbb{S}^2))}
      \leq C\left\lVert u-u_{*}\right\rVert_{C^{2,\gamma}(\mathbb{S}^2)}.
\end{equation*}
Differentiating once more gives
\begin{equation*}
    D^{2} r_{u} \left\lbrack v, w \right\rbrack = - \mathbf z^{T} B_{u}^{-1} \begin{pmatrix} \int_{\mathbb S^{2}} 2 r \psi \xi \\
    \int_{\mathbb S^{2}} 3 r^{2} \omega \psi \xi \end{pmatrix}.
\end{equation*}
Since \begin{math} B_{u}^{-1} \end{math} is bounded and \begin{math} \int_{\mathbb{S}^{2}}\left\lvert\psi\xi\right\rvert\leq C\left\lVert v\right\rVert_{L^{2}\lparen\mathbb{S}^{2}\rparen}\left\lVert w\right\rVert_{L^{2}\lparen\mathbb{S}^{2}\rparen} \end{math},
the coefficients of \begin{math} 1,\omega_{1},\omega_{2},\omega_{3} \end{math} in this expression are bounded bilinear forms on \begin{math} L^{2}\lparen\mathbb{S}^{2}\rparen \times L^{2}\lparen\mathbb{S}^{2}\rparen \end{math}.
In particular
\begin{equation*}
   \left\lVert(D^{2}r_{u}-D^{2}r_{u_{*}})\left\lbrack v,w\right\rbrack\right\rVert_{H^{1}\lparen\mathbb{S}^{2}\rparen}
   \leq C\left\lVert u-u_{*}\right\rVert_{C^{2,\gamma}(\mathbb{S}^2)}\left\lVert v\right\rVert_{L^{2}(\mathbb{S}^2)}\left\lVert w\right\rVert_{L^{2}(\mathbb{S}^2)}.
\end{equation*}

The integrand of the perimeter is \begin{math} f (r, z) = r (r^{2} + \left\lvert z \right\rvert^{2})^{1/2} \end{math}, evaluated at \begin{math} (r,\nabla r) \end{math}.
Its second variation in the radial variables is
\begin{equation*}
    \int_{\mathbb{S}^{2}} \bigl \lbrack (\partial_{r}^{2} f) \psi \xi
        + (\partial_{z}\partial_{r} f) \cdot \lparen \psi \nabla \xi + \xi \nabla \psi \rparen
        + \partial_{z}^{2} f \lbrack \nabla \psi, \nabla \xi \rbrack \bigr \rbrack.
\end{equation*}
Here \begin{math} \partial_{z} \end{math} denotes differentiation in the vector argument \begin{math} z \end{math}, so \begin{math} \partial_{z}^{2} f \end{math} is the Hessian in that argument.
The derivatives of \begin{math} f \end{math} up to order three are bounded near \begin{math} (1, 0) \end{math}, so the change in each coefficient is bounded by \begin{math} C \left\lVert r - r_{*} \right\rVert_{C^{1}} \end{math}.
This gives \eqref{eq:formcontinuity} for this part of the perimeter.

For the Coulomb integral we differentiate
\begin{equation*}
    2\int_{\mathbb S^{2}} r^{2}\psi\int_{\Omega[r]}
      \frac{1}{\left\lvert r\omega-y\right\rvert}dy\,d\omega
\end{equation*}
in the direction \begin{math} \xi \end{math} with \begin{math} \psi \end{math} fixed, obtaining
\begin{equation*}
\begin{split}
    & \int_{\mathbb{S}^{2}} \left\lbrack 4 r \int_{\Omega[r]} \frac{1}{\left\lvert r \omega - y
        \right\rvert} \, dy - 2 r^{2} \omega \cdot \int_{\Omega[r]} \frac{(r \omega - y)}{\left\lvert r \omega
        - y \right\rvert^{3}} \, dy \right\rbrack \psi \xi \, d \omega \\
    & \quad + 2 \int_{\mathbb{S}^{2}} \int_{\mathbb{S}^{2}} \frac{r (\omega)^{2} r
        (\zeta)^{2} \psi (\omega) \xi (\zeta)}{\left\lvert r
        (\omega) \omega - r (\zeta) \zeta \right\rvert} \, d \omega \, d
        \zeta.
\end{split}
\end{equation*}
For the differentiation, first keep the integration domain fixed and move the evaluation point.
The Newton potential is continuously differentiable, as in the proof of Lemma~\ref{lem:boundaryjets}.
For the change of domain under \begin{math} r+\tau\xi \end{math}, integrate over the signed radial interval from \begin{math} r(\zeta) \end{math} to \begin{math} r(\zeta)+\tau\xi(\zeta) \end{math}.
If \begin{math} R=(r+\tau\xi)(\omega) \end{math} and \begin{math} \rho \end{math} belongs to this interval, then
\begin{equation*}
 |R\omega-\rho\zeta|^{2}=(R-\rho)^2+R\rho|\omega-\zeta|^2
 \geq c|\omega-\zeta|^2 .
\end{equation*}
After division by \begin{math} \tau \end{math} the radial integral is thus bounded by \begin{math} C\|\xi\|_\infty/|\omega-\zeta| \end{math}.
Dominated convergence gives the double surface integral above.

In the first integral we use \begin{math} y=\Theta_{u}(x) \end{math}, with \begin{math} \Theta_{u} \end{math} given by \eqref{eq:radial-deformation} in the proof of Lemma~\ref{lem:smooth}.
The mean value theorem in the ball gives, for \begin{math} x, y \in \overline B_{1} \end{math},
\begin{equation*}
    \left\lvert (\Theta_{u} - \Theta_{u_{*}}) (x) - (\Theta_{u} -
        \Theta_{u_{*}}) (y) \right\rvert \leq C \left\lVert u - u_{*} \right\rVert_{C^{2,\gamma}(\mathbb{S}^2)}
        \left\lvert x - y \right\rvert.
\end{equation*}
The maps and their inverses are uniformly Lipschitz.
Thus the changes in the two kernels, including the volume Jacobian, are bounded respectively by constant multiples of
\begin{equation*}
   \frac{\left\lVert u-u_{*}\right\rVert_{C^{2,\gamma}(\mathbb{S}^2)}}{\left\lvert\omega-x\right\rvert},\qquad
   \frac{\left\lVert u-u_{*}\right\rVert_{C^{2,\gamma}(\mathbb{S}^2)}}{\left\lvert\omega-x\right\rvert^{2}} .
\end{equation*}
Both bounds are integrable in \begin{math} B_{1} \end{math} uniformly for \begin{math} \omega\in\mathbb S^{2} \end{math}.

For \begin{math} \omega,\zeta\in\mathbb{S}^{2}=\partial B_{1} \end{math}, the Euclidean distance between their images on \begin{math} \partial\Omega[r] \end{math} is comparable to \begin{math} \left\lvert \omega - \zeta \right\rvert \end{math},
 and the difference of the two kernels in the last integral is bounded by \begin{math} C \left\lVert u - u_{*} \right\rVert_{C^{2,\gamma}(\mathbb{S}^2)}/|\omega - \zeta| \end{math}.
Since \begin{math} \sup\{\int_{\mathbb{S}^{2}} \left\lvert \omega - \zeta \right\rvert^{-1} \, d \zeta:\omega\in\mathbb{S}^{2} \}= 4 \pi \end{math}, the Cauchy--Schwarz inequality gives
\begin{equation*}
    \int_{\mathbb{S}^{2}}\int_{\mathbb{S}^{2}}
    \frac{\left\lvert\psi(\omega)\right\rvert\,\left\lvert\xi(\zeta)\right\rvert}
         {\left\lvert\omega-\zeta\right\rvert}\,d\omega\,d\zeta
       \leq 4\pi\left\lVert\psi\right\rVert_{L^{2}(\mathbb{S}^{2})}\left\lVert\xi\right\rVert_{L^{2}(\mathbb{S}^{2})}.
\end{equation*}
This proves the required \begin{math} L^{2} \end{math}-bound for the Coulomb part.
For the attractive term, the same estimate follows directly from \eqref{eq:U2}.

The chain rule also gives the first variation of the energy as a function of the radius, evaluated on \begin{math} D^{2}r_{u}[v,w] \end{math}.
This amounts to pairing the first variation with \begin{math} 1, \omega_{1}, \omega_{2}, \omega_{3} \end{math} and multiplying by the four coefficients estimated at the beginning of the proof.
The four pairings depend smoothly on \begin{math} (p,u) \end{math} by Lemma~\ref{lem:smooth} and the formula for the radial first variation.
This proves \eqref{eq:formcontinuity} for \begin{math} C^{2, \gamma} \end{math}-variations and hence, by density, on \begin{math} \mathcal{V} \end{math}.

By \eqref{eq:spectrum} we have \begin{math} q_{k} \geq c (1 + k (k + 1)) \end{math} for \begin{math} k \geq 3 \end{math} at \begin{math} (20,\lambda_{*}) \end{math}.
Using \eqref{eq:formcontinuity} we obtain, after reducing the neighborhood,
\begin{equation*}
     \delta^{2}E_{p}(u)[w,w]
     \geq \frac{c}{2}\left\lVert w\right\rVert_{H^{1}\lparen\mathbb{S}^{2}\rparen}^{2},\qquad w\in\mathcal{H}_{2}^{\perp}\cap\mathcal{V}.
\end{equation*}
By the Lax--Milgram theorem this form defines an isomorphism from \begin{math} \mathcal{H}_{2}^{\perp}\cap\mathcal{V} \end{math} onto its dual.

Let \begin{math} H=(H_{ij})_{i,j=0,1} \end{math} be the Hessian at a critical domain in the decomposition \begin{math} \mathcal{V}=\mathcal{H}_{2}\oplus(\mathcal{H}_{2}^{\perp}\cap\mathcal{V}) \end{math}.
For \begin{math} \xi \in \mathcal{H}_{2} \end{math} we have \begin{math} H_{10}\xi\in(\mathcal{H}_{2}^{\perp}\cap\mathcal{V})^{*} \end{math}, so \begin{math} H_{11}^{-1}H_{10}\xi\in\mathcal{H}_{2}^{\perp}\cap\mathcal{V} \end{math} is defined.
Completing the square gives
\begin{equation*}
\begin{split}
    H [(\xi, w), (\xi, w)] = {} & (H_{00} - H_{01}
        H_{11}^{-1} H_{10})[\xi, \xi] \\
    & + H_{11} \left\lbrack w + H_{11}^{-1} H_{10} \xi, w + H_{11}^{-1} H_{10} \xi \right\rbrack.
\end{split}
\end{equation*}
This is a bounded invertible change of variables on \begin{math} \mathcal{V} \end{math}.
At fixed \begin{math} p \end{math}, differentiate \eqref{eq:complementary} with \begin{math} w=W(Q,p) \end{math} along \begin{math} Q+tP \end{math}, where \begin{math} u_{P}=\xi \end{math}, and pair the result with test functions in \begin{math} \mathcal{H}_{2}^{\perp}\cap\mathcal{X} \end{math}.
By density in \begin{math} \mathcal H_2^\perp\cap\mathcal V \end{math} this gives
\begin{equation*}
 H_{11}D_{Q}W[P]+H_{10}u_{P}=0 .
\end{equation*}
Thus \begin{math} D_{Q}W[P]=-H_{11}^{-1}H_{10}u_{P} \end{math}. At a critical point the chain rule gives
\begin{equation*}
 \delta^{2}_{Q}\Phi[P,P]=(H_{00}-H_{01}H_{11}^{-1}H_{10})[u_P,u_P].
\end{equation*}
The second term in the completed square is positive definite in the new variable.
Hence the indices agree and the kernel of \begin{math} H \end{math} consists of the pairs
\begin{math} (u_{P},D_{Q}W[P]) \end{math} with \begin{math} P\in\ker\delta^{2}_{Q}\Phi \end{math}.
The proof in the axial subspace is identical.
\end{proof}

\section*{Acknowledgements}
The research of M. del Pino is supported by the Royal Society Research
Professorship grant RP-R1-180114 and by the ERC/UKRI Horizon Europe grant
ASYMEVOL, EP/Z000394/1.

\section*{Data availability}
The exact coefficients and the finite recurrences used to compute them are given in Appendix~\ref{app:sixth}. The Python scripts reproducing the exact rational computations and the independent checks described therein are included as auxiliary files with the arXiv submission. No external data or third-party Python packages are required.

\section*{Use of artificial intelligence}
ChatGPT (OpenAI, including Codex) was used to assist with candidate proof
strategies, checks of arguments and normalizations, literature searches,
manuscript organization, and language revision. Responsibility for the
mathematical arguments, references, and final manuscript rests with the authors.

\section*{Author contributions}
All authors contributed equally to this work.

\section*{Conflict of interest}
The authors declare no competing interests.

\medskip
\noindent\textit{E-mail addresses:} \texttt{M.delPino@bath.ac.uk};\\
\texttt{M.Musso@bath.ac.uk};\\
\texttt{andres.zuniga@uoh.cl}.

\end{document}